\documentclass[11pt]{amsart}
\usepackage{amsmath,amssymb,amsthm,geometry,hyperref}
\hypersetup{colorlinks=true,linkcolor=black,citecolor=black,urlcolor=blue,
 pdftitle={Pointwise Ergodic Theorems on Nilpotent Groups of Arbitrary Step}}
\allowdisplaybreaks[2]
\numberwithin{equation}{section}
\newtheorem{theorem}{Theorem}[section]
\newtheorem{proposition}[theorem]{Proposition}
\newtheorem{lemma}[theorem]{Lemma}
\newtheorem{corollary}[theorem]{Corollary}
\newcommand{\R}{\mathbb R}
\newcommand{\Z}{\mathbb Z}
\newcommand{\C}{\mathbb C}
\newcommand{\T}{\mathbb T}
\newcommand{\N}{\mathbb N}
\newcommand{\G}{G_0^\#}
\newcommand{\g}{\mathfrak g}
\newcommand{\step}{\mathfrak{s}}
\newcommand{\D}{\mathcal D}
\newcommand{\E}{\mathbb E}
\newcommand{\one}{\mathbf 1}
\newcommand{\rank}{\operatorname{rank}}
\newcommand{\supp}{\operatorname{supp}}
\newcommand{\lcm}{\operatorname{lcm}}
\newcommand{\cV}{\widetilde V}
\newcommand{\norm}[1]{\left\|#1\right\|}
\newcommand{\lt}{\lesssim}
\title[Polynomial ergodic averages on nilpotent groups]{Pointwise Ergodic Theorems on Nilpotent Groups of Arbitrary Step }
\author{Hoyoung Song}
\address{Hoyoung Song, Department of Mathematics \\
	Yonsei University \\
	Seoul 120-729, Republic of Korea}
\email{nonspin0070@gmail.com}

\date{\today}
\begin{document}
\begin{abstract}
We prove the one-parameter linear case of the
Furstenberg--Bergelson--Leibman conjecture for nilpotent
groups of arbitrary finite step. More precisely, we prove
that if $T_1,\ldots,T_d$ are invertible measure-preserving
transformations of a $\sigma$-finite measure space $(X,\mu)$
and generate a nilpotent group, then the associated polynomial
ergodic averages converge pointwise $\mu$-almost everywhere
for every $f\in L^p(X)$ with $1<p<\infty$. We also establish
the corresponding maximal inequality on $L^p(X)$ for the
full range $1<p\leq\infty$.
\end{abstract}
\maketitle
\setcounter{tocdepth}{1}
\tableofcontents

\section{Introduction}
\subsection{The problem and the main results}
Let $T_1,\ldots,T_{d_1}$ be invertible measure-preserving
transformations of a $\sigma$-finite measure space
$(X,\mathcal B(X),\mu)$. For $P_i\in\Z[n]$ with $P_i(0)=0$ and
$N\in\Z_+:=\{1,2,\ldots\}$, set
\begin{equation}\label{ergodic}
 A_N f(x):=A_{N;X}^{P_1,\ldots,P_{d_1}}(f)(x)
 :=\frac1{2N+1}\sum_{n=-N}^N
 f\big(T_1^{P_1(n)}\cdots T_{d_1}^{P_{d_1}(n)}x\big).
\end{equation}
A group $\Gamma$ has nilpotency class at most $\step$ if
$\Gamma_1=\Gamma$, $\Gamma_{j+1}=[\Gamma,\Gamma_j]$ satisfy
$\Gamma_{\step+1}=\{\mathrm{Id}\}$. Here $[H,K]$ is generated by
$h^{-1}k^{-1}hk$ for $h\in H$, $k\in K$.

\begin{theorem}\label{main}
Fix integers $d_1,\step\ge1$ and $d_2\ge0$, with the convention
$\deg 0=-\infty$. Let $(X,\mathcal B(X),\mu)$ be a $\sigma$-finite measure space,
and let $T_1,\ldots,T_{d_1}$ be invertible measure-preserving
transformations generating a nilpotent group of class at most
$\step$.
Let $P_1,\ldots,P_{d_1}\in\Z[n]$ satisfy
\[
 P_i(0)=0,\qquad \deg P_i\le d_2,\qquad 1\le i\le d_1.
\]
Then the following assertions hold.

\begin{enumerate}

\item[(1)] \textbf{Pointwise ergodic theorem.}
For $1<p<\infty$ and $f\in L^p(X)$, the limit
$\lim_{N\to\infty}A_N f(x)$ of the averages in \eqref{ergodic}
exists and is finite for $\mu$-almost every $x\in X$.

\item[(2)] \textbf{Maximal inequality.}
For every $1<p\le\infty$ and every $f\in L^p(X)$, we have
\begin{equation}\label{ergmax}
 \norm{\sup_{N\in\Z_+}
 \left|A_{N;X}^{P_1,\ldots,P_{d_1}}(f)\right|}_{L^p(X)}
 \lt_{\step,d_1,d_2,p}
 \norm{f}_{L^p(X)}.
\end{equation}
In particular, the implicit constant is independent of the
coefficients of the polynomials $P_1,\ldots,P_{d_1}$.

\item[(3)] \textbf{Norm convergence.}
For every $1<p<\infty$ and every $f\in L^p(X)$, the averages
$A_{N;X}^{P_1,\ldots,P_{d_1}}(f)$ converge in $L^p(X)$
to the almost everywhere limit in~{\rm (1)} as $N\to\infty$.
\end{enumerate}
The same conclusions hold for the one-sided averages with weights $N^{-1}\one_{[1,N]}(n)$.
\end{theorem}

We reduce Theorem~\ref{main} to a single group and curve depending
only on $\step$ and $d_2$. We give the notation here and the
construction in Section~\ref{sec:group}.

For $d\ge2$, let $\g$ be the free real nilpotent Lie algebra
of class at most $\step$ on $X_1,\ldots,X_d$, and let
$m=\dim\g$. Choose an integral Hall basis $E_1,\ldots,E_m$
with $E_i=X_i$ for $1\le i\le d$. Put $Y_i=L_{\step}E_i$,
where the integer $L_{\step}\ge1$ clears the denominators of
the Baker--Campbell--Hausdorff (BCH) formula. We identify
the connected simply connected group $\G=\exp(\g)$ with
$\R^m$ by
\[
 x\longleftrightarrow\exp\left(\sum_{i=1}^m x_iY_i\right).
\]
In these coordinates multiplication has integer polynomial
coefficients and $x^{-1}=-x$. Hence
$G_0=G_0(d,\step):=\Z^m$ with this group law is a subgroup of $\G$.

On $G_0^\#$, define the polynomial curve
\begin{equation}\label{introcurve}
 A_0(t)
 :=\exp\left(\sum_{i=1}^d t^iY_i\right)
 =(t,t^2,\ldots,t^d,0,\ldots,0),
 \qquad t\in\R.
\end{equation}
Thus $A_0(\Z)\subset G_0$. For the data of Theorem~\ref{main},
take $d=\max\{2,\step d_2\}$.
Section~\ref{sec:transfer} constructs a homomorphism
\[
 \pi:G_0':=\langle A_0(n):n\in\Z\rangle
 \longrightarrow\langle T_1,\ldots,T_{d_1}\rangle
\]
such that
\begin{equation}\label{introlifting}
 \pi(A_0(n)^{-1})
 =T_1^{P_1(n)}\cdots T_{d_1}^{P_{d_1}(n)}
 \qquad\text{for every }n\in\Z.
\end{equation}

Following the notation of \cite{IMMS}, fix a nonnegative
$\chi\in C_c^\infty(\R)$ supported in $[-2,2]$. For real
$N\ge1$ and $f:G_0\to\C$, define
\begin{equation}\label{smoothmean}
 M_N^\chi(f)(x)
 :=\sum_{n\in\Z}N^{-1}\chi(N^{-1}n)
 f(A_0(n)^{-1}\cdot x),
 \qquad x\in G_0.
\end{equation}
Since $\supp\chi\subseteq[-2,2]$, we have
$\chi(N^{-1}n)=0$ whenever $|n|>2N.$

For any function $f:G_0\to\C$ and any finitely supported
kernel $K:G_0\to\C$, we define their convolution by
\begin{equation}\label{introconvolution}
 \begin{aligned}
 (f*K)(x)
 &:=\sum_{g\in G_0}f(g^{-1}\cdot x)K(g)\\
 &=\sum_{y\in G_0}f(y)K(x\cdot y^{-1}),
 \qquad x\in G_0.
 \end{aligned}
\end{equation}
The second equality follows from the change of variables
$y=g^{-1}\cdot x$.
Since $G_0$ is generally noncommutative, the order of
multiplication in \eqref{introconvolution} is essential.

For each $N\ge1$, define the averaging kernel
\begin{equation}\label{introaveragingkernel}
 G_N^\chi(g)
 :=\sum_{n\in\Z}N^{-1}\chi(N^{-1}n)
 \one_{\{A_0(n)\}}(g),
 \qquad g\in G_0.
\end{equation}
By \eqref{introconvolution} and \eqref{introaveragingkernel},
$M_N^\chi f=f*G_N^\chi$.

Throughout the proof, we assume without loss of generality that
\begin{equation}\label{chinormalization}
 \int_{\R}\chi(t)\,dt=1.
\end{equation}
Indeed, if $\psi$ is a nonzero cutoff as above and
$c=\int_\R\psi$, then $c>0$ and $M_N^\psi=cM_N^{\psi/c}$.
The zero cutoff is trivial.

For $\tau>1$ we use the notation
\begin{equation}\label{lacunarynotation}
 \N:=\{0,1,2,\ldots\},\qquad
 D_\tau:=\{\tau^k:k\in\N\},\qquad M_k:=M_{\tau^k}^\chi .
\end{equation}

Finally, we recall the definition of the $\rho$-variation
seminorm. Let $1\le\rho<\infty$ and let $I$ be a nonempty
subset of $\R$. For a family of complex numbers
$(b_t)_{t\in I}$, define
\begin{equation}\label{variationdefinition}
 V^\rho(b_t:t\in I)
 :=\sup_{\substack{L\in\Z_+\\
                   t_0<\cdots<t_L\\
                   t_0,\ldots,t_L\in I}}
 \left(\sum_{j=1}^L
 |b_{t_j}-b_{t_{j-1}}|^\rho\right)^{1/\rho},
\end{equation}
with the convention that $V^\rho=0$ when $I$ is a singleton.
We also define the inhomogeneous $\rho$-variation norm by
\begin{equation}\label{inhomogeneousvariation}
 \cV^\rho(b_t:t\in I)
 :=\sup_{t\in I}|b_t|+V^\rho(b_t:t\in I).
\end{equation}

\begin{theorem}\label{discrete}
Let $d\ge2$ and $\step\ge1$ be arbitrary integers.
Let $G_0=G_0(d,\step)$, $A_0$ and $\chi$ be as above.
Then the discrete averaging operators $M_N^\chi$ defined
in \eqref{smoothmean} satisfy the following estimates.

\medskip
\noindent
$\rm (i)$ \emph{Maximal inequality.}
For every $1<p\le\infty$ and every $f\in\ell^p(G_0)$,
we have
\begin{equation}\label{max}
 \norm{\sup_{N\ge1}|M_N^\chi(f)|}_{\ell^p(G_0)}
 \lt_{\step,d,p,\chi}
 \norm{f}_{\ell^p(G_0)}.
\end{equation}

\medskip
\noindent
$\rm (ii)$ \emph{Variational inequality.}
For every $1<p<\infty$, $\tau>1$ and
\[
 \max\left\{p,\frac{p}{p-1}\right\}<\rho<\infty,
\]
we have
\begin{equation}\label{var}
 \norm{\cV^\rho(M_N^\chi(f):N\in D_\tau)}_{\ell^p(G_0)}
 \lt_{\step,d,p,\rho,\tau,\chi}
 \norm{f}_{\ell^p(G_0)}
\end{equation}
for every $f\in\ell^p(G_0)$.
\end{theorem}

In particular, taking $p=2$ in \eqref{var} and using
the notation in \eqref{lacunarynotation}, we obtain
\begin{equation}\label{varL2}
 \norm{\cV^\rho(M_kf:k\in\N)}_{\ell^2(G_0)}
 \lt_{\step,d,\rho,\tau,\chi}
 \norm{f}_{\ell^2(G_0)}
\end{equation}
for every $\rho>2$ and $\tau>1$. We briefly explain how the maximal inequality \eqref{max}
follows from the variational inequality \eqref{var}.
Fix a nonnegative $\chi_*\in C_c^\infty((-2,2))$ satisfying
$\int_\R\chi_*(t)\,dt=1$ and $\chi_*\ge c_*>0$ on $[-1,1]$.
For each $N\ge1$, choose $j\in\N$ such that $2N\le2^j<4N$.
Since $\supp\chi\subseteq[-2,2]$, whenever $\chi(n/N)\ne0$,
we have $|n|\le2N\le2^j$ and hence $\chi_*(2^{-j}n)\ge c_*$.
Consequently,
\[
 \frac1N\chi(n/N)
 \le\frac{4\|\chi\|_\infty}{c_*}\,2^{-j}\chi_*(2^{-j}n),
\]
which, by the definition of $M_N^\chi$ in \eqref{smoothmean},
implies
\[
 \sup_{N\ge1}|M_N^\chi f|
 \le\frac{4\|\chi\|_\infty}{c_*}
 \sup_{j\ge0}M_{2^j}^{\chi_*}(|f|)
 \lt_\chi\cV^\rho(M_{2^j}^{\chi_*}(|f|):j\ge0).
\]
For $1<p<\infty$, applying \eqref{var} with cutoff $\chi_*$,
$\tau=2$ and any fixed $\rho>\max\{p,p/(p-1)\}$ gives
\eqref{max}. For $p=\infty$, the estimate follows directly from
\[
 \frac1N\sum_{n\in\Z}\chi(n/N)
 \le\frac{4N+1}{N}\|\chi\|_\infty\le5\|\chi\|_\infty.
\]
As shown in Sections~\ref{sec:calderon}
and~\ref{sec:ae-convergence}, \eqref{max} and the special case
\eqref{varL2} suffice for Theorem~\ref{main}.

\subsection{Historical background and the Furstenberg--Bergelson--Leibman conjecture}
\label{subsec:FBLhistory}

Furstenberg's proof \cite{Furstenberg} of Szemer\'edi's theorem
\cite{Szemeredi} relates arithmetic progressions to multiple recurrence.
For a measure-preserving transformation $T$ and a set $E$ with
indicator $\one_E$, the identity
\[
 \int_E \frac1N\sum_{n=1}^N\prod_{j=1}^k \one_E(T^{jn}x)\,d\mu(x)
 =\frac1N\sum_{n=1}^N
 \mu(E\cap T^{-n}E\cap\cdots\cap T^{-kn}E)
\]
connects a multiple ergodic average to the frequency of returns to $E$.
Furstenberg and Katznelson \cite{FKatz} extended multiple recurrence
to commuting transformations, Bergelson and Leibman \cite{BLpoly}
to polynomial iterates, and Leibman \cite{Lrec} to nilpotent actions.
The pointwise problem asks for convergence of the average inside
the integral at almost every $x$.

Austin \cite[p.~6662]{AustinWalsh} reports that Furstenberg
had raised the corresponding question of norm convergence in person.
Bergelson \cite[Question~9]{Bergelson96}
asked for both norm and pointwise convergence for commuting
transformations with polynomial iterates. Bergelson and Leibman
\cite[Section~5.5]{BLRoth} formulated the one-parameter nilpotent
conjecture. For rectangles we follow Bourgain, Mirek, Stein and
Wright \cite[Conjecture~1.20]{BMSW}.

\medskip
\noindent\textbf{Furstenberg--Bergelson--Leibman conjecture.}
Let $d,k,r$ be positive integers. Let $T_1,\ldots,T_d$ be invertible
measure-preserving transformations of a probability space
$(X,\mathcal B(X),\mu)$ generating a nilpotent group.
Let $P_{i,j}\in\Z[m_1,\ldots,m_r]$ for $1\le i\le d$ and
$1\le j\le k$. Write $\mathbf m=(m_1,\ldots,m_r)$ and, for
$\mathbf M=(M_1,\ldots,M_r)\in\Z_+^r$, set
$R_{\mathbf M}=\prod_{\nu=1}^r\{1,\ldots,M_\nu\}$.
For every $f_1,\ldots,f_k\in L^\infty(X)$, the averages
\begin{equation}\label{eq:FBLrect}
 \mathcal A_{\mathbf M}(f_1,\ldots,f_k)(x)
 :=\frac{1}{|R_{\mathbf M}|}
 \sum_{\mathbf m\in R_{\mathbf M}}
 \prod_{j=1}^k f_j\!\left(
 T_1^{P_{1,j}(\mathbf m)}\cdots T_d^{P_{d,j}(\mathbf m)}x\right)
\end{equation}
\emph{converge for $\mu$-almost every $x\in X$ as
$\min_{1\le\nu\le r}M_\nu\to\infty$.}

\medskip
The exceptional null set must work for all relative rates of growth
of the side lengths. The case $M_1=\cdots=M_r$ is called \emph{diagonal}.
The averages are \emph{linear} for $k=1$, regardless of polynomial degree.
Theorem~\ref{main} treats $k=r=1$ for arbitrary $d$ and step.

\medskip
\noindent\textbf{Norm convergence.}
For $k=r=1$, the mean ergodic theorem of Bergelson and Leibman
\cite[Theorem~C]{BLRoth} gives the $L^2$ convergence in
Theorem~\ref{main} for every finite nilpotency class.
On probability spaces, Walsh \cite[Theorem~5.1]{Walsh} proved
$L^2$ convergence for the full family in \eqref{eq:FBLrect}
along every F{\o}lner sequence in $\Z^r$, in particular along
rectangles with $\min_\nu M_\nu\to\infty$.
Norm convergence alone guarantees almost everywhere convergence
only along a subsequence.

\medskip
\noindent\textbf{One function and commuting transformations.}
For $k=1$, write $f=f_1$ and $P_i=P_{i,1}$. Birkhoff's ergodic
theorem \cite{Birkhoff} gives the case $d=r=1$ with $P_1(n)=n$.
The problem of pointwise convergence along arithmetic sequences
goes back to questions of Bellow \cite{Bellow} and Furstenberg
\cite{FurstQuestion}. Bourgain proved almost everywhere convergence
along every polynomial $P\in\Z[n]$ for $f\in L^p(X)$,
$1<p<\infty$ \cite[Theorem~1]{Bourgain}.
See also his earlier results \cite{BourgainMax,BourgainLp}.
At $p=1$,
Buczolich and Mauldin \cite{BM} showed that convergence can fail
along the squares, and LaVictoire \cite{LaVictoire} extended
this result to all powers $n^q$, $q\ge2$.

Mirek and Trojan \cite[Theorem~A]{MT} proved almost
everywhere convergence
in \eqref{eq:FBLrect} for commuting $T_i$ and arbitrary polynomial
mappings $(P_1,\ldots,P_d)\colon\Z^r\to\Z^d$ in the diagonal case
$M_1=\cdots=M_r=N$. Their discrete maximal estimate
\cite[Theorem~D]{MT} is uniform in the polynomial coefficients.
For variation estimates, see Krause \cite{Krause} for one transformation
and Mirek, Stein and Trojan \cite{MST} for polynomial mappings.
See also the jump inequalities in \cite{MSZ} and the oscillation
inequalities in \cite{MSWosc}.

For independently growing side lengths, Dunford \cite{Dunford}
treated discrete averages and Zygmund \cite{Zygmund} treated
the analogous averages for flows. For the discrete theorem with
$d=r$ and $P_i(\mathbf m)=m_i$, without a commutativity assumption,
see \cite[Theorem~1.5]{MSWosc}.
Still assuming $d=r$, suppose the $T_i$ commute and each
$P_i(\mathbf m)=Q_i(m_i)$ depends only on the $i$th variable.
In this case the averages factor into one-parameter averages.
Mirek, Szarek and Wright \cite[Theorem~1.25 and the remarks
following it]{MSWosc} attribute the resulting pointwise theorem
to Bourgain and give a proof using oscillation inequalities.
For a single transformation $T$ and $P(m_1,m_2)=m_1m_2$, we have
$T^{m_1m_2}=(T^{m_2})^{m_1}$. The transformation iterated in $m_1$
now depends on $m_2$, so the same factorization fails in general.
Bourgain, Mirek, Stein and Wright \cite[Theorem~1.11]{BMSW}
developed a multi-parameter circle method to prove rectangular
pointwise convergence for one transformation and arbitrary
$P\in\Z[m_1,\ldots,m_r]$.

More recently, Hejna-{\L}y\.zwa, Kim, Langowski, Mirek,
Wright, and the author \cite[Theorems~1.7 and~1.8]{HKLMSW}
resolved the multi-parameter Bellow--Furstenberg problem
for all positive integers $d$ and $r$. For $k=1$ and
commuting $T_i$, they proved almost everywhere convergence in
\eqref{eq:FBLrect} for $f\in L^p(X)$, $1<p<\infty$, as
$\min_\nu M_\nu\to\infty$. 

\medskip
\noindent\textbf{Several functions.}
For a single transformation $T$ on a probability space and
bounded $f_1,f_2$, Bourgain's
double recurrence theorem \cite{BourgainDouble} gives almost
everywhere convergence of
\[
 \frac1N\sum_{n=1}^N f_1(T^{an}x)f_2(T^{bn}x),
 \qquad a,b\in\Z.
\]
For distal systems, Lesigne \cite[p.~604]{Lesigne} had obtained
this conclusion under the assumption that $T^a$, $T^b$ and
$T^{a-b}$ are ergodic.
See also Lacey's bilinear maximal inequality on $\R$ \cite{Lacey}.
For the iterates $n,-n$, Berkson and Demeter
\cite[Corollary~1.4]{BD} proved almost everywhere convergence on
arbitrary measure spaces for $f_i\in L^{p_i}$ with
$1<p_1,p_2<\infty$ and $1/p_1+1/p_2<3/2$.
On complete probability spaces, Do, Oberlin and Palsson
\cite[Theorem~1.2]{DOP} obtained variation estimates of
sufficiently large order in this range.

Krause, Mirek and Tao \cite[Theorem~1.17]{KMT} proved pointwise
convergence of
the Furstenberg--Weiss averages with iterates $n$ and $P(n)$ for
every $P\in\Z[n]$ of degree at least two. Their theorem applies on
$\sigma$-finite measure spaces to $f_i\in L^{p_i}(X)$ with
$1<p_1,p_2<\infty$ and $1/p_1+1/p_2\le1$.

Taking $r=1$, $d=k$, $P_{j,j}=Q_j$ and $P_{i,j}=0$ for $i\ne j$
in \eqref{eq:FBLrect} gives
\begin{equation}\label{eq:FBLdistinct}
 \frac1N\sum_{n=1}^N\prod_{j=1}^k f_j(T_j^{Q_j(n)}x).
\end{equation}
Kosz, Mirek, Peluse, Wan and Wright \cite[Theorem~1.3]{KMPWW}
proved almost everywhere convergence in \eqref{eq:FBLdistinct} for any number
of commuting transformations and bounded functions, provided that
the polynomials $Q_1,\ldots,Q_k$ have pairwise distinct degrees.
Their multilinear circle method combines a multilinear Weyl
inequality on the minor arcs with an extension of the
Ionescu--Wainger multiplier theorem. In \eqref{eq:FBLdistinct}
each $f_j$ is evaluated along powers of a single transformation
$T_j$.

\medskip
\noindent\textbf{One function and nilpotent transformations.}
For $k=r=1$, the elements of a polynomial sequence need not commute.
Magyar, Stein and Wainger \cite{MSWnil} proved an $\ell^2$
maximal inequality for averages along certain polynomial sections
of quotients of nilpotent groups of arbitrary step.
In the step-two setting, Ionescu, Magyar, Stein and Wainger
\cite{IMSW} treated special mappings of degree at most two,
and Ionescu, Magyar and Wainger \cite{IMW} proved $\ell^2$ bounds
for discrete singular Radon transforms along general polynomial sequences.
Ionescu, Magyar, Mirek and Szarek \cite[Theorem~1.2]{IMMS}
established the pointwise and maximal ergodic theorems for
arbitrary one-variable polynomials in the step-two setting.
Their proof applies the circle method first in the central variables
and exploits cancellation in high powers of $R^*R$ for suitable
convolution operators $R$.

In this paper, we prove Theorem~\ref{main}, which extends
both results to groups of \emph{arbitrary finite nilpotency class}.
More precisely, on any $\sigma$-finite measure space, both the
one-sided and symmetric averages \emph{converge almost everywhere}
and in $L^p(X)$ for every $f\in L^p(X)$ with $1<p<\infty$.
Moreover, the maximal inequality holds throughout the range
$1<p\le\infty$, with a constant independent of the coefficients
of the underlying polynomials.
In particular, Theorem~\ref{main}
settles the Furstenberg--Bergelson--Leibman conjecture
\eqref{eq:FBLrect} in the case $k=r=1$ for an arbitrary number 
$d$ of transformations.  Indeed, write $P_i=P_{i,1}$ and set $c_i=P_i(0)$,
$C_i=T_1^{c_1}\cdots T_i^{c_i}$, with $C_0=\mathrm{Id}$.
Putting $S_i=C_{i-1}T_iC_{i-1}^{-1}$, we have
\[
 T_1^{P_1(n)}\cdots T_d^{P_d(n)}
 =S_1^{P_1(n)-c_1}\cdots S_d^{P_d(n)-c_d}C_d.
\]
Since the $S_i$ belong to the same nilpotent group and $C_d$
preserves $\mu$, the almost everywhere convergence of the averages
in~\eqref{eq:FBLrect} for $k=r=1$ follows from the one-sided
assertion of Theorem~\ref{main} applied at $C_d x$.

\subsection{Idea of proof}

We first realize all the polynomial orbits in the theorem as
images of a single curve. The main analytic question is then
how to smooth the averages along this curve without losing the
arithmetic information that persists at large scales. We use
the circle method to estimate the smoothing error. We then
control variation on $\ell^2$ and use positivity and
interpolation to pass to $\ell^p$.

\medskip
\noindent\textbf{Lifting the polynomial orbit.}
To see why a single curve suffices, first replace the $T_i$
by the generators $a_i$ of the free nilpotent group of class
at most $\step$ on $d_1$ generators. This group embeds in a
simply connected nilpotent Lie group, where we can write
$a_i=\exp U_i$. We can recover the original transformations
at the end by the homomorphism $a_i\mapsto T_i$.

Apply the Baker--Campbell--Hausdorff (BCH) formula to the
product of the powers $a_i^{P_i(n)}=\exp(P_i(n)U_i)$. By
multilinearity, a bracket of length $b$ has a coefficient
of degree at most $bd_2$. Brackets of length greater than
$\step$ vanish, and the conditions $P_i(0)=0$ rule out a
constant term. Thus
\[
 \log\!\left((a_1^{P_1(n)}\cdots a_{d_1}^{P_{d_1}(n)})^{-1}\right)
 =\sum_{j=1}^d n^j Z_j,\qquad d=\max\{2,\step d_2\},
\]
for some Lie algebra elements $Z_j$. Comparing this expression
with $\log A_0(n)=\sum_{j=1}^d n^jY_j$ suggests sending $Y_j$
to $Z_j$. Freeness gives the corresponding Lie algebra
homomorphism, and BCH makes its exponential a group homomorphism.
It sends $A_0(n)$ to the inverse product above, so the subgroup
generated by the $A_0(n)$ maps into the group generated by the
$a_i$. Composing this restriction with $a_i\mapsto T_i$ gives
\[
 \pi(A_0(n)^{-1})=T_1^{P_1(n)}\cdots T_{d_1}^{P_{d_1}(n)}.
\]
The coefficients of the polynomials enter only through $\pi$.
Since all the translations in the discrete averages belong to
$G_0'=\langle A_0(n):n\in\Z\rangle$, the estimates on $G_0$
restrict to $G_0'$ by extending functions by zero.
Calder\'on's transference argument \cite{Calderon}, applied
to the action of $G_0'$ through $\pi$, then gives the
corresponding estimates on $X$. We are thus led to study
\[
 M_N^\chi f(x)=\frac1N\sum_{n\in\Z}\chi(n/N)f(A_0(n)^{-1}x),
 \qquad x\in G_0,\quad N\ge1,
\]
where $\chi$ is nonnegative, smooth, supported in $[-2,2]$
and normalized by $\int_\R\chi=1$.

\medskip
\noindent\textbf{The nilpotent circle method.}
On the additive group $\Z^m$ one can study an average through
its Fourier multiplier. On $G_0$ the coordinate exponentials
generally fail to be group characters, so the coordinate Fourier
transform does not turn group convolution into multiplication.
Following the high-order $T^*T$ argument of \cite[Section~5]{IMMS},
we first compose the operators in physical space.

Write $M=M_N^\chi$. Since $M^*$ averages $f(A_0(s)x)$,
the argument of $f$ in $MM^*$ is
$A_0(s)A_0(t)^{-1}x=(A_0(t)A_0(s)^{-1})^{-1}x$.
Thus $(MM^*)^r$ averages $f(\widetilde D_r(t,s)^{-1}x)$, where
\begin{equation}\label{wordintro}
 \widetilde D_r(t,s)
 :=A_0(t_1)A_0(s_1)^{-1}\cdots A_0(t_r)A_0(s_r)^{-1}.
\end{equation}
The coordinate Fourier transform of this kernel is a single
normalized exponential sum in $2r$ variables with phase
$-\xi\cdot\widetilde D_r(t,s)$ at frequency $\xi\in(\R/\Z)^m$.
Assign weight $j$ to $Y_j$ for $1\le j\le d$ and add weights
under bracketing. Each coordinate of $\widetilde D_r$ is then
homogeneous of its assigned weight. Increasing $r$ adds variables
while keeping the number and degrees of the polynomials fixed.

To see how the extra variables improve the rank estimate,
observe that the derivatives $j!Y_j$ of $\log A_0$ at zero,
$1\le j\le d$, generate $\g$. The criterion of Christ,
Nagel, Stein and Wainger \cite[Example~8.5 and Theorem~8.8]{CNSW}
implies that $(t_1,\ldots,t_m)\mapsto A_0(t_1)\cdots A_0(t_m)$
has rank $m=\dim\g$ at some point. Since this map is the
restriction of $\widetilde D_m$ to $s_1=\cdots=s_m=0$, the
full map also has rank $m$ there.

Take $r=Bm$ and split the product into $B$ blocks of $m$ pairs.
With all other blocks fixed, the full map is obtained from
one block by left and right translations, whose differentials
are invertible.
Consequently, rank can drop only if every block loses rank.
This imposes a nontrivial polynomial equation on each of $B$
disjoint sets of variables. In particular, for each degree the
set where the gradients of the coordinates of that degree are
linearly dependent has complex dimension at most $2r-B$.

With this rank estimate, the argument of Browning and Heath-Brown
\cite[Lemmas~4.1 and~6.1]{BH} shows that a large sum forces
simultaneous rational approximations to the components
$\xi_\alpha$ corresponding to degrees at least two.
On each residue class modulo the common denominator, the
rational parts of the phase are constant modulo one. The linear coordinate $\sum_i(t_i-s_i)$ then
yields $2r$ geometric sums by summation by parts. Unless
the linear frequency is also close to a rational with the
same denominator, each sum gives a saving. For any prescribed
$A>0$, choosing $r$ sufficiently large in terms of $A$ gives
a bound of order $N^{-A}$ for the normalized sum outside
the resulting neighborhoods of rational frequencies.

On each of these major arcs, splitting the sum into residue
classes gives a Gauss sum times an oscillatory integral as
the leading term. For sufficiently small fixed $\eta>0$,
Fourier inversion gives the kernel $\mathsf B_{N,r}$ of
$(MM^*)^r$ in the form
\[
 \mathsf B_{N,r}(x)=\mathsf B_{N,r}^\#(x)
 \sum_{\substack{q\le N^\eta\\a/q\ {\rm reduced}}}
 \widetilde G_r(a/q)e(a\cdot x/q)+\mathrm{Err}_N(x).
\]
Here $e(t)=\exp(2\pi i t)$, and $a$ ranges over residue vectors
modulo $q$ with $\gcd(q,a_1,\ldots,a_m)=1$. The Gauss sum
$\widetilde G_r(a/q)$ is the average of
$e(-a\cdot\widetilde D_r/q)$ over all $2r$ variables modulo $q$.
The smooth factor $\mathsf B_{N,r}^\#$ is the same for every
$a/q$. It is the normalized dilate at scale $N$ of a fixed
compactly supported $C^1$ probability density. We fix $r$
large enough that, for some $c_0>0$,
\[
 \|\mathrm{Err}_N\|_{\ell^1(G_0)}\lt N^{-c_0},
 \qquad
 \sum_{q\ge1}\ \sum_{a/q\ {\rm reduced}}
 q\,|\widetilde G_r(a/q)|<\infty.
\]

\medskip
\noindent\textbf{From rational frequencies to residue classes.}
We now use this expansion to determine which translations
change the kernel very little. On $\Z^m$, translating a
function by $y$ multiplies its Fourier transform at $a/q$
by $e(-a\cdot y/q)$. This factor equals one for $y\in q\Z^m$.

On $G_0$, the same observation applies directly to the
periodic factor in the kernel expansion. Indeed, since
the group law has integer coefficients,
\[
 y\equiv0\pmod q
 \quad\Longrightarrow\quad
 e\big(a\cdot(y^{-1}x)/q\big)=e(a\cdot x/q).
\]
The smooth factor $\mathsf B_{N,r}^\#$, on the other hand,
changes little under \emph{any} translation sufficiently
small compared with $N$.
These two observations suggest a natural choice of
translations. Fix a dyadic integer $S\ge1$ and require that
\[
 y\equiv0\pmod q\quad(1\le q\le S),
 \qquad |y_\alpha|\lt (N/S)^{w_\alpha}
 \quad\text{for every }\alpha,
\]
where $w_\alpha$ is the weight of the coordinate $\alpha$.

The first condition preserves every periodic factor with
denominator at most $S$. By the $C^1$ regularity of the
smooth factor after rescaling, the second condition limits
its change in $\ell^1$ to $O(S^{-1})$. For $q>S$ we use
the decay of the Gauss sums. Together these bounds give
\[
 \begin{aligned}
 \|\mathsf B_{N,r}(y^{-1}\cdot)-\mathsf B_{N,r}\|_1
 &\lt S^{-1}+\sum_{q>S}\sum_{a/q\ {\rm reduced}}
          |\widetilde G_r(a/q)|+N^{-c_0}\\
 &\lt S^{-1}+N^{-c_0}.
 \end{aligned}
\]
In the last step we used $1\le q/S$ for $q>S$ and the
summability of the Gauss sums with weight $q$.

More generally, consider a signed sum of translations
\[
 T_K f(x)=\sum_{y\in G_0}K(y)f(y^{-1}x).
\]
In the abelian case, cancellation at rational frequencies
can be detected through the identity
\[
 \widehat K(a/q)
 =\sum_{b\bmod q}e(-a\cdot b/q)
                   \sum_{y\equiv b\ (q)}K(y).
\]
On $G_0$ the kernel of $T_K(MM^*)^r$ is
$\sum_y K(y)\mathsf B_{N,r}(y^{-1}x)$. For fixed $x$,
translations in the same residue class modulo $q$ yield
identical periodic factors at $a/q$. Only the smooth factor
in the main term varies within a class.

Suppose $\|K\|_1\lt1$ and $K$ is supported at scale $t$,
meaning that $|y_\alpha|\lt t^{w_\alpha}$ on its support,
with $1\le t\le N$. In each occupied class we evaluate the
smooth factor at a single representative from the support.
This costs $O(t/N)$ in $\ell^1$ and allows us to sum $K(y)$
within each class. We therefore measure cancellation by
a number $\delta\ge0$ such that
\[
 \sum_{b\in(\Z/q\Z)^m}\left|\sum_{y\equiv b\ (q)}K(y)\right|
 \lt q\delta\qquad(q\ge1).
\]
The weight $q$ is absorbed by the Gauss sum estimate.
To use the same expansion for $M$ and $M^*$, we take one
extra pair of factors, since $(M^*M)^{r+1}=M^*(MM^*)^rM$.
Repeated applications of Cauchy--Schwarz then give
\[
 \|T_KM\|_{2\to2}+\|T_KM^*\|_{2\to2}
 \lt \big(\delta+t/N+N^{-c_0}\big)^{1/(2r+3)}.
\]
The three terms come from the class sums, the change in the
smooth factor and the error in the expansion, respectively.
The same bound holds for averages at any scale at least $N$.

\medskip
\noindent\textbf{A positive approximation.}
The translations used to smooth $M_N^\chi$ are chosen to satisfy
$y\equiv0\pmod q$ for all $q\le S$, or equivalently,
\[
 y\in H_{Q_S},\qquad
 H_Q:=Q\Z^m,\qquad Q_S:=\lcm(1,\ldots,S).
\]
For the weights we use the density $\mathsf B_{1,r}^\#$
from the major arc expansion. We dilate it to scale $N/S$,
restrict it to $H_{Q_S}$ and normalize its sum to one.
Denote the resulting probability kernel by $p_{N/S}^{Q_S}$.

Fix $\tau>1$ and write $N=\tau^k$ and $M_k=M_N^\chi$.
For a sufficiently large integer $C_\tau$, set
$k_S=C_\tau S^2$ and define
\[
 \mathcal A_{k,S}f(x)
 :=\sum_{y\in H_{Q_S}}p_{N/S}^{Q_S}(y)M_kf(y^{-1}x),
 \qquad k\ge k_S.
\]
This choice ensures that $\tau^{k_S}\ge(2S Q_{2S})^4$,
so the smoothing scale $N/S$ is large compared with the
lattice spacing even for the next modulus $Q_{2S}$.
For $k<k_S$, we simply set $\mathcal A_{k,S}=M_k$.

This averaging leaves $M_kf$ unchanged for $f$ periodic
modulo any $q\le S$. For $k\ge k_S$ write
$M_k-\mathcal A_{k,S}=T_KM_k$, where
$K=\delta_0-p_{N/S}^{Q_S}$ and $\delta_0$ is unit mass at the
identity. For $q\le S$ every class sum of $K$ vanishes, since
both probabilities are supported on the zero class. For $q>S$
the sum of the absolute class sums is at most
$\|K\|_1\le2\le2q/S$. Taking $\delta=1/S$ and $t=N/S$ gives,
for some $c>0$,
\[
 \sup_{k\ge0}\|M_k-\mathcal A_{k,S}\|_{2\to2}\lt S^{-c}.
\]

The weights are nonnegative, so
$|\mathcal A_{k,S}f|\le\mathcal A_{k,S}|f|$. This positivity
will be essential for obtaining estimates for $p$ close to one.

\medskip
\noindent\textbf{Separating the arithmetic and analytic parts.}
A small error at each scale can still oscillate indefinitely
as $k$ varies. We therefore fix the averaging scale $\tau^k$
and telescope in the approximation parameter $S$,
\[
 M_k=\mathcal A_{k,1}+\sum_{S=1,2,4,\ldots}D_{k,S},
 \qquad D_{k,S}:=\mathcal A_{k,2S}-\mathcal A_{k,S}.
\]
For fixed $k$, the sum is finite since $\mathcal A_{k,S}=M_k$
once $k<k_S$. Comparing each of the two approximations with
$M_k$ gives $\|D_{k,S}\|_{2\to2}\lt S^{-c}$. To sum in $S$,
we need to retain this decay when taking variation in $k$.

In the classical major arc approximation only the oscillatory
integral varies with the scale. The Gauss sum remains fixed.
We seek the same separation for the operators themselves.

Suppose first that $k\ge k_{2S}$, so both approximations
are smoothed. Since $Q_S\mid Q_{2S}$, we can use the common
modulus $Q=Q_{2S}$. Every $x\in G_0$ has a
unique representation
\[
 x=bh,\qquad b\in\{0,\ldots,Q-1\}^m,\quad h\in H_Q.
\]
Thus $b$ represents the residue of $x$ in the finite quotient
$J_Q:=G_0/H_Q$, while $h$ describes its position within the
corresponding coset.

To separate these two variables, write $n=Qj+u$ with
$0\le u<Q$. Since $A_0$ has integer polynomial coordinates
and $A_0(0)=0$, we have
\[
 A_0(Qj+u)\equiv A_0(u)\pmod Q,\qquad A_0(Qj)\in H_Q.
\]
We keep $u$ in the congruence conditions, where it determines
the residue exactly. In the smooth factors we can replace
$Qj+u$ by $Qj$ at little cost, since $u<Q$ and $Q$ is small
compared with the smoothing scale.

For $L=S,2S$, averaging over $u$ and the admissible residues
of the smoothing translations gives a finite averaging matrix
$P_L$ acting on $b$. Averaging over $j$ gives a smooth
convolution operator $W_{k,L}$ acting on $h$. Thus
\[
 \mathcal A_{k,L}=P_L\otimes W_{k,L}+E_{k,L},
 \qquad L=S,2S,
\]
where the operator norms of the errors are summable in $k$.
The crucial point is that \emph{the matrix $P_L$ is independent
of $k$}. All dependence on the averaging scale in the main
term is now confined to the subgroup average $W_{k,L}$.

\medskip
\noindent\textbf{Obtaining decay in the variation estimate.}
For $k\ge k_{2S}$, we split the main term of $D_{k,S}$ as
\[
 P_{2S}\otimes W_{k,2S}-P_S\otimes W_{k,S}
 =(P_{2S}-P_S)\otimes W_{k,2S}
   +P_S\otimes(W_{k,2S}-W_{k,S}).
\]
As $\|D_{k,S}\|_{2\to2}\lt S^{-c}$ and the error norms sum
to $O_\tau(S^{-c})$, the left-hand side has norm $O_\tau(S^{-c})$.
Testing on functions constant in one variable at a time
recovers this decay for both differences on the right,
\[
 \|P_{2S}-P_S\|_{2\to2}\lt_\tau S^{-c},\qquad
 \|W_{k,2S}-W_{k,S}\|_{2\to2}\lt_\tau S^{-c}.
\]

Indeed, both matrices preserve constants. For $f\in\ell^2(H_Q)$,
applying the difference of the tensor products to $\one\otimes f$
therefore gives $\one\otimes(W_{k,2S}-W_{k,S})f$.
To isolate $P_{2S}-P_S$, we reverse the roles of the
variables. Since $\one\notin\ell^2(H_Q)$, we use the
F\o lner property to choose finite nonempty sets
$E\subseteq F\subset H_Q$ with $|F|\le2|E|$ such that both
subgroup averages of $\one_F$ equal one on $E$. Testing on
$v\otimes\one_F$ with $v\in L^2(J_Q)$ thus gives
$(P_{2S}-P_S)v$ at every $h\in E$, at a cost of at most
$(|F|/|E|)^{1/2}\le\sqrt2$.

Since the matrices are independent of $k$, we can apply
them first and estimate variation only in the subgroup
variable. Consider the second term and put
$R_k:=W_{k,2S}-W_{k,S}$. Its kernel $r_k$ has sum zero
because both averages have mass one. For $k\le l$, we may
therefore subtract $R_l^*f(x)$ inside the sum to obtain
\[
 R_kR_l^*f(x)=\sum_{y\in H_Q}r_k(y)
 \big(R_l^*f(y^{-1}x)-R_l^*f(x)\big).
\]
Here $y$ is restricted to scale $\tau^k$, whereas the kernel
of $R_l^*$ is smooth at scale $\tau^l$. Thus the difference
in parentheses has $\ell^2$ norm at most a constant times
$S^C(\tau^k/\tau^l)\|f\|_2$. Since $\|r_k\|_1\le2$, this gives
decay in $l-k$. Taking adjoints for $k>l$ and combining with
the individual operator bounds gives
\[
 \|R_kR_l^*\|_{2\to2}
 \lt_\tau\min\{S^{-2c},S^C\tau^{-|k-l|}\}.
\]

For fixed $k$, only $O_\tau(1+\log S)$ nearby indices $l$
require the first bound. Beyond this range the second bound
decreases geometrically from $O(S^{-2c})$. Schur's test
therefore gives a bound of order $S^{-c}\sqrt{1+\log S}$ for
the square function $(\sum_{k\ge k_{2S}}|R_kf|^2)^{1/2}$
on $\ell^2$. This controls variation of order $\rho_0>2$,
since each value occurs in at most two increments along
any increasing list and $\|\cdot\|_{\ell^{\rho_0}}\le
\|\cdot\|_{\ell^2}$.

In the first term, $W_{k,2S}$ has mass one. We recover
cancellation by subtracting the average over the dyadic
cube containing the point at scale comparable to $\tau^k$.
The difference annihilates constants, and the small boundary
property of the cubes allows a similar almost orthogonality
argument. L\'epingle's martingale inequality \cite{Lepingle}
controls the variation of the dyadic averages themselves.
The resulting variation bound for $W_{k,2S}$ is of order
$\sqrt{1+\log S}$. Multiplying by the norm of $P_{2S}-P_S$
gives the same decay as in the second term, where $P_S$
is a contraction and the gain comes from $R_k$.

It remains to consider $k_S\le k<k_{2S}$, where
$D_{k,S}=M_k-\mathcal A_{k,S}$. Only one of the two averages
has been smoothed, so we can no longer compare two smooth
kernels. Instead, we exploit cancellation in the
\emph{increments} of $D_{k,S}$. On each arithmetic progression
$n\equiv u\pmod q$ the averaging weight has mass
\[
 \sum_{n\equiv u\ (q)}\tau^{-k}\chi(n/\tau^k)
 =\frac1q+O(\tau^{-k}).
\]
The leading term $1/q$ is independent of $k$. For
$\mathcal A_{k,S}$, the smoothing kernel also distributes
its mass, to leading order, uniformly over the residues
of $H_{Q_S}$ modulo $q$. Thus the leading masses of $M_k$
and $\mathcal A_{k,S}$ on a given residue class may differ,
but neither depends on $k$. They therefore cancel separately
in the increment
\[
 D_{b,S}-D_{a,S}
 =(M_b-M_a)-(\mathcal A_{b,S}-\mathcal A_{a,S}).
\]

These are precisely the increments that enter the
Rademacher--Menshov inequality \cite[Lemma~2.1]{MST}.
For $s\ge0$, let $\mathcal I_s$ consist of the dyadic
intervals $I=[a,b)$ of length $2^s$ with
$k_S\le a<b<k_{2S}$, and put $U_I:=D_{b,S}-D_{a,S}$.
Grouping the increments by length gives
\[
 \|V^{\rho_0}(D_{k,S}f:k_S\le k<k_{2S})\|_2
 \lt\sum_s
 \left\|\left(\sum_{I\in\mathcal I_s}|U_I f|^2\right)^{1/2}
 \right\|_2.
\]

Estimating each $U_I$ separately would cost a factor
$|\mathcal I_s|^{1/2}$, of order $S$ when $s=0$.
To avoid this loss, we use almost orthogonality.
For each $s$ with $\mathcal I_s\ne\varnothing$, put
$Tf=(U_I f)_{I\in\mathcal I_s}$.
The square function is the pointwise $\ell^2$ norm of $Tf$,
and the $(I,I')$ entry of $TT^*$ is $U_IU_{I'}^*$.
Schur's test therefore gives
\[
 \left\|\left(\sum_{I\in\mathcal I_s}|U_I f|^2\right)^{1/2}
 \right\|_2^2
 \le\left(\max_{I\in\mathcal I_s}
 \sum_{I'\in\mathcal I_s}\|U_IU_{I'}^*\|_{2\to2}\right)
 \|f\|_2^2.
\]
For $I=[a,b)$ and $I'=[l,j)$ with $a<b\le l<j$, the
individual estimates $\|U_I\|_{2\to2}\lt S^{-c}$ already
give $\|U_IU_{I'}^*\|_{2\to2}\lt S^{-2c}$. To sum in $I'$,
we also need decay in the gap $l-b$. Let $K$ be the kernel
of the earlier increment $U_I$. After cancellation of the
arithmetic main terms, summing the errors over residue
classes gives
\[
 \sum_{z\in J_q}\left|\sum_{y\equiv z\ (q)}K(y)\right|
 \lt qSQ_S\tau^{-a}\le q\tau^{-3a/4},
\]
since $SQ_S\le\tau^{k_S/4}$ and $a\ge k_S$.

The kernel $K$ is supported at scale $\tau^b$, while the
averages in the later increment have scales at least
$\tau^l$. Applying the cancellation estimate with
$\delta=\tau^{-3a/4}$, $t=\tau^b$ and $N=\tau^l$ gives,
for $i=l,j$,
\[
 \|T_KM_i^*\|_{2\to2}
 \lt\left(\tau^{-3a/4}+\tau^{-(l-b)}
              +\tau^{-c_0l}\right)^{1/(2r+3)}
 \lt_\tau\tau^{-\gamma(l-b)}
\]
for some $\gamma>0$, since
$l-b\le k_{2S}-k_S=3k_S\le3a$ and $l-b\le l$.

Since $\mathcal A_{i,S}$ is a probability average of
translates of $M_i$, taking adjoints places an extra
contraction to the right of $M_i^*$. The same estimate
thus holds for $T_K\mathcal A_{i,S}^*$. Recalling that
$D_{i,S}=M_i-\mathcal A_{i,S}$, we obtain
\[
 \|U_IU_{I'}^*\|_{2\to2}
 =\|T_K(D_{j,S}-D_{l,S})^*\|_{2\to2}
 \lt_\tau\min\{S^{-2c},\tau^{-\gamma(l-b)}\}.
\]

The gaps are multiples of $2^s$, so for each $I$ only
$O_\tau(1+2^{-s}\log S)$ intervals require the first bound.
The second is geometrically summable beyond this range.
Schur's test gives a square-function bound of order
$S^{-c}(1+2^{-s/2}\sqrt{\log S})$. Since $2^{-s/2}$ is
summable and the range has length $3C_\tau S^2$, summing
over the $O_\tau(1+\log S)$ dyadic lengths costs at most
a logarithmic factor.

Including the initial value at $k_S$, combining the two
ranges and recalling that $D_{k,S}=0$ for $k<k_S$, we obtain
\[
 \|\cV^{\rho_0}(D_{k,S}f:k\ge0)\|_2
 \lt_{\rho_0,\tau}(1+\log S)S^{-c}\|f\|_2,\qquad 2<\rho_0<\infty.
\]
The logarithmic loss is harmless since this bound is summable
over dyadic $S$.

\medskip
\noindent\textbf{$\ell^{p}$ estimates.}
To reach the full range of $p$, we use positivity to estimate
the maximal function of each approximation $\mathcal A_{k,S}$.
Following Bourgain \cite[Lemma~7.32]{Bourgain} and Ionescu,
Magyar, Mirek and Szarek \cite[Section~9.2]{IMMS}, we take
$f\ge0$ and restrict the maximum to finitely many scales.
Partition the set $E$ where this maximum exceeds $\lambda>0$
into disjoint sets $E_i$ by assigning each point to a
maximizing index $i$. Then
\[
 \lambda |E|\le\sum_i\langle \mathcal A_{i,S}f,\one_{E_i}\rangle
 =\left\langle f,\sum_i\mathcal A_{i,S}^*\one_{E_i}\right\rangle.
\]
Thus H\"older's inequality reduces the level set estimate
to bounding high moments of the adjoint sum.

For $i<k_S$ we have $\mathcal A_{i,S}=M_i$. We expand
the $n$th moment of $\sum_{i<k_S}M_i^*\one_{E_i}$ for an
integer $n\ge2$. Moving the factor with the smallest index
$i$ across the inner product gives terms of the form
\[
 \left\langle\one_{E_i},
 M_i\left(\prod_{\nu=1}^{n-1}M_{j_\nu}^*\one_{E_{j_\nu}}\right)
 \right\rangle,\qquad i\le j_\nu<k_S.
\]
This is why we need cancellation for \emph{products} of averages.
In the kernel expansions, periodic factors with denominators
$q_1,\ldots,q_{n-1}$ are constant on each residue class
modulo their least common multiple. Since
$\lcm(q_1,\ldots,q_{n-1})\le\prod_\nu q_\nu$, the weight $q$
in the Gauss sum estimate suffices for each factor.

Choose $u=\lceil C_{n,\tau}\log(2S)\rceil$ with $C_{n,\tau}$
sufficiently large. For $u\le i<k_S$, the class sums of the
kernel of $M_i-M_u$ modulo $q$ have total absolute value
$O(q\tau^{-u})$. If every $j_\nu\ge i+u$, each ratio
$\tau^i/\tau^{j_\nu}$ is also at most $\tau^{-u}$.
The product estimate lets us replace $M_i$ by $M_u$ with an
error exponentially small in $u$, enough to sum over $k_S^n$
tuples. Since $M_u$ is fixed and positive, disjointness of the
$E_i$ allows us to sum the main terms without further loss.

For $i\ge k_S$ we use $P_S\otimes W_{i,S}$ up to a summable
error. The matrix $P_S$ is fixed, and the change in the sum
of the later adjoint averages under subgroup translations at scale
$\tau^i$ is bounded by a constant times
$S^C\sum_{j\ge i+u}\tau^{i-j}$. The same choice of $u$
keeps this bounded. The first $u$ indices and the nearby
scales account for the logarithmic loss. Choosing $n$ with
$n/(n-1)<p$ and interpolating the resulting weak-type bound
at $n/(n-1)$ with the $\ell^\infty$ bound gives
\[
 \left\|\sup_{k\ge0}|\mathcal A_{k,S}f|\right\|_p
 \lt_{p,\tau}(1+\log S)^{1/p}\|f\|_p,\qquad 1<p<\infty.
\]

The same maximal bound holds for $D_{k,S}$ by the triangle
inequality. To retain decay in $S$, we interpolate it with the
$\ell^2$ variation estimate \emph{before summing over $S$}.

At each $x\in G_0$, choose an index $l$ and a list
$k_0<\cdots<k_J$, and set
\[
 Tf(x):=\left(D_{l,S}f(x),
 \big(D_{k_j,S}f(x)-D_{k_{j-1},S}f(x)\big)_{j=1}^J\right).
\]
The largest absolute entry is bounded by twice the maximal
function, and the $\ell^{\rho_0}$ norm of the entries by the
inhomogeneous variation. Thus for $1<p_1<\infty$ and $\rho_0>2$,
\[
 \begin{aligned}
 \|Tf\|_{\ell^{p_1}(\ell^\infty)}
 &\lt_{p_1,\tau}(1+\log S)^{1/p_1}\|f\|_{p_1},\\
 \|Tf\|_{\ell^2(\ell^{\rho_0})}
 &\lt_{\rho_0,\tau}(1+\log S)S^{-c}\|f\|_2.
 \end{aligned}
\]
Here the inner norm is taken over the entries at fixed $x$
and the outer norm over $x\in G_0$. We pad shorter lists
with zero increments.

The indices may depend on $x$. Fixing them independently of
$f$ makes $T$ linear, so mixed-norm interpolation
\cite[Lemma~7.1]{Krause} gives a gain of $S^{-c\theta}$
up to a logarithmic factor, where
\[
 \frac1p=\frac{1-\theta}{p_1}+\frac{\theta}{2},
 \qquad \frac1\rho=\frac{\theta}{\rho_0},\qquad 0<\theta<1.
\]
Such a choice is possible whenever $1<p<\infty$ and
$\max\{p,p/(p-1)\}<\rho<\infty$. The bound is uniform in
the indices. On any finite range we can now choose $l$ and
the list to attain the supremum and variation at each $x$.
The $\ell^\rho$ norm of $Tf(x)$ is then comparable to their
sum. Letting the range increase gives
\[
 \|\cV^\rho(D_{k,S}f:k\ge0)\|_p
 \lt_{p,\rho,\tau}(1+\log S)S^{-c\theta}\|f\|_p.
\]
The initial approximation $\mathcal A_{k,1}$ satisfies the
same bound with $S=1$. Since $\sum_{\nu\ge0}(1+\nu)2^{-c\theta\nu}$
converges, summing the telescoping expansion gives the desired
variation estimate for $M_k$.

\subsection{Organization and conventions}
Section~\ref{sec:elementary} introduces the preliminary theory
needed in the sequel.
Sections~\ref{sec:rank} and~\ref{sec:weyl} establish the
Jacobian rank and exponential sum estimates, respectively.
These estimates are then used in Section~\ref{sec:power}
to derive the kernel expansion and approximation.
Section~\ref{sec:approx} establishes the cancellation estimate
and constructs the positive approximations.
Finally, Sections~\ref{sec:variational} and~\ref{sec:maximal}
prove the $\ell^2$ variational estimate and the general
$\ell^p$ bounds, respectively.

\medskip
\noindent\textbf{Conventions.}
Write $\T=\R/\Z$, $e(t)=\exp(2\pi i t)$ and $U\lt V$ if
$U\le CV$. Unless specified otherwise, constants may depend
on $d,\step$ and the fixed cutoff, and are uniform in the
averaging scales and moduli. We use counting measure on
discrete subgroups and normalized counting measure on finite
quotients. All group products follow the indicated order.

For $\ell\in\N\cup\{\infty\}$, $C_c^\ell(\R^v)$ denotes the
space of $C^\ell$ functions with compact support
$\supp F=\overline{\{x:F(x)\ne0\}}$. For finite $\ell$, write
$\|F\|_{C^\ell}=\sum_{|\alpha|\le\ell}\|\partial^\alpha F\|_\infty$.

\vspace{\baselineskip}

\noindent\textbf{Acknowledgements.}
Hoyoung Song was supported by the National Research Foundation of Korea (NRF) under Grant No. RS-2026-25482410. ChatGPT (OpenAI) was used primarily to review the manuscript
for mathematical  rigor and to  revise the
text to improve the clarity of the exposition.
For some of the results in Sections~7 and~8, ChatGPT also assisted the author in finding proofs that are shorter than those originally obtained by the author. All other mathematical ideas and arguments
presented in this paper were conceived and developed independently
by the author. The author  takes
full responsibility for the mathematical content of this paper.

\section{Preliminaries}\label{sec:elementary}

\subsection{Convolution and adjoints}
For a finitely supported kernel $K$ on a discrete group we use
$T_K f=f*K$ with the convention \eqref{introconvolution}.
We write $\|T\|_{p\to p}=\sup_{\|f\|_p\le1}\|Tf\|_p$
for the operator norm.
For two finitely supported kernels, direct expansion gives
\begin{equation}\label{opproduct}
 \begin{aligned}
 T_K T_L f(x)&=\sum_y\sum_z K(y)L(z)f(z^{-1}y^{-1}x)\\
 &=\sum_w\left(\sum_y K(y)L(y^{-1}\cdot w)\right)f(w^{-1}x)\\
 &=T_{L*K}f(x).
 \end{aligned}
\end{equation}
Here $w=yz$, so $w^{-1}=z^{-1}y^{-1}$. For the adjoint use
$\langle f,h\rangle=\sum_x f(x)\overline{h(x)}$. Then
\begin{equation}\label{opadjoint}
 \begin{aligned}
 \langle T_K f,h\rangle
 &=\sum_y K(y)\sum_z f(z)\overline{h(yz)}\\
 &=\sum_z f(z)\overline{\sum_y\overline{K(y)}h(yz)}
 =\langle f,T_{K^*}h\rangle,
 \qquad K^*(y)=\overline{K(y^{-1})}.
 \end{aligned}
\end{equation}

Translations preserve the $p$-norm. Applying the triangle inequality to the first formula for $T_K$ yields Young's inequality
\begin{equation}\label{basicYoung}
 \|T_K f\|_p\le\sum_y |K(y)|\,\|f(y^{-1}\,\cdot)\|_p=\|K\|_1\|f\|_p.
\end{equation}
Here $1\le p\le\infty$. The estimate uses counting measure.

\subsection{Coordinate Fourier inversion}
For finitely supported $B:G_0\to\C$, write
$\theta\cdot g=\sum_{\alpha=1}^m\theta_\alpha g_\alpha$
in the exponential coordinates. Then
\begin{equation}\label{coordinateinversion}
 \widehat B(\theta):=\sum_{g\in G_0} B(g)e(-\theta\cdot g),
 \qquad
 B(h)=\int_{\T^m}\widehat B(\theta)e(\theta\cdot h)\,d\theta .
\end{equation}
Indeed, the integral of $e(\theta\cdot(h-g))$ against normalized
Lebesgue measure is $\one_{\{h=g\}}$. This uses only the
coordinates. Group convolution need not become multiplication.

\subsection{Summation by parts and geometric sums}\label{sec:parts}
For a finite interval of integers $[a,b]$ and a sequence $c_n$, put $C_j=\sum_{n=a}^j c_n$ and $C_{a-1}=0$. Since $c_n=C_n-C_{n-1}$, direct summation gives
\[
 \sum_{n=a}^b c_n h_n=C_bh_b+\sum_{n=a}^{b-1}C_n(h_n-h_{n+1}).
\]
In particular, for $c_n=e(n\lambda)$, the geometric progression identity gives
\begin{equation}\label{geompartials}
 \left|\sum_{n=a}^j e(n\lambda)\right|
 \le \min\left(j-a+1,\frac{2}{|1-e(\lambda)|}\right)
 \le \min\left(j-a+1,\frac{C}{\|\lambda\|_{\R/\Z}}\right).
\end{equation}
Here $\|\lambda\|_{\R/\Z}=\min_{k\in\Z}|\lambda-k|$. If
$\lambda\in\Z$, each fraction is interpreted as $+\infty$,
so each minimum equals $j-a+1$.

Let $I_i$ be finite integer intervals, $h>0$ and
$b+h(I_1\times\cdots\times I_v)\subset[-C,C]^v$.
If all partial sums of $c_i$ on $I_i$ are bounded by $A_i$,
then for smooth $H$ on the cube,
\begin{equation}\label{multiab}
 \left|\sum_{n\in I_1\times\cdots\times I_v}
 H(b+hn)\prod_i c_i(n_i)\right|
 \lt_{C,v}\left(\prod_i A_i\right)
 \sum_{\nu\in\{0,1\}^v}\|\partial^\nu H\|_\infty .
\end{equation}
Indeed, in each variable the endpoint costs at most $A_i$
times the supremum. The sum of first differences costs at
most $2CA_i$ times the supremum of the corresponding derivative,
by integration over disjoint grid intervals. Iterating gives
at most one derivative in each variable.

\subsection{Approximating discrete sums by integrals}
The following numerical observation will be used in several forms. Let $F$ be a continuously differentiable function supported in $[-C,C]^v$ and let $h_1,\ldots,h_v\in(0,1]$. For an arbitrary translation vector $b=(b_1,\ldots,b_v)$, let $z=b+(h_1 n_1,\ldots,h_v n_v)$ range over the rectangular grid. Its cells are $C_z=\prod_i[z_i,z_i+h_i)$. For $x\in C_z$ the mean value theorem, applied one coordinate at a time, gives
\[
 |F(x)-F(z)|\le \sum_{i=1}^v h_i\|\partial_i F\|_\infty.
\]
Integrate this inequality over $C_z$ and add over $z$. The cells that meet the support of $F$ or have $F(z)\ne0$ are all inside $[-C-1,C+1]^v$. Therefore
\begin{equation}\label{mesh}
 \left|\left(\prod_{i=1}^v h_i\right)\sum_z F(z)-\int_{\R^v}F(x)\,dx\right|
 \le C_{C,v}\left(\max_i h_i\right)\|F\|_{C^1}.
\end{equation}
The constant is independent of the translation vector and of how small the $h_i$ are. In dimension one, for an integer $1\le q\le N$ and a residue $b$, take $h=q/N$. Then
\begin{equation}\label{simplemesh}
 \left|\sum_{n\equiv b\ (q)}\frac1N\chi(n/N)-\frac1q\int\chi(t)\,dt\right|
 \le \frac{C_\chi}{N}.
\end{equation}
Indeed, multiply the sum by $q$, apply \eqref{mesh} with
spacing $q/N$, and divide by $q$.

\subsection{Calder\'on's transference principle}\label{sec:calderon}

For a single invertible measure-preserving transformation $T$,
Calder\'on's transference argument \cite{Calderon} reduces
maximal estimates for averages of $f(T^n x)$ on $X$ to the
corresponding estimates for averages of $F(m-n)$ on $\Z$.
We give the calculation below for both maximal and variational
estimates in the group setting.
In our setting, $n\in\Z$ still parametrizes the polynomial orbit.
The role of the shifts $m\mapsto m-n$ is played by the translations
$g\mapsto A_0(n)^{-1}\cdot g$ on $G_0$.
See \cite[Sections~2.2, 4 and~6.4]{MirekICM} and, for the
step-two case, \cite[Proposition~3.1]{IMMS}.

With $d=\max\{2,\step d_2\}$, use the homomorphism
\eqref{introlifting} proved in Section~\ref{sec:transfer}
to define the measure-preserving left action
$g\odot x=\pi(g)x$ of $G_0'$ on $X$. Thus for $N\ge1$,
\[
 A_N^\chi f(x):=\frac1N\sum_n\chi(n/N)
 f(T_1^{P_1(n)}\cdots T_{d_1}^{P_{d_1}(n)}x)
 =\sum_{h\in G_0'}G_N^\chi(h)f(h^{-1}\odot x).
\]
The same kernel defines $M_N^\chi$ on $G_0$ and is supported
in $G_0'$.

\medskip
\noindent\textbf{The transference identity.}
Since $G_0'$ is nilpotent, it is amenable.
We use the argument of Ricci and Stein
\cite[Proposition~5.1]{RicciStein} for maximal operators on
amenable groups. We record the calculation to show why the same
argument applies to variation and preserves the discrete constants.

Fix a finite nonempty set $I\subset[1,\infty)$ of scales.
Since $\chi$ has compact support, the set
\[
 K:=\{e\}\cup\{A_0(n)^{-1}:n\in\Z,\ \chi(n/N)\ne0
                  \text{ for some }N\in I\}
\]
is a finite subset of $G_0'$, where $e$ is the identity.
Given $\varepsilon>0$, the F\o lner criterion provides a finite
nonempty set $E\subseteq G_0'$ such that
\begin{align}\label{g}
    |KE|\le(1+\varepsilon)|E|,
 \qquad KE:=\{h\cdot g:h\in K,\ g\in E\}.
\end{align}
For $x\in X$, define a finitely supported function on $G_0$ by
\[
 F_x(g):=
 \begin{cases}
 f(g\odot x),&g\in KE,\\
 0,&g\notin KE.
 \end{cases}
\]
Extending by zero lets us work on $G_0$ although only $G_0'$
acts on $X$. For $g\in E$ and $N\in I$, every contributing
$h$ has $h^{-1}g\in KE$. The left action law therefore gives
\begin{equation}\label{eq:orbit-transfer}
 \begin{aligned}
 M_N^\chi F_x(g)
 &=\sum_h G_N^\chi(h)f((h^{-1}g)\odot x)\\
 &=\sum_h G_N^\chi(h)f(h^{-1}\odot(g\odot x))
 =A_N^\chi f(g\odot x).
 \end{aligned}
\end{equation}

For $1<p<\infty$ let $\mathcal N_I$ denote either the maximum
of absolute values on $I$, or the norm $\cV^\rho$ on
$I=\{\tau^k:0\le k\le L\}$, with $\rho>\max\{p,p/(p-1)\}$.
Let $C_I$ be the corresponding uniform constant $C_p$ in
\eqref{max} or $C_{p,\rho,\tau}$ in \eqref{var}.
By measure preservation and \eqref{eq:orbit-transfer},
\[
 \begin{aligned}
 |E|\,\|\mathcal N_I(A_N^\chi f:N\in I)\|_p^p
 &=\int_X\sum_{g\in E}
    |\mathcal N_I(M_N^\chi F_x(g):N\in I)|^p\,d\mu(x)\\
 &\le C_I^p\int_X\|F_x\|_{\ell^p(G_0)}^p\,d\mu(x)
 =C_I^p|KE|\,\|f\|_p^p .
 \end{aligned}
\]
Divide by $|E|$ and let $\varepsilon\downarrow0$.
For the maximum, exhaust the rational scales by finite sets. They suffice since
on each bounded range of $N$ the sum is finite and continuous
in $N$ for almost every $x$. For variation let $L\to\infty$.
Monotone convergence applies in both cases. For $p=\infty$,
positivity and \eqref{max} on the constant function $1$ bound
the kernel masses by $C_\infty$. Hence
\begin{align}
 \left\|\sup_{N\ge1}|A_N^\chi f|\right\|_{L^p(X)}
 &\le C_p\|f\|_{L^p(X)}
 &&(1<p\le\infty),\label{eq:transfer-max}\\
 \|\cV^\rho(A_{\tau^k}^\chi f:k\ge0)\|_{L^p(X)}
 &\le C_{p,\rho,\tau}\|f\|_{L^p(X)}
 &&(1<p<\infty).\label{eq:transfer-var}
\end{align}
The variation parameters are as above, and both constants
are independent of the action and the polynomial coefficients.
See also \cite[(3.8)--(3.9)]{IMMS}.

Finally, applying \eqref{eq:transfer-max} with a fixed cutoff
$\chi$ satisfying $\one_{[-1,1]}\lesssim\chi$, we obtain
\eqref{ergmax} and its one-sided analogue.

\subsection{From variation to almost-everywhere convergence}
\label{sec:ae-convergence}

The variational estimate \eqref{eq:transfer-var} gives almost
everywhere convergence for smooth averages along geometric
sequences. Following \cite[Section~3.3]{IMMS}, we first remove
the smooth cutoff and then pass to all positive integers.

Let $f$ be a bounded nonnegative function supported on a set of
finite measure. To treat both averages simultaneously, set
\[
 B_t^\eta f(x)
 :=\frac1t\sum_{n\in\Z}\eta\left(\frac nt\right)
 f(A_0(n)^{-1}\odot x),\qquad t\ge1,
\]
where $\eta=\tfrac12\one_{[-1,1]}$ or $\eta=\one_{(0,1]}$.
For $N\in\Z_+$, the first choice gives
$B_N^\eta f=\frac{2N+1}{2N}A_N f$, while the second gives
exactly the one-sided average.

\medskip
\noindent\textbf{Convergence along geometric sequences.}
Let $\tau_j=2^{1/j}$ for $j\in\Z_+$.
Choose nonnegative functions $\chi_m\in C_c^\infty((-2,2))$
satisfying
\[
 \int_{\R}\chi_m(t)\,dt=1,
 \qquad
 \|\chi_m-\eta\|_{L^1(\R)}\longrightarrow0
 \quad\text{as }m\to\infty.
\]
As $f\in L^2(X)$, \eqref{eq:transfer-var} with $p=2$ and
$\rho=3$ gives finite variation almost everywhere. A non-Cauchy
sequence would have arbitrarily many disjoint increments of size
at least some fixed $\varepsilon>0$. By \eqref{variationdefinition},
$J$ such increments would give $V^3\ge\varepsilon J^{1/3}$ for
arbitrarily large $J$, a contradiction.
Thus for each $j,m$ and almost every $x$,
\begin{equation}\label{smoothcauchy}
 \lim_{k,\ell\to\infty}
 \left|A_{\tau_j^k}^{\chi_m}f(x)
 -A_{\tau_j^\ell}^{\chi_m}f(x)\right|=0.
\end{equation}
By countability and measure preservation, we may fix $x$
for which \eqref{smoothcauchy} holds for all $j,m\in\Z_+$
and
\[
 0\le f(A_0(n)^{-1}\odot x)\le\|f\|_\infty
 \qquad\text{for every }n\in\Z.
\]

We now remove the smooth cutoff, following
\cite[(3.10)]{IMMS}.
By the triangle inequality and \eqref{smoothcauchy},
for each fixed $j$ and $m$ we have
\begin{align*}
 &\limsup_{k,\ell\to\infty}
 |B_{\tau_j^k}^\eta f(x)-B_{\tau_j^\ell}^\eta f(x)|\\
 &\le 2\limsup_{t\to\infty}
 |B_t^\eta f(x)-A_t^{\chi_m}f(x)|\\
 &\le 2\|f\|_\infty\lim_{t\to\infty}
 \frac1t\sum_{n\in\Z}|\eta(n/t)-\chi_m(n/t)|\\
 &=2\|f\|_\infty\|\eta-\chi_m\|_{L^1(\R)}.
\end{align*}
The last equality follows from the Riemann integrability
of $|\eta-\chi_m|$.
Letting $m\to\infty$ proves convergence of $B_{\tau_j^k}^\eta f(x)$
as $k\to\infty$ for every $j$.

\medskip
\noindent\textbf{Convergence along the full sequence.}
Since each of these sequences contains the dyadic subsequence
$(B_{2^k}^\eta f(x))_{k\ge0}$, their limits agree.
Denote the common limit by $L_\eta(x)$.
For either choice of $\eta$, the function $t\mapsto tB_t^\eta f(x)$
is nondecreasing by positivity.
Thus, whenever $\tau_j^k\le N<\tau_j^{k+1}$, we have
\[
 \tau_j^{-1}B_{\tau_j^k}^\eta f(x)
 \le B_N^\eta f(x)
 \le \tau_j B_{\tau_j^{k+1}}^\eta f(x).
\]
Consequently,
\[
 \tau_j^{-1}L_\eta(x)
 \le \liminf_{N\to\infty}B_N^\eta f(x)
 \le \limsup_{N\to\infty}B_N^\eta f(x)
 \le \tau_j L_\eta(x).
\]
Since $\tau_j\downarrow1$, we obtain $B_N^\eta f(x)\to L_\eta(x)$.
This proves almost everywhere convergence for both averages.

For $1<p<\infty$ take $f_j$ from the dense linear span of
these functions with $\|f-f_j\|_p\to0$. Writing $A_N$ for
either average, we have almost everywhere
\[
 \limsup_{N,M\to\infty}|A_N f-A_M f|
 \le 2\sup_N |A_N(f-f_j)|.
\]
By \eqref{ergmax} and its one-sided analogue, the right side
tends to zero in $L^p$ norm. Hence the left side vanishes
almost everywhere. The maximal function is in $L^p$, so
dominated convergence gives norm convergence as well
\cite[Section~3.4]{IMMS}.

\subsection{The Rademacher--Menshov inequality}

We recall the variational Rademacher--Menshov inequality,
which allows us to estimate the variation of a finite
sequence by square functions of its increments over
dyadic intervals.

For integers $0\le u<v$, put $J:=\lfloor\log_2(v-u)\rfloor$
and define
\[
 \mathcal I_s(u,v):=\big\{[n2^s,(n+1)2^s):n\in\Z,\ 
             u\le n2^s<(n+1)2^s\le v\big\},
 \qquad 0\le s\le J.
\]
For any complex sequence $(z_k)_{k=u}^v$ and $2\le\rho<\infty$,
we have
\begin{equation}\label{RM}
 V^\rho(z_k:u\le k\le v)
 \le\sqrt2\sum_{s=0}^J
 \left(\sum_{[a,b)\in\mathcal I_s(u,v)}|z_b-z_a|^2\right)^{1/2}.
\end{equation}

For $u=0$ and $v$ a power of two, see
\cite[Lemma~2.1]{MST}. The same proof applies to arbitrary
integer endpoints. Indeed, given $u\le t_0<\cdots<t_L\le v$,
decompose each $[t_{i-1},t_i)$ as in the cited proof into
disjoint dyadic intervals, with at most two of each length.
Denote those of length $2^s$ by $\mathcal I_{i,s}$.
Telescoping and the triangle inequality in $\ell^2$ give
\[
 \left(\sum_{i=1}^L|z_{t_i}-z_{t_{i-1}}|^\rho\right)^{1/\rho}
 \le\left(\sum_{i=1}^L|z_{t_i}-z_{t_{i-1}}|^2\right)^{1/2}
 \le\sum_{s=0}^J\left(\sum_{i=1}^L
 \left|\sum_{[a,b)\in\mathcal I_{i,s}}(z_b-z_a)\right|^2
 \right)^{1/2}.
\]
Since $|\mathcal I_{i,s}|\le2$, Cauchy--Schwarz gives
\[
 \sum_{i=1}^L
 \left|\sum_{[a,b)\in\mathcal I_{i,s}}(z_b-z_a)\right|^2
 \le2\sum_{i=1}^L\sum_{[a,b)\in\mathcal I_{i,s}}|z_b-z_a|^2
 \le2\sum_{[a,b)\in\mathcal I_s(u,v)}|z_b-z_a|^2,
\]
where the last inequality follows from the disjointness
of the intervals $[t_{i-1},t_i)$.
Taking the supremum over all increasing lists proves
\eqref{RM}.

\subsection{The universal group \texorpdfstring{$G_0$}{G0} of arbitrary finite step}\label{sec:group}

We use the universal-group framework of \cite{IMMS} with
exponential coordinates of the first kind.

\medskip
\noindent\textbf{The free nilpotent Lie algebra.}
For $d\ge2$ and $\step\ge1$ let $\g$ be the real Lie algebra
generated freely by $X_1,\ldots,X_d$ subject to the vanishing
of all brackets of length greater than $\step$. Length counts
generator occurrences, with repetitions. Thus the only relations
are those imposed by bilinearity, antisymmetry, the Jacobi
identity and this truncation. In particular, for any real
nilpotent Lie algebra $\mathfrak a$ of class at most $\step$
and $Z_1,\ldots,Z_d\in\mathfrak a$, there is a unique linear map
$\phi:\g\to\mathfrak a$ satisfying
\[
 \phi(X_i)=Z_i,\qquad \phi([U,V])=[\phi(U),\phi(V)] .
\]

\medskip
\noindent\textbf{Integral Hall basis and coordinate indices.}
Choose a homogeneous integral Hall basis $E_1,\ldots,E_m$
ordered by bracket length, with $E_i=X_i$ for $i\le d$
\cite[Theorem~3.1]{Hall}. The standard monomials of length at most
$\step$ give such a basis after extending scalars from $\Z$ to $\R$.
In particular,
\[
 [E_\alpha,E_\beta]=\sum_{\gamma=1}^m
 c_{\alpha,\beta}^{\gamma}E_\gamma,\qquad
 c_{\alpha,\beta}^{\gamma}\in\Z .
\]
Throughout, coordinate indices range from $1$ to $m$.

If the generators occurring in $E_\alpha$ have indices
$i_1,\ldots,i_b$, counted with multiplicity, put
$w_\alpha:=i_1+\cdots+i_b$. The defining relations preserve
the number of occurrences of each generator, and these counts
add under bracketing. Hence
\[
 c_{\alpha,\beta}^\gamma\ne0\ \Longrightarrow\
 w_\gamma=w_\alpha+w_\beta,\qquad 1\le w_\alpha\le\step d .
\]
In particular $w_i=i$ for $1\le i\le d$ and $w_1$ is the
only weight equal to one.

\medskip
\noindent\textbf{Exponential coordinates.}
Realize $\g$ inside the tensor algebra on $X_1,\ldots,X_d$
truncated above length $\step$, with $[U,V]=UV-VU$
\cite[Section~14.2]{Etingof}. For $U$ with zero constant term
we have $U^{\step+1}=0$. Thus the mutually inverse series are finite,
\[
 \exp U=\sum_{j=0}^{\step}\frac{U^j}{j!},\qquad
 \log(1+U)=\sum_{j=1}^{\step}(-1)^{j+1}\frac{U^j}{j}.
\]
For $U,V\in\g$, the BCH formula \cite[Theorem~14.6]{Etingof}
gives $\operatorname{BCH}(U,V):=\log(\exp U\exp V)\in\g$.
Thus $\G=\exp(\g)$ is a group with $(\exp U)^{-1}=\exp(-U)$,
and $\exp$ identifies $\g$ diffeomorphically with $\G$.
The BCH expansion of a group commutator has only brackets
involving both inputs. Thus a group commutator of length $b$
has logarithm consisting of brackets of length at least $b$.
This gives class at most $\step$ for $\G$ and its subgroups.

\medskip
\noindent\textbf{Integral BCH coordinates.}
Recall that the BCH formula takes the form
\begin{equation}\label{BCH}
 \operatorname{BCH}(U,V)
 =U+V+\sum_{b=2}^{\step}\mathcal B_b(U,V),
\end{equation}
where each $\mathcal B_b(U,V)$ is a universal rational
linear combination of iterated Lie brackets involving
exactly $b$ occurrences of $U$ and $V$ in total.

Let $L_{\step}$ be a positive integer divisible by all
the denominators appearing in \eqref{BCH}, with $L_1=1$,
and set
\[
 Y_\alpha=L_{\step} E_\alpha,\qquad 1\le\alpha\le m .
\]
A bracket with $b$ inputs acquires $b$ factors $L_{\step}$
from its inputs and loses one on reexpressing its output in
the new basis. Thus each rational coefficient is multiplied
by $L_{\step}^{b-1}$ for $b\ge2$. The integral structure
constants then give integer coefficients for the group law.

\begin{lemma}\label{integralBCH}
In the exponential coordinates associated with $Y_1,\ldots,Y_m$,
the following properties hold.
\begin{enumerate}
 \item[(i)]
 The group multiplication $x\cdot y$ is a polynomial
 map with integer coefficients, and the inverse is
 given by $x^{-1}=-x$.

 \item[(ii)]
 The integer lattice $\Z^m$ is a discrete subgroup
 of $\G$.

 \item[(iii)]
 The same polynomial group law defines a group
 structure on $\C^m$ and, after reduction modulo $Q$,
 on $(\Z/Q\Z)^m$ for every $Q\in\Z_+$.
\end{enumerate}
\end{lemma}

Indeed, (i) follows from the preceding calculation and gives
(ii). Associativity, identity and inversion are polynomial
identities over $\Z$ because they hold on all real inputs.
They therefore hold over $\C$ and modulo every $Q$, proving (iii).

We continue to write $\G=\R^m$ and $G_0=\Z^m$ in these
coordinates, with identity $0$ and BCH multiplication.

\medskip
\noindent\textbf{Dilations and triangularity.}
Every BCH monomial in coordinate $\alpha$ has weighted
degree $w_\alpha$ by additivity of weights. A nonlinear
monomial therefore involves only coordinates of smaller
weight, since every input has positive weight. In particular,
\begin{equation}\label{layerprod}
 (xy)_\alpha=x_\alpha+y_\alpha+
 R_\alpha\big((x_\beta,y_\beta)_{w_\beta<w_\alpha}\big),
 \qquad (xy)_1=x_1+y_1 .
\end{equation}
For $\Lambda>0$ set $(\Lambda\circ x)_\alpha
=\Lambda^{w_\alpha}x_\alpha$. The same weighted homogeneity
gives $\Lambda\circ(xy)=(\Lambda\circ x)(\Lambda\circ y)$.
The inverse dilation has parameter $\Lambda^{-1}$, so each
dilation is a group automorphism of $\G$.

Finally, recalling the definition of the moment curve
$A_0$ in \eqref{introcurve} and the fact that $w_i=i$
for $1\le i\le d$, we have
\begin{equation}\label{curvedilation}
 \Lambda\circ A_0(t)
 =(\Lambda t,\Lambda^2t^2,\ldots,\Lambda^dt^d,0,\ldots,0)
 =A_0(\Lambda t)
\end{equation}
for every $\Lambda>0$ and $t\in\R$.

\medskip
\noindent\textbf{Haar measure, homogeneous dimension, and quasi-norm.}
For this Jacobian calculation only, order rows and columns
by nondecreasing weight. By \eqref{layerprod}
both left and right translations have triangular Jacobian
matrices with diagonal entries one. Since their inverses are
translations as well, Lebesgue measure $dx$ in these coordinates
is both left and right Haar measure on $\G$.

Define the homogeneous dimension and homogeneous quasi-norm by
\[
 \D=\sum_{\alpha=1}^m w_\alpha,\qquad
 |x|_{G_0}=\max_{1\le\alpha\le m}|x_\alpha|^{1/w_\alpha}.
\]
These formulas apply on $\G$. Since $x^{-1}=-x$ and the
dilation is diagonal,
\[
 |x^{-1}|_{G_0}=|x|_{G_0},\qquad
 |\Lambda\circ x|_{G_0}=\Lambda |x|_{G_0},\qquad
 d(\Lambda\circ x)=\Lambda^\D dx.
\]
For $r=|x|_{G_0}+|y|_{G_0}>0$, both $r^{-1}\circ x$ and
$r^{-1}\circ y$ lie in $[-1,1]^m$. Continuity of multiplication
on this compact box gives
\[
 |xy|_{G_0}=r|(r^{-1}\circ x)(r^{-1}\circ y)|_{G_0}
 \lt |x|_{G_0}+|y|_{G_0}.
\]
For $r=0$ the inequality is immediate.

\medskip
\noindent\textbf{Congruence subgroups.}
For $Q\in\Z_+$, consider the coordinatewise reduction map
\[
 \pi_Q:G_0\longrightarrow(\Z/Q\Z)^m,
 \qquad
 \pi_Q(x)=(x_\alpha\bmod Q)_{1\le\alpha\le m},
\]
where $(\Z/Q\Z)^m$ is equipped with the group law of
Lemma~\ref{integralBCH}.
Since the group multiplication is given by polynomials
with integer coefficients, we have
\begin{equation}\label{congruenceproduct}
 \pi_Q(x\cdot y)=\pi_Q(x)\cdot\pi_Q(y),
 \qquad x,y\in G_0.
\end{equation}
Thus $\pi_Q$ is a surjective group homomorphism, and
\[
 H_Q:=\ker\pi_Q=Q\Z^m
\]
is a normal subgroup of $G_0$.
Define the finite quotient group
\[
 J_Q:=G_0/H_Q\cong(\Z/Q\Z)^m,
 \qquad |J_Q|=Q^m.
\]
In particular, for $x,y\in G_0$,
\[
 x\equiv y\pmod Q
 \quad\Longleftrightarrow\quad
 x^{-1}\cdot y\in H_Q
 \quad\Longleftrightarrow\quad
 xH_Q=yH_Q.
\]
Using representatives $b\in\{0,\ldots,Q-1\}^m$, we have
\begin{equation}\label{cosets}
 G_0=\bigsqcup_{b\in J_Q}bH_Q .
\end{equation}
Indeed, $g=bh$ uniquely with $b$ representing $\pi_Q(g)$ and
$h=b^{-1}g\in H_Q$. Hence for $f\in\ell^1(G_0)$,
\begin{equation}\label{cellsummation}
 \sum_{g\in G_0}f(g)=\sum_{b\in J_Q}\sum_{h\in H_Q}f(bh).
\end{equation}

\medskip
\noindent\textbf{Lattice counts and approximation estimates.}
For a bounded Borel function $F$ supported in a fixed compact box, let
$F_N(x):=N^{-\D}F(N^{-1}\circ x)$, $N\ge1$. Then
$\int_{\G} F_N=\int_{\G} F$ by the dilation Jacobian. For $N\ge Q$,
\[
 \#\{h\in H_Q:|h|_{G_0}\le cN\}
 =\prod_\alpha\left(2\left\lfloor
       (cN)^{w_\alpha}/Q\right\rfloor+1\right)
 \lt_c N^\D/Q^m
\]
since $N^{w_\alpha}/Q\ge1$. Taking $Q=1$ on the support of
$F_N$ gives the first of the two bounds
\begin{equation}\label{latticecount}
 \sum_{x\in G_0}|F_N(x)|\lt\sup_{u\in\G}|F(u)|,\qquad
 \#\{h\in H_Q:|h|_{G_0}\le cN\}\lt_c N^\D/Q^m
 \quad(N\ge Q).
\end{equation}

\begin{lemma}[Approximation estimates]\label{geo}
Let $F\in C_c^1(\G)$ be supported in a fixed box with
$\norm{F}_{C^1}\le B$. Fix $c>0$. For $|y|_{G_0}\le cM$,
$0<M\le N$ and $N\ge1$, we have, with constants allowed
to depend on $c$ and the box,
\begin{equation}\label{transenv}
\max\left\{|F_N(y^{-1}x)-F_N(x)|,|F_N(xy)-F_N(x)|\right\} \lesssim B (M/N)N^{-\D}\one_{\{|x|_{G_0}\le C'N\}}.
\end{equation}
If $L$ is a positive integer with $L\le N$ and $b\in\mathbb Z^m$, then
\begin{equation}\label{quadrature}
 \left|L^m\sum_{x\equiv b\ (L)} F_N(x)-\int_{\G}F_N(x)\,dx\right|
 \lt B L/N.
\end{equation}
Congruences are coordinatewise, and the estimate is uniform in $b$.
\end{lemma}

\begin{proof}
To prove \eqref{transenv}, set
\[
 u=N^{-1}\circ x,\qquad v=N^{-1}\circ y.
\]
Since $w_\alpha\ge1$ and $M\le N$, we have
\[
 |v_\alpha|
 =\frac{|y_\alpha|}{N^{w_\alpha}}
 \le c^{w_\alpha}\left(\frac MN\right)^{w_\alpha}
 \lesssim\frac MN.
\]
Moreover, if any of $F(u)$, $F(v^{-1}\cdot u)$ or
$F(u\cdot v)$ is nonzero, the quasi-triangle inequality
and the compact support of $F$ imply that
\[
 |u|_{G_0}\lesssim 1+|v|_{G_0}\lesssim 1,
 \qquad\text{and hence}\qquad |x|_{G_0}\le C'N.
\]
Since the group multiplication is polynomial and both
$u$ and $v$ lie in a fixed compact set, the mean value
theorem gives
\[
 |v^{-1}\cdot u-u|_{\R^m}
 +|u\cdot v-u|_{\R^m}
 \lesssim |v|_{\R^m}
 \lesssim\frac MN.
\]
Therefore, using the automorphism property of dilations
and $\|F\|_{C^1}\le B$, we obtain
\begin{align*}
 &|F_N(y^{-1}\cdot x)-F_N(x)|
 +|F_N(x\cdot y)-F_N(x)|\\
 &=N^{-\D}\big(
 |F(v^{-1}\cdot u)-F(u)|
 +|F(u\cdot v)-F(u)|
 \big)\\
 &\lesssim B\frac MN N^{-\D}
 \one_{\{|x|_{G_0}\le C'N\}}.
\end{align*}

For \eqref{quadrature}, write $x=b+Lk$ in ordinary coordinates.
The scaled grid $N^{-1}\circ(b+Lk)$ has spacings
$h_\alpha=L/N^{w_\alpha}$, so
\[
 \prod_\alpha h_\alpha=L^mN^{-\D},\qquad
 \max_\alpha h_\alpha\le L/N\le1 .
\]
Consequently \eqref{mesh} applied to $F$ gives
\[
 \left|L^m\sum_{x\equiv b\ (L)}F_N(x)-\int_{\G} F_N\right|
 =\left|\frac{L^m}{N^\D}\sum_{k\in\Z^m}
 F(N^{-1}\circ(b+Lk))-\int_{\G} F\right|\lt B L/N .
\]

\end{proof}

\subsection{Lifting polynomial sequences to the universal group}
\label{sec:transfer}

Following the lifting argument in the proof of
\cite[Proposition~3.1]{IMMS}, we show that the polynomial
sequences in Theorem~\ref{main} can be realized as homomorphic
images of the universal curve $A_0$.

Let
\[
 \Gamma:=\langle T_1,\ldots,T_{d_1}\rangle,
 \qquad d:=\max\{2,\step d_2\}.
\]
Let $\mathfrak h$ be the free real nilpotent Lie algebra
of class at most $\step$ on $d_1$ generators
$U_1,\ldots,U_{d_1}$, and let $H:=\exp(\mathfrak h)$.
Set
\[
 a_i:=\exp(U_i),\qquad 1\le i\le d_1,
\]
and
\[
 \Lambda:=\langle a_1,\ldots,a_{d_1}\rangle\le H.
\]
It is well known that $\Lambda$ is a free nilpotent group
of class at most $\step$ on the generators $a_1,\ldots,a_{d_1}$
(see \cite[p.~1166]{ABRdS}).
Since $\Gamma$ has nilpotency class at most $\step$, the
universal property of $\Lambda$ gives a group homomorphism
\[
 \mathcal T:\Lambda\longrightarrow\Gamma,
 \qquad \mathcal T(a_i)=T_i,\quad 1\le i\le d_1.
\]

For each $n\in\Z$, define
\[
 A(n):=\big(a_1^{P_1(n)}\cdots
             a_{d_1}^{P_{d_1}(n)}\big)^{-1}.
\]
Since $a_i^{P_i(n)}=\exp(P_i(n)U_i)$, the BCH formula gives
\begin{equation}\label{BCHlifting}
 \begin{aligned}
 \log A(n)
 =-\log\big(
    \exp(P_1(n)U_1)\cdots
    \exp(P_{d_1}(n)U_{d_1})\big)
 =\sum_{j=1}^{d}n^jZ_j
 \end{aligned}
\end{equation}
for some $Z_1,\ldots,Z_d\in\mathfrak h$.
Indeed, by the multilinearity of the Lie bracket, each
bracket of length $b\le\step$ in the BCH formula has a
coefficient of the form
\[
 c\,P_{i_1}(n)\cdots P_{i_b}(n),
 \qquad c\in\mathbb Q,
\]
whose degree is at most $bd_2\le\step d_2$.
Moreover, $P_i(0)=0$ for every $i$, so the constant term
in \eqref{BCHlifting} vanishes.

Recall that $\g$ is the free nilpotent Lie algebra on
$X_1,\ldots,X_d$ and that $Y_j=L_{\step}X_j$ for
$1\le j\le d$.
By the universal property of $\g$, there exists a
Lie algebra homomorphism
\[
 \phi:\g\longrightarrow\mathfrak h,
 \qquad
 \phi(X_j)=L_{\step}^{-1}Z_j,\quad 1\le j\le d.
\]
In particular,
\[
 \phi(Y_j)=L_{\step}\phi(X_j)=Z_j.
\]
Since $\phi$ preserves Lie brackets, the BCH formula
implies that the map
\[
 \Psi:\G\longrightarrow H,
 \qquad
 \Psi(\exp U):=\exp(\phi(U)),
\]
is a group homomorphism.
Consequently, by \eqref{BCHlifting},
\begin{equation}\label{liftidentity}
 \begin{aligned}
 \Psi(A_0(n))
=\Psi\left(\exp\left(\sum_{j=1}^{d}n^jY_j\right)\right)=\exp\left(\sum_{j=1}^{d}n^j\phi(Y_j)\right)
=\exp\left(\sum_{j=1}^{d}n^jZ_j\right)
 =A(n).
 \end{aligned}
\end{equation}

Now let
\[
 G_0':=\langle A_0(n):n\in\Z\rangle\le G_0.
\]
It follows from \eqref{liftidentity} that
\[
 \Psi(G_0')
 =\langle A(n):n\in\Z\rangle
 \subseteq\Lambda.
\]
Thus we may define the group homomorphism
\[
 \pi:=\mathcal T\circ(\Psi|_{G_0'}):
 G_0'\longrightarrow\Gamma.
\]
Since $\Psi(A_0(n))=A(n)$, we obtain
\[
 \pi(A_0(n)^{-1})
 =\mathcal T(A(n)^{-1})
 =T_1^{P_1(n)}\cdots T_{d_1}^{P_{d_1}(n)},
\]
as required in \eqref{introlifting}.

\subsection{Dyadic averages on the subgroups}
\label{sec:dyadic}
Fix $\tau>1$ and $Q\in\Z_+$. Throughout this subsection,
we equip $H_Q$ with counting measure and write $\|\cdot\|_2$
for the norm on $\ell^2(H_Q)$. All estimates are uniform in $Q$.

\medskip
\noindent\textbf{Dyadic cubes.}
Recall from Section~\ref{sec:group} that $H_Q=Q\Z^m$ in
exponential coordinates. For $x,z\in H_Q$, define
\[
 d(x,z):=|xz^{-1}|_{G_0},\qquad
 |x|_{G_0}=\max_{1\le i\le m}|x_i|^{1/w_i}.
\]
Since $|x^{-1}|_{G_0}=|x|_{G_0}$, the function $d$ is symmetric.
Moreover, for $x,y,z,h\in H_Q$, we have
\[
 d(xh,zh)=|xh(zh)^{-1}|_{G_0}=d(x,z),\qquad
 d(x,z)=|(xy^{-1})(yz^{-1})|_{G_0}\lt d(x,y)+d(y,z).
\]
Thus $d$ is a right-invariant quasi-metric on $H_Q$.

For $R>0$, write
\[
 \mathcal B_R:=\{x\in H_Q:|x|_{G_0}\le R\}.
\]
By the definition of $d$, the closed ball centered at
$z\in H_Q$ of radius $R$ is given by
\[
 \{x\in H_Q:d(x,z)\le R\}
 =\{x\in H_Q:xz^{-1}\in\mathcal B_R\}
 =\{yz:y\in\mathcal B_R\}
 =:\mathcal B_R z.
\]
Since right translation preserves counting measure, counting
the multiples of $Q$ in each interval $[-R^{w_i},R^{w_i}]$
gives
\[
 |\mathcal B_R z|=|\mathcal B_R|
 =\prod_{i=1}^m\left(2\left\lfloor R^{w_i}/Q\right\rfloor+1\right),
 \qquad |\mathcal B_{2R}|\lt|\mathcal B_R|.
\]
The doubling estimate follows by applying
$\lfloor 2^w u\rfloor\le 2^w(\lfloor u\rfloor+1)-1$
to each factor. The same estimate holds for open balls
by taking limits from below.
Since $d(x,z)\ge1$ whenever $x\ne z$, the topology is
discrete and counting measure is Borel regular.
In particular, both the quasi-triangle and doubling
constants are independent of $Q$.

We may therefore apply Christ's dyadic cube theorem
\cite[Theorem~11]{ChristCubes} in the formulation of
\cite[Theorem~3.6]{Korvenpaa}.
Writing the scales in that construction as $A^j$, $j\in\Z$,
with $A>1$, we take $\mathcal C_k$ to be the family of
dyadic cubes at the level satisfying
\[
 A^j\le\tau^k<A^{j+1}.
\]
Since a set of counting measure zero is empty, each
$\mathcal C_k$ forms a partition of $H_Q$.
Moreover, these partitions are nested in the sense that
\[
 H_Q=\bigsqcup_{D\in\mathcal C_k}D,\qquad
 D\in\mathcal C_k
 \quad\Longrightarrow\quad
 D\subseteq D'
 \quad\text{for a unique }D'\in\mathcal C_{k+1}.
\]
Consecutive levels may coincide.

Since $\tau^k/A<A^j\le\tau^k$, the interior ball and
diameter estimates in Christ's theorem give constants
$c_1,c_2>0$, independent of $k$ and $Q$, such that
for every $D\in\mathcal C_k$ there exists $z_D\in D$
satisfying
\[
 \mathcal B_{c_1\tau^k}z_D\subseteq D,\qquad
 \operatorname{diam}(D):=\sup_{x,z\in D}d(x,z)
 \le c_2\tau^k.
\]
Here we decrease $c_1$ if necessary to use closed balls.
In particular, every cube is finite.

For a nonempty subset $F\subseteq H_Q$, write
\[
 d(x,F):=\inf_{z\in F}d(x,z).
\]
Let $\eta_0>0$ be the boundary exponent in Christ's theorem
and set $\alpha:=\min\{1,\eta_0/2\}$.
The number of points in $D$ lying within distance
$t\tau^k$ of its complement satisfies
\begin{equation}\label{dyadicboundary}
 |\{x\in D:d(x,H_Q\setminus D)\le t\tau^k\}|
 \lt_\tau t^{2\alpha}|D|,\qquad t>0.
\end{equation}
Indeed, for $0<t\le1$, since $t\tau^k<(At)A^j$,
Christ's boundary estimate at scale $A^j$ gives
\[
 \begin{aligned}
 |\{x\in D:d(x,H_Q\setminus D)\le t\tau^k\}|
 &\le |\{x\in D:d(x,H_Q\setminus D)<(At)A^j\}|\\
 &\lt (At)^{\eta_0}|D|
 \lt t^{2\alpha}|D|,
 \end{aligned}
\]
where the last inequality follows from $2\alpha\le\eta_0$.
For $t>1$, the trivial bound $|D|$ suffices.
See also \cite[Lemma~3.1(v)]{JSW}.

\medskip
\noindent\textbf{Dyadic averages.}
For $f\in\ell^2(H_Q)$, let $E_k f(x)$ denote the average
of $f$ over the unique cube $D\in\mathcal C_k$ containing
$x$. More precisely, we define
\[
 f_D:=\frac1{|D|}\sum_{z\in D}f(z),\qquad
 E_k f(x):=f_D\quad(x\in D\in\mathcal C_k).
\]
By Jensen's inequality,
\[
 \|E_k f\|_2^2
 =\sum_{D\in\mathcal C_k}|D||f_D|^2
 \le\sum_{D\in\mathcal C_k}\sum_{x\in D}|f(x)|^2
 =\|f\|_2^2.
\]
Moreover, since $\sum_{x\in D}(f(x)-f_D)=0$ for every
$D\in\mathcal C_k$, the function $f-E_k f$ is orthogonal
to every $\ell^2$ function constant on each cube of
$\mathcal C_k$. Thus $E_k$ is the orthogonal projection
onto this subspace. In particular,
\[
 E_k^*=E_k,\qquad E_k^2=E_k,\qquad \|E_k\|_{2\to2}\le1.
\]

For $y\in H_Q$, let $\lambda_y$ denote the left translation
operator defined by
\[
 \lambda_y f(x):=f(y^{-1}x),\qquad x\in H_Q.
\]
We write $I$ for the identity operator on $\ell^2(H_Q)$.
Notice that our choice of the quasi-metric $d$ gives
\[
 d(x,y^{-1}x)=|x(y^{-1}x)^{-1}|_{G_0}=|y|_{G_0}.
\]

We now collect the three estimates for the dyadic averages
that will be used in Lemma~\ref{shortvar}.

\begin{lemma}[Variation and translation estimates]
\label{dyadicaverages}
For every $f\in\ell^2(H_Q)$, the following estimates hold
uniformly in $Q$.

\medskip
\noindent
{\rm (i)} For $a,b\in\N$ with $a\le b$ and
$2<\rho<\infty$, we have
\begin{equation}\label{dyadicvariation}
 \|\cV^\rho(E_k f:a\le k\le b)\|_2
 \lt_\rho\|f\|_2.
\end{equation}

\noindent
{\rm (ii)} For every $k\in\N$ and $M\ge c_2$,
\begin{equation}\label{dyadiclocal}
 \|(I-E_k)f\|_2^2
 \lt_{\tau,M}
 \frac1{|\mathcal B_{M\tau^k}|}
 \sum_{y\in\mathcal B_{M\tau^k}}\|(\lambda_y-I)f\|_2^2.
\end{equation}

\noindent
{\rm (iii)} For every $k\in\N$ and $y\in H_Q$,
\begin{equation}\label{dyadicshift}
 \|(\lambda_y-I)E_k f\|_2^2
 \lt_\tau\left(\frac{|y|_{G_0}}{\tau^k}\right)^{2\alpha}
 \|f\|_2^2,
\end{equation}
where $\alpha$ is the exponent in \eqref{dyadicboundary}.
\end{lemma}

\begin{proof}
We first prove \eqref{dyadicvariation}.
The case $a=b$ follows from $\|E_a f\|_2\le\|f\|_2$.
Suppose that $a<b$ and that $f$ is real-valued.
Recall that every cube in $\mathcal C_k$ is contained
in a unique cube in $\mathcal C_{k+1}$.
We therefore consider the averages in reverse order,
\[
 E_b f,\ E_{b-1}f,\ \ldots,\ E_a f,
\]
so that each successive partition refines the preceding one.

Fix $D\in\mathcal C_b$ and equip $D$ with normalized
counting measure, assigning mass $1/|D|$ to each point.
For $0\le j\le b-a$, let $\mathcal F_j$ consist of all
unions of cubes in $\mathcal C_{b-j}$ contained in $D$.
By the nesting property, these $\sigma$-algebras form
an increasing sequence
\[
 \mathcal F_0=\{\varnothing,D\}\subseteq\mathcal F_1
 \subseteq\cdots\subseteq\mathcal F_{b-a}.
\]
On this finite probability space, conditional expectation
with respect to $\mathcal F_j$ amounts to averaging over
each cube $C\in\mathcal C_{b-j}$ contained in $D$.
Indeed, for $x\in C$,
\[
 \E(f\mid\mathcal F_j)(x)
 =\frac{\displaystyle\sum_{z\in C}f(z)/|D|}{|C|/|D|}
 =\frac1{|C|}\sum_{z\in C}f(z)
 =E_{b-j}f(x).
\]

Set
\[
 F_j:=E_{b-j}f-f_D,\qquad 0\le j\le b-a.
\]
Since $E_b f=f_D$ on $D$, we have $F_0=0$.
Moreover, each $F_j$ is $\mathcal F_j$-measurable.

To verify the martingale property, fix $j<b-a$ and
$C\in\mathcal C_{b-j}$ with $C\subseteq D$.
By nesting, $C$ is the disjoint union of the cubes
$C'\in\mathcal C_{b-j-1}$ contained in $C$.
Since $F_{j+1}=f_{C'}-f_D$ on each such $C'$, for $x\in C$
we obtain
\[
 \begin{aligned}
 \E(F_{j+1}\mid\mathcal F_j)(x)
 &=\frac1{|C|}\sum_{C'\subseteq C}|C'|(f_{C'}-f_D)\\
 &=\frac1{|C|}\sum_{C'\subseteq C}\sum_{z\in C'}f(z)-f_D\\
 &=\frac1{|C|}\sum_{z\in C}f(z)-f_D
 =f_C-f_D=F_j(x).
 \end{aligned}
\]
Thus $(F_j)_{0\le j\le b-a}$ is a martingale starting at zero.

Applying L\'epingle's inequality
\cite[Proposition~2(a), p.~305]{Lepingle} with $\Phi(t)=t^2$,
followed by Doob's $L^2$ maximal inequality,\footnote{See
R.~Durrett, \emph{Probability: Theory and Examples},
5th ed., Cambridge University Press, 2019, Theorem~4.4.4.}
we obtain
\[
 \begin{aligned}
 \|V^\rho(F_j:0\le j\le b-a)\|_{L^2(D)}
 &\lt_\rho\left\|\max_{0\le j\le b-a}|F_j|\right\|_{L^2(D)}\\
 &\le2\|F_{b-a}\|_{L^2(D)}
 =2\|E_a f-f_D\|_{L^2(D)}
 \le4\|f\|_{L^2(D)}.
 \end{aligned}
\]
Here $L^2(D)$ is taken with respect to normalized counting
measure, and the last inequality follows from Jensen's
inequality on the subcubes of $D$ and on $D$ itself.
To apply the continuous-time formulation of L\'epingle's
inequality, we keep $F_j$ and $\mathcal F_j$ fixed on
$[j,j+1)$ and constant after $j=b-a$.

Recall that subtracting a constant leaves all increments
unchanged, while reversing the order of a sequence only
reverses the signs and order of its increments. Hence
\[
 V^\rho(E_k f:a\le k\le b)
 =V^\rho(F_j:0\le j\le b-a).
\]
Moreover, since $F_0=0$, we have
\[
 \max_{a\le k\le b}|E_k f|
 \le |f_D|+\max_{0\le j\le b-a}|F_j|
 \le |f_D|+V^\rho(F_j:0\le j\le b-a).
\]
Combining these two inequalities with
\eqref{inhomogeneousvariation} gives
\[
 \cV^\rho(E_k f:a\le k\le b)
 \le |f_D|+2V^\rho(F_j:0\le j\le b-a).
\]
Since $|f_D|\le\|f\|_{L^2(D)}$, it follows that
\[
 \|\cV^\rho(E_k f:a\le k\le b)\|_{L^2(D)}
 \lt_\rho\|f\|_{L^2(D)}.
\]

Finally, recalling that
$|D|\|g\|_{L^2(D)}^2=\sum_{x\in D}|g(x)|^2$,
we square the preceding inequality, multiply by $|D|$
and sum over $D\in\mathcal C_b$ to obtain
\[
 \begin{aligned}
 \|\cV^\rho(E_k f:a\le k\le b)\|_2^2
 &=\sum_{D\in\mathcal C_b}|D|
   \|\cV^\rho(E_k f:a\le k\le b)\|_{L^2(D)}^2\\
 &\lt_\rho\sum_{D\in\mathcal C_b}|D|\|f\|_{L^2(D)}^2
 =\|f\|_2^2.
 \end{aligned}
\]
This proves \eqref{dyadicvariation} for real-valued $f$.
The complex-valued case follows by applying the estimate
to the real and imaginary parts of $f$ and using the
triangle inequality.

We next prove \eqref{dyadiclocal}.
The idea is to estimate the difference between $f(x)$
and its average over the cube containing $x$ by the
differences between $f(x)$ and its nearby translates.
Fix $M\ge c_2$ and $x\in D\in\mathcal C_k$.
By Jensen's inequality,
\[
 |f(x)-E_k f(x)|^2
 =\left|\frac1{|D|}\sum_{z\in D}(f(x)-f(z))\right|^2
 \le\frac1{|D|}\sum_{z\in D}|f(x)-f(z)|^2.
\]
For fixed $x$, make the change of variables
\[
 y=xz^{-1},\qquad z=y^{-1}x.
\]
Since $x,z\in D$, the diameter estimate gives
\[
 |y|_{G_0}=d(x,z)\le c_2\tau^k\le M\tau^k.
\]
Consequently,
\[
 \begin{aligned}
 \sum_{z\in D}|f(x)-f(z)|^2
 =\sum_{\substack{y\in H_Q\\y^{-1}x\in D}}
          |f(x)-f(y^{-1}x)|^2
 \le\sum_{y\in\mathcal B_{M\tau^k}}
          |f(x)-f(y^{-1}x)|^2.
 \end{aligned}
\]

To compare the denominators, recall that
$\mathcal B_{c_1\tau^k}z_D\subseteq D$.
Choosing an integer $n\ge0$ such that $M\le2^n c_1$
and applying the doubling estimate $n$ times, we obtain
\[
 |\mathcal B_{M\tau^k}|
 \le|\mathcal B_{2^n c_1\tau^k}|
 \lt_{\tau,M}|\mathcal B_{c_1\tau^k}|
 =|\mathcal B_{c_1\tau^k}z_D|
 \le|D|.
\]
Thus $1/|D|\lt_{\tau,M}1/|\mathcal B_{M\tau^k}|$.
Combining the preceding estimates and interchanging
the order of summation gives
\[
 \begin{aligned}
 \|(I-E_k)f\|_2^2
 =\sum_{x\in H_Q}|f(x)-E_k f(x)|^2
 &\lt_{\tau,M}\frac1{|\mathcal B_{M\tau^k}|}
   \sum_{x\in H_Q}\sum_{y\in\mathcal B_{M\tau^k}}
             |f(x)-f(y^{-1}x)|^2\\
 &=\frac1{|\mathcal B_{M\tau^k}|}
   \sum_{y\in\mathcal B_{M\tau^k}}\|(\lambda_y-I)f\|_2^2,
 \end{aligned}
\]
which proves \eqref{dyadiclocal}.

We finally prove \eqref{dyadicshift}.
Since
\[
 E_k f(x)=\sum_{D\in\mathcal C_k}f_D\one_D(x),
 \qquad \one_D(y^{-1}x)=\one_{yD}(x),
\]
where $yD:=\{yz:z\in D\}$, we have
\[
 (\lambda_y-I)E_k f(x)
 =\sum_{D\in\mathcal C_k}f_D
       \big(\one_{yD}(x)-\one_D(x)\big).
\]
Since both $\{D:D\in\mathcal C_k\}$ and
$\{yD:D\in\mathcal C_k\}$ are partitions of $H_Q$,
at most two terms in this sum are nonzero for each $x$.
Applying Cauchy--Schwarz pointwise and summing over $x$,
we obtain
\[
 \begin{aligned}
 \|(\lambda_y-I)E_k f\|_2^2
 &\le2\sum_{D\in\mathcal C_k}|f_D|^2
          \sum_{x\in H_Q}|\one_{yD}(x)-\one_D(x)|^2\\
 &=2\sum_{D\in\mathcal C_k}|f_D|^2
          \big(|D\setminus yD|+|yD\setminus D|\big)\\
 &=4\sum_{D\in\mathcal C_k}|f_D|^2|D\setminus yD|,
 \end{aligned}
\]
where the last equality follows from $|yD|=|D|$.

It remains to estimate $|D\setminus yD|$.
If $x\in D\setminus yD$, then $x\in D$ and
$y^{-1}x\notin D$. Hence
\[
 d(x,H_Q\setminus D)
 \le d(x,y^{-1}x)
 =|x(y^{-1}x)^{-1}|_{G_0}
 =|y|_{G_0}.
\]
For $y\ne0$, applying \eqref{dyadicboundary} with
$t=|y|_{G_0}/\tau^k$ gives
\[
 |D\setminus yD|
 \le|\{x\in D:d(x,H_Q\setminus D)\le|y|_{G_0}\}|
 \lt_\tau\left(\frac{|y|_{G_0}}{\tau^k}\right)^{2\alpha}|D|.
\]
Consequently,
\[
 \begin{aligned}
 \|(\lambda_y-I)E_k f\|_2^2
 &\lt_\tau\left(\frac{|y|_{G_0}}{\tau^k}\right)^{2\alpha}
             \sum_{D\in\mathcal C_k}|D||f_D|^2\\
 &=\left(\frac{|y|_{G_0}}{\tau^k}\right)^{2\alpha}
             \|E_k f\|_2^2
 \le\left(\frac{|y|_{G_0}}{\tau^k}\right)^{2\alpha}
             \|f\|_2^2.
 \end{aligned}
\]
For $y=0$ the left-hand side vanishes.
This proves \eqref{dyadicshift} and completes the proof.
\end{proof}

\section{Jacobian rank amplification}\label{sec:rank}

For $r=Bm$ the word \eqref{wordintro} gives the phase in
Section~\ref{sec:weyl}. We show that, for each degree, the
set where the corresponding gradients are dependent has
complex dimension at most $2r-B$.

\subsection{The high-order word}

Fix $N\ge1$ and write $M:=M_N^\chi$ and
$c_N(n):=N^{-1}\chi(n/N)$. Since $c_N$ is real-valued
and counting measure on $G_0$ is translation invariant,
\[
 Mf(x)=\sum_{t\in\Z}c_N(t)f(A_0(t)^{-1}\cdot x),
 \qquad
 M^*f(x)=\sum_{s\in\Z}c_N(s)f(A_0(s)\cdot x).
\]
It follows that
\[
 \begin{aligned}
 MM^*f(x)
 &=\sum_{t,s\in\Z}c_N(t)c_N(s)
   f\big(A_0(s)\cdot A_0(t)^{-1}\cdot x\big)\\
 &=\sum_{t,s\in\Z}c_N(t)c_N(s)
   f\big((A_0(t)\cdot A_0(s)^{-1})^{-1}\cdot x\big).
 \end{aligned}
\]

For $r\in\Z_+$ and $t,s\in\R^r$, write
$z=(t_1,s_1,\ldots,t_r,s_r)$. Following the notation
of \cite[(2.23)]{IMMS}, define
$\widetilde D_r:\R^{2r}\to\G$ by
\begin{equation}\label{word}
 \widetilde D_r(z)=\widetilde D_r(t,s)
 :=A_0(t_1)\cdot A_0(s_1)^{-1}\cdots
   A_0(t_r)\cdot A_0(s_r)^{-1}.
\end{equation}
Since $g_r^{-1}\cdots g_1^{-1}=(g_1\cdots g_r)^{-1}$,
iterating the preceding identity gives
\begin{equation}\label{highpowerexpansion}
 (MM^*)^r f(x)
 =\sum_{t,s\in\Z^r}
 \left(\prod_{i=1}^r c_N(t_i)c_N(s_i)\right)
 f\big(\widetilde D_r(t,s)^{-1}\cdot x\big).
\end{equation}

By Lemma~\ref{integralBCH}(i) and \eqref{word}, we have
\[
 \widetilde D_{r,\alpha}
 \in\Z[t_1,s_1,\ldots,t_r,s_r]
 \qquad(1\le\alpha\le m).
\]
In particular, for $z,z'\in\Z^{2r}$ and $q\in\Z_+$,
\[
 z\equiv z'\pmod q
 \quad\Longrightarrow\quad
 \widetilde D_r(z)\equiv\widetilde D_r(z')\pmod q.
\]

Since dilations are automorphisms, applying \eqref{curvedilation}
to every factor in \eqref{word} gives
\begin{equation}\label{wordhomogeneity}
 \widetilde D_r(\lambda z)
 =\lambda\circ\widetilde D_r(z),
 \qquad
 \widetilde D_{r,\alpha}(\lambda z)
 =\lambda^{w_\alpha}\widetilde D_{r,\alpha}(z).
\end{equation}
Thus each nonzero coordinate $\widetilde D_{r,\alpha}$
is a homogeneous polynomial of degree $w_\alpha$.
In particular, both the number of coordinates and their
prescribed degrees are independent of $r$.

\subsection{The Jacobian rank condition}
For a polynomial map $P:\C^v\to\C^m$, write
$J_P(z)=(\partial P_i/\partial z_j)_{i,j}$, with rows indexed
by the $m$ outputs and columns by the $v$ inputs.
In particular, in the order $z=(t_1,s_1,\ldots,t_r,s_r)$,
\[
 J_{\widetilde D_r}(z)=
 \begin{pmatrix}
 \partial_{t_1}\widetilde D_r & \partial_{s_1}\widetilde D_r
 &\cdots&\partial_{t_r}\widetilde D_r & \partial_{s_r}\widetilde D_r
 \end{pmatrix}(z).
\]
Define the critical set
\[
 \Sigma_r:=\{z\in\C^{2r}:\rank J_{\widetilde D_r}(z)<m\}.
\]
It is algebraic since rank drops exactly when all $m$-rowed
square minors vanish. We take algebraic dimensions over $\C$.

\begin{lemma}[A full-rank block]\label{fullrank}
For $r_0=m$, there exists $t^*\in\R^{r_0}$ such that
$\rank J_{\widetilde D_{r_0}}(t^*,0)=m$.
\end{lemma}

\begin{proof}
As $A_0(0)=0$ is the identity, \eqref{word} gives
\[
 F(t):=\widetilde D_m(t,0)=A_0(t_1)\cdots A_0(t_m),
 \qquad t\in\R^m .
\]
For $1\le j\le m$ we have
$\partial_{t_j}F(t)=\partial_{z_{2j-1}}\widetilde D_m(t,0)$.
Hence $J_F(t)$ consists of the odd columns of the $m\times 2m$
matrix $J_{\widetilde D_m}(t,0)$. It suffices to prove
\begin{equation}\label{nonzerojacobian}
 \det J_F\not\equiv0 .
\end{equation}

Consider the right translations
\[
 \gamma_a(x):=x\cdot A_0(a),\qquad x\in\G,\quad a\in\R .
\]
The map $(x,a)\mapsto\gamma_a(x)$ is polynomial in exponential
coordinates and $\gamma_0(x)=x$. By the Lie group criterion
of Christ, Nagel, Stein and Wainger
\cite[Example~8.5, p.~515]{CNSW}, the Lie bracket condition
$(\mathcal C_{\mathfrak g})$ holds at the identity if the
positive-order derivatives of $\log A_0$ at zero generate $\g$.
Indeed, by \eqref{introcurve},
\[
 \left.\frac{d^j}{da^j}\log A_0(a)\right|_{a=0}
 =j!Y_j=j!L_{\step}X_j,\qquad 1\le j\le d,
\]
which are nonzero multiples of the generators.

By \cite[Theorem~8.8]{CNSW} the Jacobian condition
$(\mathcal C_J)$ follows. The ambient dimension is $m$, and
each iteration introduces one real parameter. Thus the
parameter map in \cite[(8.5)--(8.8)]{CNSW} at the identity is
\[
 t\longmapsto(\gamma_{t_m}\circ\cdots\circ\gamma_{t_1})(0)
 =A_0(t_1)\cdots A_0(t_m)=F(t).
\]
Its only maximal minor is $\det J_F$ up to sign. Hence
\cite[Definition~8.7]{CNSW} gives
$\partial_t^\beta(\det J_F)(0)\ne0$ for some $\beta\in\N^m$.
This proves \eqref{nonzerojacobian}. Taking $t^*$ at which
the determinant is nonzero, we obtain
\[
 m=\rank J_F(t^*)\le\rank J_{\widetilde D_m}(t^*,0)\le m ,
\]
where the last inequality uses the number of rows.

\end{proof}

\begin{lemma}[Block amplification]\label{rankamp}
Let $r_0=m$ and $r=Br_0$, where $B\in\Z_+$. Then
\[
 \dim\Sigma_r\le 2r-B.
\]
\end{lemma}

\begin{proof}
By Lemma~\ref{fullrank}, one $m\times m$ minor of
$J_{\widetilde D_{r_0}}$ is a nonzero polynomial. This minor
vanishes on $\Sigma_{r_0}$. Since the zero set of a nonzero
polynomial in $\C^{2r_0}$ has dimension at most $2r_0-1$,
\[
 \dim\Sigma_{r_0}\le 2r_0-1 .
\]
Divide the ordered pairs $(t_i,s_i)$ into $B$ consecutive
blocks $u_b$, each consisting of $r_0$ pairs. Grouping the
factors of \eqref{word} in their original order gives
\[
 \widetilde D_r(z)
 =\widetilde D_{r_0}(u_1)\cdots\widetilde D_{r_0}(u_B).
\]
Fix all blocks except $u_b$. Write $L,R$ for the products
before and after the $b$th factor, with empty products equal to
the identity. Then $\widetilde D_r(z)=\Phi(\widetilde D_{r_0}(u_b))$,
where $\Phi(x)=LxR$ on $\C^m$. By Lemma~\ref{integralBCH}(iii),
$\Phi^{-1}(x)=L^{-1}xR^{-1}$ is also polynomial. Differentiating
$\Phi^{-1}(\Phi(x))=x$ gives
$J_{\Phi^{-1}}(\Phi(x))J_\Phi(x)=I_m$, so $J_\Phi(x)$ is invertible.
The chain rule now gives
\[
 \frac{\partial\widetilde D_r}{\partial u_b}(z)
 =J_\Phi(\widetilde D_{r_0}(u_b))J_{\widetilde D_{r_0}}(u_b).
\]
The matrix on the left consists of $2r_0$ columns of the full
Jacobian. Consequently
\[
 \rank J_{\widetilde D_{r_0}}(u_b)
 =\rank\frac{\partial\widetilde D_r}{\partial u_b}(z)
 \le\rank J_{\widetilde D_r}(z).
\]
If $z\in\Sigma_r$, every $u_b$ therefore belongs to $\Sigma_{r_0}$.
Thus $\Sigma_r\subseteq(\Sigma_{r_0})^B$. By additivity of
dimension for Cartesian products of complex algebraic sets,
\[
 \dim\Sigma_r\le B\dim\Sigma_{r_0}\le B(2r_0-1)=2r-B .
\]
\end{proof}

Since $B\ge1$, the full Jacobian has rank $m$ at some point.
In particular, no coordinate of $\widetilde D_r$ is identically zero.
For each weight $j\ge2$ that occurs, let $B_j$ denote the
complex dimension of the set where the gradients
$\nabla\widetilde D_{r,\alpha}$ with $w_\alpha=j$ are linearly
dependent. They form a subset of the rows of the full Jacobian,
so this set lies in $\Sigma_r$. For $v=2r$, Lemma~\ref{rankamp}
therefore gives
\begin{equation}\label{degreecodim}
 B_j\le\dim\Sigma_r\le v-B,\qquad v-B_j\ge B .
\end{equation}

\section{Exponential sums and minor arc estimates}\label{sec:weyl}

For each $A>0$, we use Lemma~\ref{rankamp} to obtain a saving
of $N^{-A}$ on the minor arcs for all sufficiently large
convolution powers $r=Br_0$. We then deduce decay estimates
for the complete sums and oscillatory integrals that occur
on the major arcs.
For the corresponding step-two estimates, see
\cite[Propositions~2.3 and~2.4]{IMMS}.

\subsection{Exponential sums and major arcs}

Let $r=Br_0$, where $r_0=m$ and $B\in\Z_+$, and put $v=2r$.
For $N\ge1$ and a compactly supported weight $b$ on $\R^v$, set
\[
 \widetilde S_{N,r}(\theta)
 :=\sum_{z\in\Z^v}b(z/N)e(-\theta\cdot\widetilde D_r(z)),
 \qquad \theta\in\T^m.
\]
The weight in \eqref{highpowerexpansion} is
$b(z)=\prod_{i=1}^r\chi(t_i)\chi(s_i)$ for
$z=(t_1,s_1,\ldots,t_r,s_r)$.

For $S\ge1$, let
\begin{equation}\label{rationals}
 \mathfrak R^m(\le S)
 :=\left\{a/q\in\T^m:
    q\in\Z_+,\ q\le S,\ a\in\Z^m,\
    \gcd(q,a_1,\ldots,a_m)=1\right\}.
\end{equation}
Fix $0<\eta<1/4$ and define
\begin{equation}\label{majordef}
 \begin{aligned}
 \mathfrak M_N(a/q)
 &:=\left\{\theta\in\T^m:
 \|\theta_\alpha-a_\alpha/q\|_{\R/\Z}
 \le N^{-w_\alpha+\eta}\ \text{for all }\alpha\right\},\\
 \mathfrak M_N(\eta)
 &:=\bigcup_{a/q\in\mathfrak R^m(\le N^\eta)}
     \mathfrak M_N(a/q).
 \end{aligned}
\end{equation}
These boxes are pairwise disjoint for large $N$, since two
distinct centers differ in some coordinate by at least
$(qq')^{-1}\ge N^{-2\eta}>2N^{-1+\eta}$ on $\R/\Z$.
We call $\T^m\setminus\mathfrak M_N(\eta)$ the minor arcs.

\subsection{The minor arc estimate}

\begin{proposition}\label{weyl}
Let $A>0$ and $0<\eta<1/4$. For every sufficiently large $B$
and every $b\in C_c^\infty(\R^v)$, we have
\begin{equation}\label{weylbound}
 N^{-v}|\widetilde S_{N,r}(\theta)|
 \lt_{A,\eta,r,b} N^{-A},
 \qquad N\ge1,\quad \theta\notin\mathfrak M_N(\eta).
\end{equation}
The same bound holds uniformly for $b=\one_{\mathcal B}$,
where $\mathcal B$ ranges over all axis-parallel boxes
in a fixed cube $[-C,C]^v$, with $C\ge1$. In this case
the constant may depend on $C$ in place of $b$.
\end{proposition}

\begin{proof}
It suffices to treat box indicators. Indeed, for a smooth $b$
supported in $[-C,C]^v$, repeated integration gives
\[
 b(u)=\int_{[-C,C]^v}
 (\partial_1\cdots\partial_v b)(y)
 \prod_{\nu=1}^v\one_{[y_\nu,C]}(u_\nu)\,dy.
\]
Substitution in the finite sum bounds its absolute value by
$\|\partial_1\cdots\partial_v b\|_1$ times the supremum of
the corresponding box sums.

Let $b=\one_{\mathcal B}$, $P=CN$ and
$L=P^{-v}|\widetilde S_{N,r}(\theta)|$.
We may assume that $N$ is large and $L>P^{-A}$, since otherwise
\eqref{weylbound} is immediate. By Section~\ref{sec:rank},
each $\widetilde D_{r,\alpha}$ is an integral form of degree
$w_\alpha$. Put
\[
 D:=\max_\alpha w_\alpha,\qquad
 r_j:=\#\{\alpha:w_\alpha=j\},\qquad
 \Delta:=\{2\le j\le D:r_j>0\}.
\]
Recall from \eqref{degreecodim} that
\[
 v-B_j\ge B,\qquad j\in\Delta,
\]
whereas $D$ and the $r_j$ are independent of $B$.

\medskip
\noindent\emph{Simultaneous approximation in degrees $j\ge2$.}
We apply the descending argument of Browning and Heath-Brown
\cite[Sections~4--6]{BH} with modulus $M=1$.
At degree $j$, their Lemma~4.1 applies on any axis-parallel
box $N\mathcal B\subseteq[-P,P]^v$ with
\[
 f(z)=-\sum_{w_\alpha\le j}
 \theta_\alpha\widetilde D_{r,\alpha}(z).
\]
Its bound depends on $f$ only through its degree-$j$ part.
Although Browning and Heath-Brown assume $r_1=0$ in the setup
of \cite[(1.3)]{BH},
the term $-\theta_1\widetilde D_{r,1}$ is allowed here
as a lower-degree term of $f$ at every step $j\ge2$.
The subsequent counting and determinant estimates in the
proof of their Lemma~6.1 use only the degree-$j$ forms and
the bound from Lemma~4.1. Hence the same alternatives hold
uniformly in the box and in $\theta_1$.

Starting with $q=Q=1$, we treat $j\in\Delta$ in decreasing
order. Suppose that
\[
 1\le q\le Q,\qquad
 \|q\theta_\alpha\|_{\R/\Z}\le QP^{-w_\alpha}
 \quad(w_\alpha>j).
\]
For $w_\alpha>j$, choose real lifts of $\theta_\alpha$ and write
$\theta_\alpha=a_\alpha/q+\beta_\alpha$ with $a_\alpha\in\Z$
and $|\beta_\alpha|\le (Q/q)P^{-w_\alpha}$. The full phase is
$f+q^{-1}g_1+g_2$, where
\[
 g_1=-\sum_{w_\alpha>j}a_\alpha\widetilde D_{r,\alpha},
 \qquad
 g_2=-\sum_{w_\alpha>j}\beta_\alpha\widetilde D_{r,\alpha}.
\]
Here $g_1$ has integer coefficients. By homogeneity, for every
multi-index $\nu$ and $z\in[-P,P]^v$,
\[
 |\partial^\nu g_2(z)|
 \lt_{r,\nu}\sum_{w_\alpha>j}|\beta_\alpha|P^{w_\alpha-|\nu|}
 \lt_{r,\nu}(Q/q)P^{-|\nu|}.
\]
Thus \cite[(4.1)]{BH} holds with $\varphi=Q/q$, and the
rational part $q^{-1}g_1$ remains in the sum.
The argument of \cite[Lemma~6.1]{BH}, using their Lemma~5.1
with $n=v$ and $d=j$, therefore gives either
\begin{equation}\label{BHsmall}
 L^{2^{j-1}}\le (Q/P)^{v-B_j}(\log P)^{v+1},
\end{equation}
or there is a positive integer $h$ such that
\begin{equation}\label{BHrat}
 \begin{aligned}
 h&\le H_j:=
 \big((\log P)^{v+1}L^{-2^{j-1}}\big)^{(j-1)r_j/(v-B_j)}
 \log P,\\
 \|qh\theta_\alpha\|_{\R/\Z}&\le QH_jP^{-j}
 \qquad(w_\alpha=j).
 \end{aligned}
\end{equation}
In the second case we replace $(q,Q)$ by $(qh,QH_j)$.
The previous bounds persist since
$\|qh\theta_\alpha\|_{\R/\Z}\le h\|q\theta_\alpha\|_{\R/\Z}$.

Set
\[
 C_0:=2^{D-1}+\sum_{j\in\Delta}2^{j-1}(j-1)r_j
\]
and choose $B$ so large that
\begin{equation}\label{choiceB}
 AC_0/B<\eta/8,\qquad 3v\eta/4>A.
\end{equation}
If $J$ is the set of degrees already treated by
\eqref{BHrat}, then $L>P^{-A}$ and $v-B_j\ge B$ give
\[
 Q=\prod_{j\in J}H_j
 \le (\log P)^{O_r(1)}P^{AC_0/B}
 \le N^{\eta/4}
\]
for sufficiently large $N$. But
\eqref{BHsmall} would imply
\[
 P^{1-\eta/8}
 < P L^{2^{j-1}/(v-B_j)}
 \le Q(\log P)^{(v+1)/(v-B_j)},
\]
which is impossible for large $N$. Thus \eqref{BHrat} holds
at every stage. With the final denominator $q$ we obtain
\begin{equation}\label{highrational}
 q\le N^{\eta/4},\qquad
 \theta_\alpha=a_\alpha/q+\beta_\alpha\pmod 1,\qquad
 |\beta_\alpha|\le N^{-w_\alpha+\eta/4}
 \quad(w_\alpha\ge2).
\end{equation}

\medskip
\noindent\emph{The linear coordinate.}
The only coordinate of weight one is $\widetilde D_{r,1}$.
Since $\theta\notin\mathfrak M_N(\eta)$,
\eqref{highrational} implies
\begin{equation}\label{firstlinear}
 \|q\theta_1\|_{\R/\Z}>qN^{-1+\eta}.
\end{equation}
Otherwise, choosing $a_1$ to be a nearest integer to
$q\theta_1$ and reducing $a/q$ would give
$\theta\in\mathfrak M_N(\eta)$.

Write $z=qn+c$ with $n\in\Z^v$ and $c\in\{0,\ldots,q-1\}^v$.
Then $\widetilde D_r(qn+c)\equiv\widetilde D_r(c)\pmod q$
by integrality.

Moreover, by \eqref{layerprod} and \eqref{word},
\[
 \widetilde D_{r,1}(z)
 =\sum_{i=1}^r(t_i-s_i)
 =\sum_{\nu=1}^v(-1)^{\nu+1}z_\nu.
\]
Combining these observations with \eqref{highrational}
and the homogeneity in \eqref{wordhomogeneity}, we obtain
\[
 e\big(-\theta\cdot\widetilde D_r(qn+c)\big)
 =\omega_c\,H\left(\frac{qn+c}{N}\right)
 \prod_{\nu=1}^v
 e\big((-1)^\nu q\theta_1 n_\nu\big),
\]
where
\[
 H(u):=e\left(-\sum_{w_\alpha\ge2}
 \beta_\alpha N^{w_\alpha}\widetilde D_{r,\alpha}(u)\right),
 \qquad
 \omega_c:=e(-\theta\cdot\widetilde D_r(c))/H(c/N).
\]
Thus $|\omega_c|=1$. By \eqref{highrational}, all derivatives
of the phase of $H$ on $[-C,C]^v$ are $O_{r,C}(N^{\eta/4})$.
Each differentiation introduces at most one such factor, so derivatives
of $H$ of order $k\le v$ are $O_{r,C}(N^{k\eta/4})$.
Each one-dimensional partial sum is
$O(\|q\theta_1\|_{\R/\Z}^{-1})$
by \eqref{geompartials}.
Applying \eqref{multiab} on each of the $q^v$ residue classes
and using \eqref{firstlinear}, we obtain
\[
 N^{-v}|\widetilde S_{N,r}(\theta)|
 \lt_{r,C}
 \left(\frac{qN^{\eta/4}}{N\|q\theta_1\|_{\R/\Z}}\right)^v
 \le N^{-3v\eta/4}.
\]
This proves \eqref{weylbound} by \eqref{choiceB}.
\end{proof}

\subsection{Complete sums and oscillatory integrals}

For a reduced vector $a/q\in\T^m$ and $\xi\in\R^m$, define
\begin{align}
 \widetilde G_r(a/q)
 &:=q^{-v}\sum_{z\in(\Z/q\Z)^v}
 e\big(-a\cdot\widetilde D_r(z)/q\big),\label{gauss}\\
 \widetilde P_r(\xi)
 &:=\int_{\R^v} b(u)e(-\xi\cdot\widetilde D_r(u))\,du.
 \label{osc}
\end{align}
Here and below $b(z)=\prod_{i=1}^r\chi(t_i)\chi(s_i)$.

\begin{corollary}\label{arithdecay}
For any $A_*,L_0>0$ and every sufficiently large $B$, we have
\begin{equation}\label{gaussbound}
 |\widetilde G_r(a/q)|\lt q^{-A_*},\qquad
 |\widetilde P_r(\xi)|\lt (1+|\xi|)^{-L_0}
\end{equation}
uniformly in reduced $a/q$ and $\xi\in\R^m$, with constants
allowed to depend on $A_*,L_0$ and $r$.
\end{corollary}

\begin{proof}
Apply Proposition~\ref{weyl} with
\[
 K=L_0+2,\qquad
 \eta=1/(2K),\qquad
 A=\max\{1,A_*/2\}.
\]
For $q>1$, take $N=q^2$. Every center of denominator
$q'\le q^{2\eta}$ differs from $a/q$ in some coordinate by
at least
\[
 (qq')^{-1}\ge q^{-1-2\eta}>q^{-2+2\eta},
\]
so $a/q$ lies on the minor arcs. By periodicity and the box
estimate in \eqref{weylbound},
\[
 |\widetilde G_r(a/q)|
 =\left|N^{-v}\sum_{z\in\{1,\ldots,N\}^v}
 e\big(-a\cdot\widetilde D_r(z)/q\big)\right|
 \lt q^{-2A}.
\]

For the integral, let $R=|\xi|_\infty$ be large and take
$N=R^K$ and $\theta_\alpha=N^{-w_\alpha}\xi_\alpha$.
Since $|\theta|_\infty\le R/N=o(1)$ and
\[
 \max_\alpha N^{w_\alpha}|\theta_\alpha|=R>N^\eta,
\]
the zero center is excluded. Every nonzero center has a
coordinate at distance at least $N^{-\eta}$ from zero on
$\R/\Z$, whereas $R/N+N^{-1+\eta}=o(N^{-\eta})$.
Thus $\theta\notin\mathfrak M_N(\eta)$.

The $C^1$ norm of
$u\mapsto b(u)e(-\xi\cdot\widetilde D_r(u))$
is $O_{r,b}(1+R)$. Hence \eqref{mesh} and
\eqref{wordhomogeneity} give
\[
 \widetilde P_r(\xi)
 =N^{-v}\widetilde S_{N,r}(\theta)
  +O_{r,b}\big((1+R)/N\big).
\]
By \eqref{weylbound}, the right-hand side is
$O(R^{-KA}+R^{1-K})=O(R^{-L_0})$.
The cases $q=1$ and bounded $R$ follow directly from
\eqref{gauss} and \eqref{osc}.
\end{proof}

\section{A nilpotent circle method}\label{sec:power}

We apply the high-order $T^*T$ argument of
\cite[Section~5]{IMMS} with $T=(M_N^\chi)^*$.
Thus we expand the kernel of $(M_N^\chi(M_N^\chi)^*)^r$.
Coordinate Fourier inversion will
give a common smooth factor times a periodic sum, with an
$\ell^1$ error small enough for Section~\ref{sec:approx}.

\subsection{The discrete kernel and its continuous density}

As in Section~\ref{sec:weyl}, take $r=Bm$, $v=2r$ and
$b(z)=\prod_{i=1}^r\chi(t_i)\chi(s_i)$. We use the word
$\widetilde D_r$ in \eqref{word}.

\medskip
\noindent\textbf{The discrete kernel.}
By \eqref{opproduct} and \eqref{opadjoint},
the kernels in a product of convolution operators occur in
reverse order. Thus, for $N\ge1$,
\[
 (M_N^\chi(M_N^\chi)^*)^r f=f*\mathsf B_{N,r},
 \qquad
 \mathsf B_{N,r}:=\big((G_N^\chi)^* * G_N^\chi\big)^{*r},
\]
where $*r$ denotes $r$-fold group convolution.
Taking $f=\one_{\{0\}}$ in \eqref{highpowerexpansion} and
using $\one_{\{0\}}*\mathsf B_{N,r}=\mathsf B_{N,r}$, we obtain
\[
 \mathsf B_{N,r}(g)
 =N^{-v}\sum_{z\in\Z^v}b(z/N)
   \one_{\{\widetilde D_r(z)\}}(g),\qquad g\in G_0.
\]
Taking the coordinate Fourier transform and using
Section~\ref{sec:weyl} yields
\begin{equation}\label{coordft}
 \widehat{\mathsf B}_{N,r}(\theta)
 =N^{-v}\sum_{z\in\Z^v}b(z/N)e(-\theta\cdot\widetilde D_r(z))
 =N^{-v}\widetilde S_{N,r}(\theta).
\end{equation}

\medskip
\noindent\textbf{The continuous density.}
Define a measure $\nu$ in the exponential coordinates $\G=\R^m$
by
\[
 \int_{\R^m}h(g)\,d\nu(g)
 :=\int_{\R^v} b(u) h(\widetilde D_r(u))\,du
\]
for bounded Borel $h$. It is a probability supported in the
compact set $\widetilde D_r(\supp b)$, since $b\ge0$ and
$\int b=(\int\chi)^{2r}=1$ by \eqref{chinormalization}.
Taking $h(g)=e(-\xi\cdot g)$ for $\xi\in\R^m$ gives
$\widehat\nu(\xi):=\int h\,d\nu=\widetilde P_r(\xi)$ by \eqref{osc}.

Choose $L_0>m+1$ and $B$ sufficiently large in
Corollary~\ref{arithdecay}. Then
\[
 \int_{\R^m}(1+|\xi|)|\widetilde P_r(\xi)|\,d\xi
 \lt\int_{\R^m}(1+|\xi|)^{1-L_0}\,d\xi<\infty .
\]
By Fourier inversion for finite measures, $\nu$ has density
\begin{equation}\label{densityfourier}
 \mathsf B_{1,r}^\#(g)
 :=\int_{\R^m}\widetilde P_r(\xi)e(\xi\cdot g)\,d\xi .
\end{equation}
Differentiation in $g_j$ inserts $2\pi i\xi_j$ under the
integral, so the preceding bound and dominated convergence
give continuous first derivatives. By continuity and the
properties of $\nu$,
\[
 \mathsf B_{1,r}^\#\ge0,\qquad
 \int_{\G}\mathsf B_{1,r}^\#=1,\qquad
 \supp\mathsf B_{1,r}^\#\subseteq\widetilde D_r(\supp b).
\]
For $N>0$ set
\begin{equation}\label{densityscale}
 \mathsf B_{N,r}^\#(g):=N^{-\D}\mathsf B_{1,r}^\#(N^{-1}\circ g).
\end{equation}
We use the same notation on $G_0$ by restriction. On frequency
vectors write $(N\circ\xi)_\alpha=N^{w_\alpha}\xi_\alpha$.

\subsection{An asymptotic formula for the discrete kernel}

\begin{proposition}\label{expansion}
Fix $0<\eta<1/(2m+3)$ and $A_*>m+3$.
Fix any sufficiently large $r=Br_0$. There exists
$c_0>0$ such that for $N\ge1$ and $g\in G_0$,
\begin{equation}\label{expansionformula}
 \begin{aligned}
 \mathsf B_{N,r}(g)&=\mathsf B_{N,r}^\#(g)
 \sum_{a/q\in\mathfrak R^m(\le N^\eta)}
 \widetilde G_r(a/q)e(a\cdot g/q)+\mathrm{Err}_N(g),
 \\
 \|\mathrm{Err}_N\|_{\ell^1(G_0)}&\lt N^{-c_0}.
 \end{aligned}
\end{equation}
Here $\mathrm{Err}_N$ denotes the remainder. The same $r$ gives
$|\widetilde G_r(a/q)|\lt q^{-A_*}$ for every reduced $a/q$
and $\mathsf B_{1,r}^\#\in C_c^1(\G)$. The implicit constants
may depend on $r,\eta,A_*$ and are uniform in $N$ and $a/q$.
\end{proposition}

\begin{proof}
Fix $A>\D$ and $L_0>m+1$. Choose $r=Br_0$ to satisfy
Proposition~\ref{weyl} and Corollary~\ref{arithdecay} for these
parameters. This is possible since the lower bounds on the number
of blocks in \eqref{choiceB} and in the proof of the corollary
are finite. We may take $N$ large enough that the boxes in
\eqref{majordef} are disjoint.

\medskip
\noindent\emph{Step 1.}
For a center $a/q$ in \eqref{rationals} with $q\le N^\eta$,
write each point of its arc as $\theta=a/q+\beta$ with
$|\beta_\alpha|\le N^{-w_\alpha+\eta}$. Set
$\zeta=N\circ\beta$ and
$b_\zeta(u)=b(u)e(-\zeta\cdot\widetilde D_r(u))$.
Then $|\zeta|_\infty\le N^\eta$, so the chain rule gives
$\|b_\zeta\|_{C^1}\lt N^\eta$
on a fixed compact support. Splitting \eqref{coordft} into
residue classes and using \eqref{wordhomogeneity}, we get
\[
 \widehat{\mathsf B}_{N,r}(a/q+\beta)
 =q^{-v}\sum_{c\bmod q}e(-a\cdot\widetilde D_r(c)/q)
 \left(\frac qN\right)^v
 \sum_{n\in\Z^v}b_\zeta\big((qn+c)/N\big).
\]
The phase at $a/q$ is constant on each class because
$\widetilde D_r$ has integer coefficients.
For each $c$ we use \eqref{mesh} with translation $c/N$
and spacing $q/N$ in every variable. This gives
\[
 \left|\left(\frac qN\right)^v
 \sum_{n\in\Z^v}b_\zeta((qn+c)/N)-\widetilde P_r(\zeta)\right|
 \lt \frac qN\|b_\zeta\|_{C^1}
 \lt N^{-1+2\eta}.
\]
There are $q^v$ such errors and the outer sum has the
normalizing factor $q^{-v}$.
Consequently,
\begin{equation}\label{pointmajor}
 \widehat{\mathsf B}_{N,r}(a/q+\beta)
 =\widetilde G_r(a/q)\widetilde P_r(N\circ\beta)
   +O(N^{-1+2\eta}).
\end{equation}

\medskip
\noindent\emph{Step 2.}
Fix $g\in G_0$. By coordinate Fourier inversion \eqref{coordinateinversion} and the
disjointness of the major arcs in \eqref{majordef}, we have
\[
 \begin{aligned}
 \mathsf B_{N,r}(g)
 &=\int_{\T^m}\widehat{\mathsf B}_{N,r}(\theta)
      e(\theta\cdot g)\,d\theta\\
 &=\sum_{a/q\in\mathfrak R^m(\le N^\eta)}
   \int_{\mathfrak M_N(a/q)}
      \widehat{\mathsf B}_{N,r}(\theta)e(\theta\cdot g)\,d\theta+\int_{\T^m\setminus\mathfrak M_N(\eta)}
      \widehat{\mathsf B}_{N,r}(\theta)e(\theta\cdot g)\,d\theta.
 \end{aligned}
\]
Here $d\theta$ is normalized Lebesgue measure on $\T^m$.

Fix a center $a/q\in\mathfrak R^m(\le N^\eta)$. On
$\mathfrak M_N(a/q)$ write $\theta=a/q+\beta$ modulo $\Z^m$,
where $\beta$ ranges over the box
\[
 \mathcal U_N:=
 \prod_\alpha[-N^{-w_\alpha+\eta},N^{-w_\alpha+\eta}]
 \subseteq\R^m.
\]
For large $N$ each side length is less than one, so translation
by $a/q$ modulo $\Z^m$ maps $\mathcal U_N$ bijectively onto
$\mathfrak M_N(a/q)$ and preserves measure. Since $g\in\Z^m$
in our coordinates, $e(\theta\cdot g)=e(a\cdot g/q)e(\beta\cdot g)$.
Substituting \eqref{pointmajor}, we obtain
\[
 \begin{aligned}
 &\int_{\mathfrak M_N(a/q)}
   \widehat{\mathsf B}_{N,r}(\theta)e(\theta\cdot g)\,d\theta\\
 &\quad=\int_{\mathcal U_N}
   \widehat{\mathsf B}_{N,r}(a/q+\beta)
   e\big((a/q+\beta)\cdot g\big)\,d\beta\\
 &\quad=\widetilde G_r(a/q)e(a\cdot g/q)
   \int_{\mathcal U_N}\widetilde P_r(N\circ\beta)
          e(\beta\cdot g)\,d\beta
   +O\big(N^{-1+2\eta}|\mathcal U_N|\big).
 \end{aligned}
\]

We now identify the continuous factor. Set $\zeta=N\circ\beta$,
so $\zeta_\alpha=N^{w_\alpha}\beta_\alpha$.
Writing $|\zeta|_\infty=\max_\alpha|\zeta_\alpha|$, we have
\[
 \beta\in\mathcal U_N
 \quad\Longleftrightarrow\quad
 |\zeta|_\infty\le N^\eta,\qquad
 d\beta=\Big(\prod_\alpha N^{-w_\alpha}\Big)d\zeta
       =N^{-\D}\,d\zeta,
\]
since $\D=\sum_\alpha w_\alpha$. Moreover,
\[
 \beta\cdot g
 =\sum_\alpha\zeta_\alpha N^{-w_\alpha}g_\alpha
 =\zeta\cdot(N^{-1}\circ g).
\]
Thus the main term on this arc is
\[
 N^{-\D}\widetilde G_r(a/q)e(a\cdot g/q)
 \int_{|\zeta|_\infty\le N^\eta}
 \widetilde P_r(\zeta)e\big(\zeta\cdot(N^{-1}\circ g)\big)\,d\zeta.
\]
By \eqref{densityfourier} and \eqref{densityscale},
\[
 \begin{aligned}
 &N^{-\D}\int_{|\zeta|_\infty\le N^\eta}\widetilde P_r(\zeta)
 e(\zeta\cdot(N^{-1}\circ g))\,d\zeta\\
 &\qquad=\mathsf B_{N,r}^\#(g)+
 O\left(N^{-\D}\int_{|\zeta|_\infty>N^\eta}
                       |\widetilde P_r(\zeta)|\,d\zeta\right).
 \end{aligned}
\]
Multiplication by $\widetilde G_r(a/q)e(a\cdot g/q)$ gives
the summand in \eqref{expansionformula} and multiplies the
error bound by $|\widetilde G_r(a/q)|$.

\medskip
\noindent\emph{Step 3.}
Summing the extended main terms over $a/q$ gives the main
term in \eqref{expansionformula}. We estimate the three
contributions to $\mathrm{Err}_N(g)$ uniformly in $g$.

\smallskip
\noindent\emph{(i) The approximation on the major arcs.}
For each $q$ there are at most $q^m$ choices of $a$ modulo $q$.
Consequently,
\[
 \#\mathfrak R^m(\le N^\eta)
 \le\sum_{q\le N^\eta}q^m\lt N^{(m+1)\eta},
 \qquad
 |\mathcal U_N|=\prod_\alpha(2N^{-w_\alpha+\eta})
 =2^mN^{-\D+m\eta}.
\]
Summing the integrated error from \eqref{pointmajor} over
all these arcs gives a bound of
\[
 \sum_{a/q\in\mathfrak R^m(\le N^\eta)}
 N^{-1+2\eta}|\mathcal U_N|
 \lt N^{(m+1)\eta}N^{-1+2\eta}N^{-\D+m\eta}
 =N^{-\D-1+(2m+3)\eta}.
\]

\smallskip
\noindent\emph{(ii) The tails of the oscillatory integrals.}
Here each error carries the factor $|\widetilde G_r(a/q)|$.
Using \eqref{gaussbound} and $A_*>m+3$, we obtain
\[
 \sum_{a/q\in\mathfrak R^m(\le N^\eta)}
 |\widetilde G_r(a/q)|
 \lt\sum_{q\ge1}q^{m-A_*}<\infty.
\]
Let $|\zeta|$ denote the Euclidean norm. Since
$|\zeta|_\infty\le|\zeta|$ and $L_0>m$, the second estimate
in \eqref{gaussbound} and polar coordinates give
\[
 \begin{aligned}
 \int_{|\zeta|_\infty>N^\eta}|\widetilde P_r(\zeta)|\,d\zeta
 \lt\int_{|\zeta|>N^\eta}|\zeta|^{-L_0}\,d\zeta
 \lt\int_{N^\eta}^\infty t^{m-1-L_0}\,dt
 =\frac{N^{-\eta(L_0-m)}}{L_0-m}.
 \end{aligned}
\]
Hence the sum of the extension errors in Step~2 is bounded by
\[
 N^{-\D}
 \sum_{a/q\in\mathfrak R^m(\le N^\eta)}
 |\widetilde G_r(a/q)|
 \int_{|\zeta|_\infty>N^\eta}|\widetilde P_r(\zeta)|\,d\zeta
 \lt N^{-\D-\eta(L_0-m)}.
\]

\smallskip
\noindent\emph{(iii) The minor arcs.}
By \eqref{coordft}, \eqref{weylbound} and $|\T^m|=1$,
\[
 \left|\int_{\T^m\setminus\mathfrak M_N(\eta)}
 \widehat{\mathsf B}_{N,r}(\theta)e(\theta\cdot g)\,d\theta\right|
 \le\sup_{\theta\notin\mathfrak M_N(\eta)}
 N^{-v}|\widetilde S_{N,r}(\theta)|\lt N^{-A}.
\]
Combining (i)--(iii) yields
\[
 \|\mathrm{Err}_N\|_{\ell^\infty(G_0)}
 \lt N^{-\D-1+(2m+3)\eta}
    +N^{-\D-\eta(L_0-m)}+N^{-A}.
\]

We use the support of the total error in \eqref{expansionformula}.
The three errors need not be compactly supported separately.
If $\mathsf B_{N,r}(g)\ne0$, then $g=\widetilde D_r(z)$ for
some $z/N\in\supp b$. Hence by \eqref{wordhomogeneity},
$N^{-1}\circ g=\widetilde D_r(z/N)\in\widetilde D_r(\supp b)$.
The same inclusion holds when $\mathsf B_{N,r}^\#(g)\ne0$
by its definition. Thus both terms are supported in
$|g|_{G_0}\le CN$. Applying \eqref{latticecount} with $Q=1$
and $H_1=G_0$, we conclude that
\[
 \begin{aligned}
 \|\mathrm{Err}_N\|_{\ell^1(G_0)}
 &\le \#\{g\in G_0:|g|_{G_0}\le CN\}
       \|\mathrm{Err}_N\|_{\ell^\infty(G_0)}\\
 &\lt N^\D\|\mathrm{Err}_N\|_{\ell^\infty(G_0)}\\
 &\lt N^{-(1-(2m+3)\eta)}
      +N^{-\eta(L_0-m)}+N^{-(A-\D)}.
 \end{aligned}
\]
Since $0<\eta<1/(2m+3)$, $L_0>m$ and $A>\D$, we may take
\[
 c_0:=\min\{1-(2m+3)\eta,\ \eta(L_0-m),\ A-\D\}>0.
\]
Choose $N_0$ so that the preceding proof applies for $N>N_0$.
For $1\le N\le N_0$ the discrete kernel has mass
$\|G_N^\chi\|_1^{2r}\lt1$. The main term has bounded
$\ell^1$ norm by \eqref{latticecount} and
$\sum_{q\ge1}q^{m-A_*}<\infty$. Their difference is therefore
$O(1)$ in $\ell^1$, which is $O_{N_0}(N^{-c_0})$ on this range.
This proves \eqref{expansionformula} for all $N\ge1$.

\end{proof}

In particular, $r$ can be chosen independently of $N$ and all moduli.

\section{Cancellation on residue classes}\label{sec:approx}

\subsection{Using the asymptotic formula in a product}
In \cite[Section~9.2]{IMMS}, differences of averages act on
products of adjoint averages. Here we control such products
by the sums of the smaller kernel on residue classes.
For the rest of the proof take $\eta=1/(4m+6)$ and $A_*=m+4$
in Proposition~\ref{expansion}. With $A=\D+1$ and $L_0=m+2$
in its proof, fix one sufficiently large $r=Bm$ once and for all.
We may then take $c_0=1/(2m+3)$. This choice of $r$ is independent
of all scales, moduli and the number of factors in a product.

For each operator $T$ in
the product, we first establish the desired estimate
with $T$ replaced by $(TT^*)^{r+1}$. We then recover
the original operators one at a time by repeated
applications of the Cauchy--Schwarz inequality.

To explain the choice of the exponent $r+1$, write
$M=M_N^\chi$ and recall that
\[
 (MM^*)^r=T_{\mathsf B_{N,r}}.
\]
Since $T$ may be either $M$ or $M^*$, we need to
consider both $(MM^*)^{r+1}$ and $(M^*M)^{r+1}$.
By associativity of operator composition, we have
\begin{equation}\label{insertB}
 \begin{aligned}
 (MM^*)^{r+1}
 &=(MM^*)^rMM^*
 =T_{\mathsf B_{N,r}}MM^*,\\
 (M^*M)^{r+1}
 &=M^*(MM^*)^rM
 =M^*T_{\mathsf B_{N,r}}M.
 \end{aligned}
\end{equation}
Thus one expansion \eqref{expansionformula} suffices in both
cases. By \eqref{densityscale}, its smooth factor is the normalized dilation of
$\mathsf B_{1,r}^\#\in C_c^1(\G)$ and has bounded $\ell^1(G_0)$
norm by \eqref{latticecount}. By \eqref{gaussbound},
$|\widetilde G_r(a/q)|\lt q^{-A_*}$.
Since there are at most $q^m$ reduced numerators
for each denominator $q$, we obtain
\begin{equation}\label{weightedgausssum}
 \begin{aligned}
 \sum_{a/q\in\mathfrak R^m(\le N^\eta)}
 q\,|\widetilde G_r(a/q)|
 &\lt\sum_{q\le N^\eta}q\cdot q^m\cdot q^{-A_*}\\
 &\le\sum_{q\ge1}q^{m+1-A_*}
 \lt1,
 \end{aligned}
\end{equation}
where the last inequality follows from $A_*>m+3$.

We now introduce the following important lemma.

\begin{lemma}[Cancellation for a product of averages]\label{nsproduct}
Let $1\le t\le N$ and let $K$ be a kernel on $G_0$ with
$\|K\|_1\le C$ supported in $|x|_{G_0}\le Ct$. Suppose that
for some $\delta\ge0$ and every $q\in\Z_+$,
\begin{equation}\label{nsres}
 \sum_{b\in J_q}\left|\sum_{y\equiv b\ (q)}K(y)\right|
 \le Cq\delta .
\end{equation}
Let $h\ge1$ be an integer. For each $1\le i\le h$ let
$N_i\ge N$ and take $T_i=M_{N_i}^\chi$ or $T_i=(M_{N_i}^\chi)^*$.
If $\|f_i\|_2\le A$ and $\|f_i\|_\infty\le1$, then
\begin{equation}\label{nsprodineq}
 \left\|T_K\left(\prod_{i=1}^h T_i f_i\right)\right\|_2
 \lt_{h,C} A\left(\delta+\frac tN+N^{-c_0}\right)^{(2r+3)^{-h}} .
\end{equation}
For $h=1$ no $\ell^\infty$ bound on the input is needed, so
taking $A=1$ gives an operator norm bound for $T_K T_1$.
\end{lemma}

\begin{proof}
\medskip
\noindent\emph{Step 1.}
We first replace each $T_i$ by $(T_iT_i^*)^{r+1}$.
Fix $i$ and put $M=M_{N_i}^\chi$. By \eqref{insertB},
\[
 (T_iT_i^*)^{r+1}f_i=
 \begin{cases}
 T_{\mathsf B_{N_i,r}}(MM^*f_i),&T_i=M,\\
 M^*T_{\mathsf B_{N_i,r}}(Mf_i),&T_i=M^* .
 \end{cases}
\]

Since
\[
 \frac1{N_i}\sum_{n\in\Z}\chi(n/N_i)\lt1,
\]
Young's inequality \eqref{basicYoung} gives
\[
 \|Mf_i\|_p+\|MM^*f_i\|_p\lt\|f_i\|_p,
 \qquad p\in\{2,\infty\}.
\]
Hence we may absorb $MM^*$ in the first case and $M$
in the second case into the input $f_i$, retaining the
same notation, at the cost of a fixed multiplicative
constant.

In the second case the outer adjoint gives
\[
 M^*T_{\mathsf B_{N_i,r}}f_i(x)
 =\frac1{N_i}\sum_{n\in\Z}\chi(n/N_i)
 (T_{\mathsf B_{N_i,r}}f_i)(A_0(n)x).
\]
By the triangle inequality and the uniform bound on
the sum of the weights, it therefore suffices to estimate
products of factors of the form
\[
 (T_{\mathsf B_{N_i,r}}f_i)(v_i x),
\]
uniformly in $v_i$, where $v_i=0$ (the identity) in the
first case and $v_i=A_0(n)$ in the second case.
Since $\supp\chi\subseteq[-2,2]$, we have $|n|\le2N_i$
whenever $\chi(n/N_i)\ne0$. Thus \eqref{curvedilation}
gives $|v_i|_{G_0}\le2N_i$ in both cases.

We now apply \eqref{expansionformula}. Recalling the
definition of convolution in \eqref{introconvolution},
we obtain
\[
 \begin{aligned}
 (T_{\mathsf B_{N_i,r}}f_i)(v_i x)
 &=\sum_{y\in G_0}
 \mathsf B_{N_i,r}(y)f_i(y^{-1}v_i x)\\
 &=
 \sum_{a/q\in\mathfrak R^m(\le N_i^\eta)}
 \widetilde G_r(a/q)
 \sum_{y\in G_0}\mathsf B_{N_i,r}^\#(y)
 e(a\cdot y/q)f_i(y^{-1}v_i x)+(T_{\mathrm{Err}_{N_i}}f_i)(v_i x).
 \end{aligned}
\]

We first estimate the contribution of all terms containing
at least one error factor. To make this explicit, write
\[
 (T_{\mathsf B_{N_i,r}}f_i)(v_i x)
 =F_i(x)+E_i(x),
\]
where
\[
 \begin{aligned}
 F_i(x)
 &:=
 \sum_{a/q\in\mathfrak R^m(\le N_i^\eta)}
 \widetilde G_r(a/q)
 \sum_{y\in G_0}\mathsf B_{N_i,r}^\#(y)
 e(a\cdot y/q)f_i(y^{-1}v_i x),\\
 E_i(x)
 &:=(T_{\mathrm{Err}_{N_i}}f_i)(v_i x).
 \end{aligned}
\]
Thus we need to estimate
\[
 \left\|
 T_K\left(\prod_{i=1}^h(F_i+E_i)\right)
 \right\|_2.
\]

Recall from \eqref{expansionformula} that
\[
 \|\mathrm{Err}_{N_i}\|_1\lt N_i^{-c_0}.
\]
Since left translation preserves counting measure,
Young's inequality gives
\[
 \begin{aligned}
 \|E_i\|_2
 =\|T_{\mathrm{Err}_{N_i}}f_i\|_2\le\|\mathrm{Err}_{N_i}\|_1\|f_i\|_2
 \lt AN_i^{-c_0}
 \le AN^{-c_0},
 \end{aligned}
\]
where we used $N_i\ge N$ in the last inequality.

Suppose first that $h\ge2$. Recall that
$\|f_i\|_\infty\lt1$. Since $|e(a\cdot y/q)|=1$,
the triangle inequality gives
\[
 \begin{aligned}
 \|F_i\|_\infty
 &\le
 \sum_{a/q\in\mathfrak R^m(\le N_i^\eta)}
 |\widetilde G_r(a/q)|
 \sum_{y\in G_0}|\mathsf B_{N_i,r}^\#(y)|
 \|f_i\|_\infty\lt1.
 \end{aligned}
\]
Indeed, by \eqref{weightedgausssum} and $q\ge1$,
\[
 \begin{aligned}
 \sum_{a/q\in\mathfrak R^m(\le N_i^\eta)}
 |\widetilde G_r(a/q)|
 &\le
 \sum_{a/q\in\mathfrak R^m(\le N_i^\eta)}
 q|\widetilde G_r(a/q)|\lt1,
 \end{aligned}
\]
while \eqref{densityscale} and \eqref{latticecount} give
\[
 \sum_{y\in G_0}|\mathsf B_{N_i,r}^\#(y)|\lt1.
\]
Similarly, Young's inequality gives
\[
 \|E_i\|_\infty
 \le\|\mathrm{Err}_{N_i}\|_1\|f_i\|_\infty
 \lt N_i^{-c_0}\le1.
\]

We now expand the product
$\prod_{i=1}^h(F_i+E_i)$. Note that
every term in the expansion other than
$\prod_{i=1}^h F_i$ has the form
\[
 \prod_{i=1}^h H_i,
 \qquad H_i\in\{F_i,E_i\},
\]
with $H_j=E_j$ for at least one $j$.
Choosing such an index $j$, we obtain
\[
 \begin{aligned}
 \left\|\prod_{i=1}^h H_i\right\|_2
 \le\|E_j\|_2
       \prod_{\substack{1\le i\le h\\i\ne j}}
       \|H_i\|_\infty\lt_h AN^{-c_0}.
 \end{aligned}
\]
Since there are $2^h-1$ such terms, the triangle
inequality yields
\[
 \left\|
 \prod_{i=1}^h(F_i+E_i)-\prod_{i=1}^hF_i
 \right\|_2
 \lt_h AN^{-c_0}.
\]

Finally, applying Young's inequality once more and using
$\|K\|_1\le C$, we obtain
\[
 \begin{aligned}
 &\left\|
 T_K\left(\prod_{i=1}^h(F_i+E_i)\right)
 -T_K\left(\prod_{i=1}^hF_i\right)
 \right\|_2\\
 &\qquad\le
 \|K\|_1
 \left\|
 \prod_{i=1}^h(F_i+E_i)-\prod_{i=1}^hF_i
 \right\|_2\lt_{h,C} AN^{-c_0}.
 \end{aligned}
\]
Thus the total contribution of all terms containing
at least one error factor is $O_{h,C}(AN^{-c_0})$.
It remains to estimate the contribution of the main terms,
namely,
\[
 \left\|T_K\left(\prod_{i=1}^hF_i\right)\right\|_2.
\]

\medskip
\noindent\emph{Step 2.}
Fix one reduced frequency $a_i/q_i$ from each expansion.
Using the second convolution formula in \eqref{introconvolution},
the corresponding factor, with its Gauss sum left outside, is
\[
 u_i(x)=\sum_{z\in G_0} f_i(z)\,
 \mathsf B_{N_i,r}^\#(v_i xz^{-1})
 e\big(a_i\cdot(v_i xz^{-1})/q_i\big),
\]
where $f_i$ now includes the bounded operators absorbed above.
Put $Q=\lcm(q_1,\ldots,q_h)$, the least common multiple.
For $y,y'$ in the support of $K$ with $y\equiv y'\pmod Q$,
\eqref{congruenceproduct} with modulus $q_i$ gives
\[
 v_i y^{-1}xz^{-1}\equiv v_i(y')^{-1}xz^{-1}\pmod {q_i}.
\]
Thus the exponential factors in $u_i(y^{-1}x)$ and
$u_i((y')^{-1}x)$ are identical, even though $G_0$ may be
noncommutative.

We next compare the smooth factors corresponding to
$y$ and $y'$. Recall that
\[
 |y|_{G_0},\,|y'|_{G_0}\le Ct,
 \qquad 1\le t\le N\le N_i.
\]
To account for the additional left translation by $v_i$,
define
\[
 F(w):=\mathsf B_{1,r}^\#
 \big((N_i^{-1}\circ v_i)w\big),
 \qquad w\in\G.
\]
Recall that $|v_i|_{G_0}\le2N_i$. Hence
\[
 |N_i^{-1}\circ v_i|_{G_0}
 =N_i^{-1}|v_i|_{G_0}\le2.
\]
Since $\mathsf B_{1,r}^\#\in C_c^1(\G)$ and
group multiplication is polynomial, the support of $F$
is contained in a fixed compact set and
$\|F\|_{C^1}\lt1$, uniformly in $v_i$ and $N_i$.
Recall from Lemma~\ref{geo} that the normalized dilation
of $F$ at scale $N_i$ is given by
\[
 F_{N_i}(w):=N_i^{-\D}F(N_i^{-1}\circ w).
\]
Since dilations are group automorphisms, it follows from
\eqref{densityscale} that
\[
 \begin{aligned}
 F_{N_i}(w)
 &=N_i^{-\D}
 \mathsf B_{1,r}^\#
 \big((N_i^{-1}\circ v_i)(N_i^{-1}\circ w)\big)\\
 &=N_i^{-\D}
 \mathsf B_{1,r}^\#
 \big(N_i^{-1}\circ(v_iw)\big)\\
 &=\mathsf B_{N_i,r}^\#(v_iw).
 \end{aligned}
\]

We now apply \eqref{transenv} in Lemma~\ref{geo}
with $M=t$ and $N=N_i$. Since both $y$ and $y'$
have quasi-norm at most $Ct$, we obtain
\[
 \begin{aligned}
 |F_{N_i}(y^{-1}w)-F_{N_i}((y')^{-1}w)|\le
 |F_{N_i}(y^{-1}w)-F_{N_i}(w)|+
 |F_{N_i}(w)-F_{N_i}((y')^{-1}w)|\\
 \lt_C
 \frac{t}{N_i}N_i^{-\D}
 \one_{\{|w|_{G_0}\le C'N_i\}}.
 \end{aligned}
\]
Summing over $w\in G_0$ and using \eqref{latticecount}
with $Q=1$, we conclude that
\[
 \begin{aligned}
 &\sum_{w\in G_0}
 \left|
 \mathsf B_{N_i,r}^\#(v_i y^{-1}w)
 -\mathsf B_{N_i,r}^\#(v_i(y')^{-1}w)
 \right|\\
 &=\sum_{w\in G_0}
 |F_{N_i}(y^{-1}w)-F_{N_i}((y')^{-1}w)|\\
 &\lt_C
 \frac{t}{N_i}N_i^{-\D}
 \#\{w\in G_0:|w|_{G_0}\le C'N_i\}\\
 &\lt_C
 \frac{t}{N_i}N_i^{-\D}N_i^\D
 =\frac{t}{N_i}.
 \end{aligned}
\]

We now combine the preceding estimate for the smooth
factors with the equality of the exponential factors
established above. Recall that $q_i\mid Q$ and
$y\equiv y'\pmod Q$. Thus, for every $x,z\in G_0$,
\[
 e\big(a_i\cdot(v_i y^{-1}xz^{-1})/q_i\big)
 =
 e\big(a_i\cdot(v_i(y')^{-1}xz^{-1})/q_i\big).
\]
Consequently, by the definition of $u_i$ and the fact
that $|e(s)|=1$, we have
\[
 \begin{aligned}
 |u_i(y^{-1}x)-u_i((y')^{-1}x)|
 \le\sum_{z\in G_0}|f_i(z)|
 \Big|
 \mathsf B_{N_i,r}^\#(v_i y^{-1}xz^{-1})
 -\mathsf B_{N_i,r}^\#(v_i(y')^{-1}xz^{-1})
 \Big|\\
 =
 \sum_{z\in G_0}|f_i(z)|
 \left|
 F_{N_i}(y^{-1}xz^{-1})
 -F_{N_i}((y')^{-1}xz^{-1})
 \right|.
 \end{aligned}
\]
By the second convolution formula in
\eqref{introconvolution}, the last expression is the
convolution of $|f_i|$ with the nonnegative kernel
\[
 w\longmapsto
 \left|
 F_{N_i}(y^{-1}w)-F_{N_i}((y')^{-1}w)
 \right|.
\]
Applying Young's inequality \eqref{basicYoung}
and the preceding $\ell^1$ estimate, we obtain
\[
 \begin{aligned}
 \|u_i(y^{-1}\cdot)-u_i((y')^{-1}\cdot)\|_2\le
 \|f_i\|_2
 \sum_{w\in G_0}
 \left|
 F_{N_i}(y^{-1}w)-F_{N_i}((y')^{-1}w)
 \right|
 \lt_C A\frac{t}{N_i}
 \le A\frac{t}{N}.
 \end{aligned}
\]
We now pass from the preceding estimate for each individual factor
to the corresponding estimate for the product.

For $h=1$, the desired estimate has already been obtained.
Suppose that $h\ge2$. Recall that $\|f_j\|_\infty\lt1$.
Since $z\mapsto v_jxz^{-1}$ is a bijection of $G_0$, it follows
from the definition of $u_j$, \eqref{densityscale} and
\eqref{latticecount} that
\[
 \begin{aligned}
 |u_j(x)|
 \le\|f_j\|_\infty\sum_{z\in G_0}
       |\mathsf B_{N_j,r}^\#(v_jxz^{-1})|
 =\|f_j\|_\infty\sum_{w\in G_0}
       |\mathsf B_{N_j,r}^\#(w)|\lt1.
 \end{aligned}
\]
In particular, $\|u_j\|_\infty\lt1$ uniformly in $j$.

To estimate the difference of the two products, we use
a telescoping identity. For instance, when $h=2$, adding
and subtracting $u_1(z')u_2(z)$ gives
\[
 u_1(z)u_2(z)-u_1(z')u_2(z')
 =(u_1(z)-u_1(z'))u_2(z)+u_1(z')(u_2(z)-u_2(z')).
\]
More generally, successively replacing $u_i(z)$ by $u_i(z')$
for $i=1,\ldots,h$, we obtain
\[
 \prod_{i=1}^h u_i(z)-\prod_{i=1}^h u_i(z')
 =\sum_{i=1}^h
 \left(\prod_{j<i}u_j(z')\right)
 (u_i(z)-u_i(z'))
 \left(\prod_{j>i}u_j(z)\right),
\]
where an empty product is understood to be $1$.

Taking $z=y^{-1}x$ and $z'=(y')^{-1}x$, we therefore have
\[
 \begin{aligned}
 \left|\prod_{i=1}^h u_i(y^{-1}x)
       -\prod_{i=1}^h u_i((y')^{-1}x)\right|
\le\sum_{i=1}^h
 |u_i(y^{-1}x)-u_i((y')^{-1}x)|
 \prod_{j\ne i}\|u_j\|_\infty\\
 \lt_h\sum_{i=1}^h
 |u_i(y^{-1}x)-u_i((y')^{-1}x)|.
 \end{aligned}
\]
Taking the $\ell^2(G_0)$ norm and applying the triangle
inequality together with the preceding estimate for each
individual difference, we conclude that
\[
 \begin{aligned}
 \left\|\prod_{i=1}^h u_i(y^{-1}\cdot)
       -\prod_{i=1}^h u_i((y')^{-1}\cdot)\right\|_2
 &\lt_h\sum_{i=1}^h
 \|u_i(y^{-1}\cdot)-u_i((y')^{-1}\cdot)\|_2\\
 &\lt_{h,C} A\sum_{i=1}^h\frac{t}{N_i}
 \lt_{h,C} A\frac{t}{N},
 \end{aligned}
\]
where the last inequality follows from $N_i\ge N$ for
every $1\le i\le h$.

We are now in a position to exploit the cancellation
assumption \eqref{nsres}. Recall that, for a fixed choice
of frequencies $a_1/q_1,\ldots,a_h/q_h$, we have set
\[
 Q=\lcm(q_1,\ldots,q_h).
\]
For simplicity, write
\[
 U(x):=\prod_{i=1}^h u_i(x).
\]
The preceding estimate shows that
\[
 \|U(y^{-1}\cdot)-U((y')^{-1}\cdot)\|_2
 \lt_{h,C} A\frac{t}{N}
\]
whenever $y,y'\in\supp K$ and $y\equiv y'\pmod Q$.
Thus, within each residue class modulo $Q$, we may
replace all the translates $U(y^{-1}\cdot)$ by a single
representative translate at the cost of a small error.

More precisely, for each $b\in J_Q$ such that
\[
 \{y\in\supp K:y\equiv b\pmod Q\}\ne\varnothing,
\]
choose $y_b\in\supp K$ satisfying $y_b\equiv b\pmod Q$.
In what follows, the sums over $b$ are restricted to
these residue classes.

Grouping the summands in $T_KU$ according to their
residue classes modulo $Q$, we have
\[
 T_KU(x)=\sum_b\sum_{y\equiv b\ (Q)}K(y)U(y^{-1}x).
\]
For each $y\equiv b\pmod Q$, write
\[
 U(y^{-1}x)=U(y_b^{-1}x)
       +\big(U(y^{-1}x)-U(y_b^{-1}x)\big).
\]
Substituting this identity into the preceding sum gives
\[
 \begin{aligned}
 T_KU(x)
 &=\sum_b\left(\sum_{y\equiv b\ (Q)}K(y)\right)U(y_b^{-1}x)\\
 &\quad+\sum_b\sum_{y\equiv b\ (Q)}
 K(y)\big(U(y^{-1}x)-U(y_b^{-1}x)\big).
 \end{aligned}
\]
The key observation is that $U(y_b^{-1}x)$ is independent
of $y$ within each residue class. Thus the first term
involves precisely the sums of $K$ over residue classes
appearing in \eqref{nsres}, while the second term is
controlled by the preceding translation estimate.

We estimate the two terms separately. First, by Young's
inequality and \eqref{latticecount},
\[
 \|u_i\|_2\le\|\mathsf B_{N_i,r}^\#\|_{\ell^1(G_0)}
                 \|f_i\|_2\lt A.
\]
Combining this with the uniform $\ell^\infty$ bounds on
the remaining factors, we obtain
\[
 \|U\|_2
 \le\|u_1\|_2\prod_{i=2}^h\|u_i\|_\infty\lt_h A.
\]
For $h=1$, the product on the right is understood to be $1$.
Hence, by translation invariance of counting measure
and \eqref{nsres} with $q=Q$,
\[
 \begin{aligned}
 \left\|\sum_b\left(\sum_{y\equiv b\ (Q)}K(y)\right)
                     U(y_b^{-1}\cdot)\right\|_2
 \le\sum_b\left|\sum_{y\equiv b\ (Q)}K(y)\right|
                     \|U(y_b^{-1}\cdot)\|_2\\
 =\|U\|_2\sum_b\left|\sum_{y\equiv b\ (Q)}K(y)\right|
 \lt_{h,C} AQ\delta.
 \end{aligned}
\]

For the second term, since $y\equiv y_b\pmod Q$ and
both $y,y_b$ belong to $\supp K$ whenever $K(y)\ne0$,
the preceding translation estimate gives
\[
 \begin{aligned}
 &\left\|\sum_b\sum_{y\equiv b\ (Q)}
 K(y)\big(U(y^{-1}\cdot)-U(y_b^{-1}\cdot)\big)\right\|_2\\
 &\quad\le\sum_b\sum_{y\equiv b\ (Q)}|K(y)|
 \|U(y^{-1}\cdot)-U(y_b^{-1}\cdot)\|_2\\
 &\quad\lt_{h,C} A\frac{t}{N}
 \sum_b\sum_{y\equiv b\ (Q)}|K(y)|
 =A\frac{t}{N}\|K\|_1
 \lt_C A\frac{t}{N}.
 \end{aligned}
\]
Combining the two estimates, we conclude that
\[
 \left\|T_K\left(\prod_{i=1}^h u_i\right)\right\|_2
 \lt_{h,C} A\left(Q\delta+\frac{t}{N}\right).
\]

It remains to sum over all the frequencies.
Recall that, in the expansion of the product of the
main terms, each choice of frequencies
$a_1/q_1,\ldots,a_h/q_h$ carries the coefficient
\[
 \prod_{i=1}^h\widetilde G_r(a_i/q_i).
\]
Thus, by the triangle inequality, the total contribution
of the main terms is bounded by a constant times
\[
 A\sum_{a_1/q_1,\ldots,a_h/q_h}
 \left(Q\delta+\frac{t}{N}\right)
 \prod_{i=1}^h|\widetilde G_r(a_i/q_i)|,
\]
where $a_i/q_i\in\mathfrak R^m(\le N_i^\eta)$
for every $1\le i\le h$.

The only additional difficulty in summing this expression
is that the common denominator
$Q=\lcm(q_1,\ldots,q_h)$ depends on the entire tuple
of frequencies. This is precisely where the extra factor
$q$ in the weighted Gauss sum estimate
\eqref{weightedgausssum} is needed.

Indeed, since
\[
 1\le Q=\lcm(q_1,\ldots,q_h)\le\prod_{i=1}^h q_i,
\]
we have
\[
 Q\delta+\frac{t}{N}
 \le Q\left(\delta+\frac{t}{N}\right)
 \le\left(\delta+\frac{t}{N}\right)\prod_{i=1}^h q_i.
\]
Consequently, the sums over the individual frequencies
can now be separated. Applying \eqref{weightedgausssum}
to each factor, we obtain
\[
 \begin{aligned}
 \sum_{a_1/q_1,\ldots,a_h/q_h}
 \left(Q\delta+\frac{t}{N}\right)
 \prod_{i=1}^h|\widetilde G_r(a_i/q_i)|
 &\le\left(\delta+\frac{t}{N}\right)
 \sum_{a_1/q_1,\ldots,a_h/q_h}
 \prod_{i=1}^h q_i|\widetilde G_r(a_i/q_i)|\\
 &=\left(\delta+\frac{t}{N}\right)
 \prod_{i=1}^h\left(
 \sum_{a_i/q_i\in\mathfrak R^m(\le N_i^\eta)}
 q_i|\widetilde G_r(a_i/q_i)|\right)\\
 &\lt_h\delta+\frac{t}{N}.
 \end{aligned}
\]
Hence the total contribution of the main terms is
$O_{h,C}(A(\delta+t/N))$.

Finally, recall from Step~1 that the total contribution
of all terms containing at least one error factor is
$O_{h,C}(AN^{-c_0})$. Since the preceding estimates are
uniform in the translations $v_i$ and the sums of the
averaging weights are uniformly bounded, combining these
estimates gives
\[
 \left\|T_K\left(\prod_{i=1}^h
 (T_iT_i^*)^{r+1}f_i\right)\right\|_2
 \lt_{h,C} A\left(\delta+\frac{t}{N}+N^{-c_0}\right).
\]
This proves the desired estimate with exponent one
for the replaced operators.

\medskip
\noindent\emph{Step 3.}
Put $\epsilon:=\delta+t/N+N^{-c_0}$. Steps~1 and~2 give the
bound $O_{h,C}(A\epsilon)$ when all factors are replaced.
We recover the original operators one at a time.

Fix $1\le j\le h$ and suppose that the first $j-1$
operators have already been recovered. Set
\[
 w:=
 \left(\prod_{i=1}^{j-1}T_if_i\right)
 \left(\prod_{i=j+1}^h(T_iT_i^*)^{r+1}f_i\right),
\]
where an empty product is understood to be $1$.
In particular, $w=1$ when $h=1$.
Suppose that, for some $\alpha>0$, we have
\begin{equation}\label{nsrecoveryhyp}
 \|T_K(w(T_jT_j^*)^{r+1}g)\|_2
 \lt_{h,C} A\epsilon^\alpha
\end{equation}
for every $g$ satisfying $\|g\|_2\le A$ and
$\|g\|_\infty\le1$, with the latter condition omitted
when $h=1$. This holds for $j=1$ with $\alpha=1$.
We claim that
\begin{equation}\label{nsrecoverygoal}
 \|T_K(wT_jf_j)\|_2
 \lt_{h,C} A\epsilon^{\alpha/(2r+3)}.
\end{equation}

Set $u=T_K(wT_j f_j)$ and $v=\overline w\,T_K^*u$.
For $g\in\ell^2(G_0)$, adjointness gives
\begin{equation}\label{nsadjointidentity}
 \langle T_K(wg),u\rangle
 =\langle wg,T_K^*u\rangle=\langle g,v\rangle .
\end{equation}
In particular, taking $g=T_jf_j$ and applying the
Cauchy--Schwarz inequality, we get
\begin{equation}\label{nsfirstinner}
 \begin{aligned}
 \|u\|_2^4
 =|\langle T_jf_j,v\rangle|^2
 =|\langle f_j,T_j^*v\rangle|^2
 \le\|f_j\|_2^2\|T_j^*v\|_2^2
 \le A^2\langle T_jT_j^*v,v\rangle.
 \end{aligned}
\end{equation}

We next apply \eqref{nsrecoveryhyp} to $v$.
Recall that the convolution kernels of $T_i$ and $T_i^*$
have uniformly bounded $\ell^1$ norms. Hence Young's
inequality \eqref{basicYoung} gives $\|w\|_\infty\lt_h1$
and
\[
 \begin{aligned}
 \|u\|_2
 &\le\|K\|_1\|w\|_\infty\|T_jf_j\|_2
 \lt_{h,C} A,\\
 \|v\|_2
 &\le\|w\|_\infty\|K\|_1\|u\|_2
 \lt_{h,C}\|u\|_2.
 \end{aligned}
\]
Similarly, when $h>1$, we have
\[
 \|v\|_\infty
 \lt_{h,C}\|u\|_\infty
 \lt_{h,C}1.
\]
By the preceding estimates, we may choose a sufficiently
large constant $C_1\ge1$, depending only on $h$, $C$ and
the fixed parameters, such that, setting $g:=C_1^{-1}v$,
we have
\[
 \|g\|_2=C_1^{-1}\|v\|_2\le A,\qquad
 \|g\|_\infty=C_1^{-1}\|v\|_\infty\le1\quad(h>1).
\]
We may therefore apply \eqref{nsrecoveryhyp} to $g$ to obtain
\[
 \|T_K(w(T_jT_j^*)^{r+1}g)\|_2\lt_{h,C} A\epsilon^\alpha.
\]
Since $v=C_1g$ and the map
$g\mapsto T_K(w(T_jT_j^*)^{r+1}g)$ is linear for fixed $w$,
it follows that
\[
 \begin{aligned}
 \|T_K(w(T_jT_j^*)^{r+1}v)\|_2
 &=C_1\|T_K(w(T_jT_j^*)^{r+1}g)\|_2\\
 &\lt_{h,C} C_1 A\epsilon^\alpha
 \lt_{h,C} A\epsilon^\alpha.
 \end{aligned}
\]
Taking $g=(T_jT_j^*)^{r+1}v$ in
\eqref{nsadjointidentity}, we therefore obtain
\begin{equation}\label{nshigherinner}
 \begin{aligned}
 \langle(T_jT_j^*)^{r+1}v,v\rangle
 &=\langle T_K(w(T_jT_j^*)^{r+1}v),u\rangle\\
 &\le\|T_K(w(T_jT_j^*)^{r+1}v)\|_2\|u\|_2\\
 &\lt_{h,C}A\epsilon^\alpha\|u\|_2.
 \end{aligned}
\end{equation}

We now relate \eqref{nsfirstinner} and
\eqref{nshigherinner} by proving that
\begin{equation}\label{nscauchy}
 \langle T_jT_j^*v,v\rangle^{r+1}
 \le\|v\|_2^{2r}
 \langle(T_jT_j^*)^{r+1}v,v\rangle.
\end{equation}
Indeed, starting with $g_0=v$, apply $T_j^*$ and $T_j$
alternately by setting
\[
 g_{2l+1}:=T_j^*g_{2l},
 \qquad
 g_{2l+2}:=T_jg_{2l+1},
 \qquad l\ge0.
\]
Then
\[
 g_{2l}=(T_jT_j^*)^lv,\qquad
 g_{2l+1}=T_j^*(T_jT_j^*)^lv,
\]
and consequently, by adjointness,
\[
 \|g_k\|_2^2
 =\langle(T_jT_j^*)^kv,v\rangle,
 \qquad k\ge0.
\]
Moreover, since each successive pair of operators
consists of an operator and its adjoint, we have
\[
 \|g_k\|_2^2
 =\langle g_{k-1},g_{k+1}\rangle
 \le\|g_{k-1}\|_2\|g_{k+1}\|_2,
 \qquad 1\le k\le r,
\]
where the last inequality follows from Cauchy--Schwarz.

If $g_1=0$, then \eqref{nscauchy} is immediate. Otherwise $g_0\ne0$
and the last inequality successively gives $\|g_k\|_2>0$
for $k\le r+1$. Dividing by $\|g_{k-1}\|_2\|g_k\|_2$ shows
that the ratios $\|g_k\|_2/\|g_{k-1}\|_2$ are nondecreasing. Hence
\[
 \left(\frac{\|g_1\|_2}{\|g_0\|_2}\right)^{r+1}
 \le \prod_{k=1}^{r+1}\frac{\|g_k\|_2}{\|g_{k-1}\|_2}
 =\frac{\|g_{r+1}\|_2}{\|g_0\|_2}.
\]
Squaring and using $\|g_k\|_2^2=\langle(T_jT_j^*)^kv,v\rangle$
gives \eqref{nscauchy}.

Finally, combining \eqref{nsfirstinner},
\eqref{nscauchy} and \eqref{nshigherinner}, and
recalling that $\|v\|_2\lt_{h,C}\|u\|_2$, we obtain
\[
 \begin{aligned}
 \|u\|_2^{4r+4}
 &\le A^{2r+2}
       \langle T_jT_j^*v,v\rangle^{r+1}\\
 &\le A^{2r+2}\|v\|_2^{2r}
       \langle(T_jT_j^*)^{r+1}v,v\rangle\\
 &\lt_{h,C}
 A^{2r+2}\|u\|_2^{2r}
       \big(A\epsilon^\alpha\|u\|_2\big)\\
 &=A^{2r+3}\epsilon^\alpha\|u\|_2^{2r+1}.
 \end{aligned}
\]
If $u\ne0$, divide by $\|u\|_2^{2r+1}$ and take the
$(2r+3)$rd root to obtain \eqref{nsrecoverygoal}. For $u=0$
the claim is immediate.

By the definition of $w$, the estimate
\eqref{nsrecoverygoal} reads
\[
 \left\|T_K\left(
 \prod_{i=1}^{j}T_if_i
 \prod_{i=j+1}^{h}(T_iT_i^*)^{r+1}f_i
 \right)\right\|_2
 \lt_{h,C} A\epsilon^{\alpha/(2r+3)}.
\]
Thus we have recovered the first $j$ operators, at the cost
of replacing the exponent $\alpha$ by $\alpha/(2r+3)$.

Since this estimate holds uniformly for every admissible
choice of $f_1,\ldots,f_h$, whenever $j<h$ we may take
$f_{j+1}=g$ for any admissible function $g$ and obtain
\[
 \left\|T_K\left(
 \prod_{i=1}^{j}T_if_i
 \cdot(T_{j+1}T_{j+1}^*)^{r+1}g
 \prod_{i=j+2}^{h}(T_iT_i^*)^{r+1}f_i
 \right)\right\|_2
 \lt_{h,C} A\epsilon^{\alpha/(2r+3)}.
\]
This is precisely the hypothesis \eqref{nsrecoveryhyp}
with $j$ replaced by $j+1$ and $\alpha$ replaced by
$\alpha/(2r+3)$.

Recall that Steps~1 and~2 establish \eqref{nsrecoveryhyp}
for $j=1$ with $\alpha=1$. Applying the preceding argument
successively for $j=1,\ldots,h$, we recover all $h$ operators
and obtain
\[
 \left\|T_K\left(\prod_{i=1}^{h}T_if_i\right)\right\|_2
 \lt_{h,C} A\epsilon^{(2r+3)^{-h}}
 =A\left(\delta+\frac{t}{N}+N^{-c_0}\right)^{(2r+3)^{-h}}.
\]
This proves \eqref{nsprodineq} and completes the proof.
\end{proof}

\subsection{A positive approximation using the same continuous kernel}
 In this section, we smooth $M_k f$ by translations
that are trivial modulo every $q\le S$ and use
Lemma~\ref{nsproduct} to bound the error. 
Smoothing on sublattices associated with common denominators
appears in \cite[Section~3.1]{LMNW}. For a related construction
in the central variables of a step-two group, see
\cite[(4.55)--(4.58)]{IMSW}. Fix $\tau>1$ and
recall $M_k=M_{\tau^k}^\chi$ from \eqref{lacunarynotation}.
For each dyadic integer $S=1,2,4,\ldots$, put
\begin{equation}\label{commonmodulus}
 Q_S:=\lcm(1,\ldots,S).
\end{equation}
If $q\le S$, then $q\mid Q_S$, so every
$y\in H_{Q_S}=Q_S\Z^m$ satisfies $\pi_q(y)=0$. We will average
only over such $y$.

We first construct the weights for this average. Recall from Section~\ref{sec:power} that $\mathsf B_{1,r}^\#$
is nonnegative, belongs to $C_c^1(\G)$, and has integral one.
By \eqref{densityscale}, its normalized dilation at scale $L$
is given by
\[
 \mathsf B_{L,r}^\#(x)
 =L^{-\D}\mathsf B_{1,r}^\#(L^{-1}\circ x).
\]

\begin{lemma}[The mass of the smoothing kernel on residue classes]
\label{lem:smoothing-mass}
Let $Q\in\Z_+$ and let $L/Q$ be sufficiently large. Then
\begin{equation}\label{nssmooth}
 p_L^Q(x):=
 \frac{\one_{H_Q}(x)\mathsf B_{L,r}^\#(x)}
      {\displaystyle\sum_{y\in H_Q}\mathsf B_{L,r}^\#(y)},
 \qquad x\in G_0,
\end{equation}
is a probability kernel supported on
$\{x\in H_Q:|x|_{G_0}\le CL\}$ for a fixed constant $C$. 
Let $q\in\Z_+$ and put $P=\lcm(q,Q)$. If $P\le L$, then
for every $b\in\pi_q(H_Q)$,
\begin{equation}\label{nsclassmass}
 \sum_{\substack{x\in H_Q\\x\equiv b\ (q)}}p_L^Q(x)
 =\frac{1+O(P/L)}{|\pi_q(H_Q)|}.
\end{equation}
The implicit constant is independent of $b,q,Q$ and $L$.
\end{lemma}

\begin{proof}
Applying \eqref{quadrature} to the zero class modulo $Q$ gives
\[
 Q^m\sum_{y\in H_Q}\mathsf B_{L,r}^\#(y)
 =\int_{\G}\mathsf B_{1,r}^\#(x)\,dx+O(Q/L)
 =1+O(Q/L).
\]
For $L/Q$ sufficiently large the error is at most $1/2$.
Thus the denominator in \eqref{nssmooth} is positive, and the
normalization gives $\sum_{x\in G_0}p_L^Q(x)=1$.
Nonnegativity and the support bound follow from the corresponding
properties of $\mathsf B_{1,r}^\#$.

To compute the numerator in \eqref{nsclassmass}, choose
$x_b\in H_Q$ with $\pi_q(x_b)=b$. In each coordinate, $x-x_b$
must be divisible by both $Q$ and $q$, or equivalently by $P$.
Hence, using ordinary coordinate addition,
\[
 \{x\in H_Q:x\equiv b\pmod q\}=x_b+P\Z^m.
\]
Each coordinate of $H_Q$ has $P/Q$ distinct residues modulo $q$,
represented by $0,Q,\ldots,P-Q$. Thus $|\pi_q(H_Q)|=(P/Q)^m$.
Applying \eqref{quadrature} to the class of $x_b$ modulo $P$
and dividing by the preceding normalization, we obtain
\[
 \sum_{\substack{x\in H_Q\\x\equiv b\ (q)}}p_L^Q(x)
 =\frac{P^{-m}(1+O(P/L))}{Q^{-m}(1+O(Q/L))}
 =\left(\frac QP\right)^m(1+O(P/L)).
\]
Here $Q\le P$ and the denominator factor $1+O(Q/L)$ is at least
$1/2$. This proves \eqref{nsclassmass}.
\end{proof}

We now take $N=\tau^k$ and use the kernel $p_{N/S}^{Q_S}$.
 Choose a positive integer $C_\tau$ so that
 \begin{align}\label{y6}
      k_S:=C_\tau S^2,\qquad \tau^{k_S}\ge(2S Q_{2S})^4
 \quad\text{for every dyadic }S.
 \end{align}
Such a choice is possible since $Q_{2S}\le(2S)^{2S}$ and hence
$\log(2S Q_{2S})\lt S\log(2S)\lt S^2$. Increasing $C_\tau$ once
if necessary, we may assume that Lemma~\ref{lem:smoothing-mass}
applies with $L=N/S$ and either $Q=Q_S$ or $Q=Q_{2S}$ whenever
$k\ge k_S$. For the same range we also require
$C_\chi Q_{2S}\tau^{-k_S}\le 1/2$, where $C_\chi$ is the
constant in \eqref{simplemesh}. The same growth bound on
$Q_{2S}$ allows both requirements with one choice of $C_\tau$.

\begin{proposition}[Approximation of the curve averages]
\label{prop:positive-approximation}
For $k\in\N$, $N=\tau^k$ and $S=1,2,4,\ldots$, define
\begin{equation}\label{nsfamily}
 \mathcal A_{k,S}f(x):=
 \begin{cases}
 M_kf(x),& k<k_S,\\[3pt]
 \displaystyle\sum_{y\in H_{Q_S}}p_{N/S}^{Q_S}(y)M_kf(y^{-1}x),
     & k\ge k_S .
 \end{cases}
\end{equation}
The convolution kernel of $\mathcal A_{k,S}$ is nonnegative,
has the same total mass as $G_N^\chi$ and is supported in
$|x|_{G_0}\le CN$. Uniformly in $k$ and $S$, we have
\begin{equation}\label{nssmall}
 \|M_k-\mathcal A_{k,S}\|_{\ell^2(G_0)\to\ell^2(G_0)}
 \lt S^{-c},\qquad c=\frac{\min\{1,c_0\}}{2r+3}.
\end{equation}
\end{proposition}

\begin{proof}
For $k<k_S$ the assertions directly follow from $\mathcal A_{k,S}=M_k$.
Suppose $k\ge k_S$. Substituting \eqref{smoothmean} into
\eqref{nsfamily} gives
\[
 \mathcal A_{k,S}f(x)
 =\frac1N\sum_{n\in\Z}\chi(n/N)
   \sum_{y\in H_{Q_S}}p_{N/S}^{Q_S}(y)
      f\big((yA_0(n))^{-1}x\big).
\]
Since $p_{N/S}^{Q_S}$ is a probability kernel,
the above weights are nonnegative and have total mass
$\|G_N^\chi\|_1\lt1$.
Moreover, by Lemma~\ref{lem:smoothing-mass},
\eqref{curvedilation} and the quasi-triangle inequality,
on their support we have
\[
 |yA_0(n)|_{G_0}
 \lt |y|_{G_0}+|A_0(n)|_{G_0}
 \lt N/S+|n|\lt N.
\]

Let $\delta_0$ be the unit mass at the identity and put
$K=\delta_0-p_{N/S}^{Q_S}$. By \eqref{nsfamily},
\[
 (M_k-\mathcal A_{k,S})f(x)
 =\sum_{y\in G_0}K(y)M_kf(y^{-1}x)=T_K(M_kf)(x).
\]
We verify the hypotheses of Lemma~\ref{nsproduct} for $K$.
First, $\|K\|_1\le2$ and $|y|_{G_0}\lt N/S$ on its support.
For $q\le S$ we have $q\mid Q_S$. Both probabilities are
supported on $H_{Q_S}\subseteq H_q$, so for every $b\in J_q$,
\[
 \sum_{y\equiv b\ (q)}K(y)
 =\one_{\{b=0\}}-\one_{\{b=0\}}=0 .
\]
For $q>S$, the triangle inequality gives
\[
 \sum_{b\in J_q}\left|\sum_{y\equiv b\ (q)}K(y)\right|
 \le\sum_y|K(y)|\le2\le 2q/S .
\]
Thus \eqref{nsres} holds with $\delta=1/S$. Since $N\ge S$,
we have $1\le N/S\le N$. Taking $h=1$, $t=N/S$ and $T_1=M_k$
in \eqref{nsprodineq} yields
\[
 \begin{aligned}
 \|T_KM_k\|_{2\to2}
 &\lt\left(\frac1S+\frac{N/S}{N}+N^{-c_0}\right)^{1/(2r+3)}\\
 &\le\left(2S^{-1}+S^{-c_0}\right)^{1/(2r+3)}
 \lt S^{-\min\{1,c_0\}/(2r+3)}.
 \end{aligned}
\]
This proves \eqref{nssmall}.
\end{proof}

We need cancellation for differences between scales even
when $q>S$. The following estimates compare the masses
directly, in the order of multiplication in \eqref{nsfamily}.

\begin{proposition}[Differences on residue classes]
\label{prop:periodic-averages}
Let $q\ge1$ be an integer and let $a,b\in\N$ with $a\le b$.
Then the following estimates hold.

\medskip
\noindent
$\rm (i)$ For the kernel
\[
 K:=G_{\tau^b}^\chi-G_{\tau^a}^\chi,
 \qquad T_K=M_b-M_a,
\]
we have
\begin{equation}\label{nsmassM}
 \sum_{z\in J_q}\left|\sum_{x\equiv z\ (q)}K(x)\right|
 \lt q\tau^{-a}.
\end{equation}

\medskip
\noindent
$\rm (ii)$ Suppose that $k_S\le a$. For the kernel
\[
 K:=G_{\tau^b}^\chi*p_{\tau^b/S}^{Q_S}
   -G_{\tau^a}^\chi*p_{\tau^a/S}^{Q_S},
 \qquad T_K=\mathcal A_{b,S}-\mathcal A_{a,S},
\]
we have
\begin{equation}\label{nsperiodic}
 \sum_{z\in J_q}\left|\sum_{x\equiv z\ (q)}K(x)\right|
 \lt qS Q_S\tau^{-a}.
\end{equation}
\end{proposition}

\begin{proof}
Recall that $M_i f=f*G_N^\chi$, where $N=\tau^i$.
Moreover, for $i\ge k_S$, by \eqref{nsfamily} and
the associativity of convolution, we have
\[
 \mathcal A_{i,S}f
 =(M_i f)*p_{N/S}^{Q_S}
 =(f*G_N^\chi)*p_{N/S}^{Q_S}
 =f*(G_N^\chi*p_{N/S}^{Q_S}).
\]
This verifies both operator identities in the statement.
Since $\|G_N^\chi\|_1\lt1$ and $\|p_{N/S}^{Q_S}\|_1=1$,
Young's inequality gives $\|K\|_1\lt1$ in both cases.

\medskip
\noindent\emph{Step 1.}
We first prove \eqref{nsmassM}. Suppose that $q\le\tau^a$
and let $N=\tau^i$ for $i=a,b$. Recall that
\[
 n\equiv u\pmod q
 \quad\Longrightarrow\quad
 A_0(n)\equiv A_0(u)\pmod q.
\]
Thus the contribution from $n\equiv u\pmod q$ to the
mass of $G_N^\chi$ at $\pi_q(A_0(u))$ is, by
\eqref{simplemesh} and $\int_\R\chi=1$,
\[
 \sum_{n\equiv u\ (q)}\frac1N\chi(n/N)
 =\frac1q+O(N^{-1}),\qquad 0\le u<q.
\]
Since the main term $1/q$ is independent of $N$, it
cancels upon subtraction. Hence, by the triangle inequality,
\[
 \begin{aligned}
 \sum_{z\in J_q}\left|\sum_{x\equiv z\ (q)}K(x)\right|
 &\le\sum_{u=0}^{q-1}
 \left|\sum_{n\equiv u\ (q)}
 \left(\frac1{\tau^b}\chi(n/\tau^b)
       -\frac1{\tau^a}\chi(n/\tau^a)\right)\right|\\
 &\lt\sum_{u=0}^{q-1}(\tau^{-b}+\tau^{-a})
 \lt q\tau^{-a}.
 \end{aligned}
\]
If $q>\tau^a$, the same result directly follows from
$\|K\|_1\lt1<q\tau^{-a}$.

\medskip
\noindent\emph{Step 2.}
We now prove \eqref{nsperiodic}. Recall that $k_S\le a\le b$
and that
\[
 K=G_{\tau^b}^\chi*p_{\tau^b/S}^{Q_S}
   -G_{\tau^a}^\chi*p_{\tau^a/S}^{Q_S}.
\]
Let $N=\tau^i$ for $i=a,b$. Recall from
\eqref{introconvolution}, \eqref{introaveragingkernel} and \eqref{nssmooth}
that
\[
 \begin{aligned}
 (G_N^\chi*p_{N/S}^{Q_S})(x)
 &=\sum_{g\in G_0}G_N^\chi(g)p_{N/S}^{Q_S}(xg^{-1})\\
 &=\frac1N\sum_{n\in\Z}\chi(n/N)
                  p_{N/S}^{Q_S}(xA_0(n)^{-1})\\
 &=\sum_{y\in H_{Q_S}}\sum_{n\in\Z}
    p_{N/S}^{Q_S}(y)\frac1N\chi(n/N)
    \one_{\{yA_0(n)\}}(x).
 \end{aligned}
\]

Put
\[
 P:=\lcm(q,Q_S),\qquad J:=\pi_q(H_{Q_S})\subseteq J_q.
\]
If $P>\tau^a/S$, then $qS Q_S\tau^{-a}\ge PS\tau^{-a}>1$.
Hence the desired estimate follows from
\[
 \sum_{z\in J_q}\left|\sum_{x\equiv z\ (q)}K(x)\right|
 \le\sum_{x\in G_0}|K(x)|\lt1<qS Q_S\tau^{-a}.
\]
We may therefore assume that $P\le\tau^a/S$, so that
$q\le P\le N/S$ for both $N=\tau^a$ and $N=\tau^b$.

Fix $v\in J$ and $0\le u<q$. Since $\pi_q$ is a group
homomorphism and $A_0$ has integer polynomial coordinates,
\[
 \pi_q(y)=v,\quad n\equiv u\pmod q
 \quad\Longrightarrow\quad
 \pi_q(yA_0(n))=v\cdot\pi_q(A_0(u)).
\]
Thus all pairs $(y,n)$ satisfying these two residue
conditions contribute to the same residue class
$v\cdot\pi_q(A_0(u))\in J_q$.

Denote their total contribution at scale $N=\tau^i$ by
\[
 \begin{aligned}
 \omega_i(v,u)
 &:=\sum_{\pi_q(y)=v}\sum_{n\equiv u\ (q)}
       p_{N/S}^{Q_S}(y)\frac1N\chi(n/N)\\
 &=\left(\sum_{\pi_q(y)=v}p_{N/S}^{Q_S}(y)\right)
   \left(\sum_{n\equiv u\ (q)}\frac1N\chi(n/N)\right).
 \end{aligned}
\]
We estimate the two factors separately. By
\eqref{nsclassmass} with $L=N/S$ and $Q=Q_S$, we have
\[
 \sum_{\pi_q(y)=v}p_{N/S}^{Q_S}(y)
 =\frac{1+O(P/(N/S))}{|\pi_q(H_{Q_S})|}
 =\frac{1+O(PS/N)}{|J|}.
\]
On the other hand, by \eqref{simplemesh} and $\int_\R\chi=1$,
\[
 \sum_{n\equiv u\ (q)}\frac1N\chi(n/N)
 =\frac1q+O(N^{-1})=\frac{1+O(q/N)}q.
\]
Multiplying these estimates and using $q/N\le PS/N\le1$,
we obtain
\[
 \omega_i(v,u)
 =\frac{1+O(PS/N)}{|J|}\frac{1+O(q/N)}q
 =\frac1{q|J|}+O\left(\frac{PS}{Nq|J|}\right).
\]

The key observation is that the main term $1/(q|J|)$
is independent of $i$. Consequently,
\[
 \begin{aligned}
 \omega_b(v,u)-\omega_a(v,u)
 &=\left[\frac1{q|J|}+O\left(\frac{PS}{\tau^b q|J|}\right)\right]
  -\left[\frac1{q|J|}+O\left(\frac{PS}{\tau^a q|J|}\right)\right]\\
 &=O\left(\frac{PS\tau^{-a}}{q|J|}\right),
 \end{aligned}
\]
where we used $a\le b$.

It remains to sum these errors over the residue classes.
Recall that the pair $(v,u)$ contributes to the residue
class $z=v\cdot\pi_q(A_0(u))$. Hence, by the definition
of $K$, for every $z\in J_q$ we have
\[
 \sum_{x\equiv z\ (q)}K(x)
 =\sum_{\substack{v\in J,\ 0\le u<q\\
              v\cdot\pi_q(A_0(u))=z}}
       \big(\omega_b(v,u)-\omega_a(v,u)\big).
\]
Although different pairs $(v,u)$ may contribute to the
same residue class, each pair contributes to exactly one
such class. Thus the triangle inequality gives
\[
 \begin{aligned}
 \sum_{z\in J_q}\left|\sum_{x\equiv z\ (q)}K(x)\right|
 &\le\sum_{z\in J_q}
       \sum_{\substack{v\in J,\ 0\le u<q\\
                    v\cdot\pi_q(A_0(u))=z}}
       |\omega_b(v,u)-\omega_a(v,u)|\\
 &=\sum_{v\in J}\sum_{u=0}^{q-1}
       |\omega_b(v,u)-\omega_a(v,u)|\\
 &\lt\sum_{v\in J}\sum_{u=0}^{q-1}
       \frac{PS\tau^{-a}}{q|J|}\\
 &=q|J|\cdot\frac{PS\tau^{-a}}{q|J|}
 =PS\tau^{-a}\le qS Q_S\tau^{-a},
 \end{aligned}
\]
where the last inequality follows from
$P=\lcm(q,Q_S)\le qQ_S$.
This proves \eqref{nsperiodic} and completes the proof.
\end{proof}

\section{Long variation on \texorpdfstring{$\ell^2(G_0)$}{l2(G0)}}
\label{sec:variational}

In this section, we shall prove \eqref{varL2}. Fix $\tau>1$ and $2<\rho<\infty$. 
For dyadic $S\ge1$, recall $Q_S=\lcm(1,\ldots,S)$ from
\eqref{commonmodulus} and $k_S=C_\tau S^2$ from \eqref{y6}.
With $\mathcal A_{k,S}$ as in \eqref{nsfamily}, write
\begin{equation}\label{shorttel}
 D_{k,S}:=\mathcal A_{k,2S}-\mathcal A_{k,S},\qquad
 M_k=\mathcal A_{k,1}+\sum_{S=1,2,4,\ldots}D_{k,S}.
\end{equation}
Indeed, for every integer $j\ge0$,
\[
 \mathcal A_{k,1}
 +\sum_{\nu=0}^j
   \big(\mathcal A_{k,2^{\nu+1}}-\mathcal A_{k,2^\nu}\big)
 =\mathcal A_{k,2^{j+1}} .
\]
For fixed $k$ the right-hand side equals $M_k$ as soon as
$k<k_{2^{j+1}}$, and all subsequent differences vanish.

By \eqref{nssmall}, with $c=\min\{1,c_0\}/(2r+3)$, we have
\[
 \begin{aligned}
 \|D_{k,S}\|_{2\to2}
 &\le\|\mathcal A_{k,2S}-M_k\|_{2\to2}
     +\|M_k-\mathcal A_{k,S}\|_{2\to2}\\
 &\lt (2S)^{-c}+S^{-c}\lt S^{-c}.
 \end{aligned}
\]
This estimate controls each $k$ separately. To sum
\eqref{shorttel} in the variation norm, we need to control changes
in $k$ while retaining decay in $S$. We will prove
\begin{equation}\label{nsband}
 \|\cV^\rho(D_{k,S}f:k\ge0)\|_2
 \lt_{\rho,\tau}(1+\log S)S^{-c}\|f\|_2 .
\end{equation}
The right-hand side is summable over $S=2^\nu$ since $c>0$.

To see which estimates are needed, substitute \eqref{nsfamily}
at $S$ and $2S$ in the definition of $D_{k,S}$. We obtain
\[
 D_{k,S}=
 \begin{cases}
 0,&0\le k<k_S,\\
 M_k-\mathcal A_{k,S},&k_S\le k<k_{2S},\\
 \mathcal A_{k,2S}-\mathcal A_{k,S},& k\ge k_{2S}.
 \end{cases}
\]
In the middle range only $\mathcal A_{k,S}$ is smoothed. We will
use Lemma~\ref{nsproduct} to compare increments in this range.
We begin with $k\ge k_{2S}$, where both averages are smoothed
and can be compared on the same subgroup.

\subsection{Separating the finite average from the subgroup average}
\label{shortproductsec}

For a related separation on step-two groups see
\cite[Lemmas~6.2 and~6.6]{IMMS}. As $Q_S\mid Q_{2S}$ we have
$H_{Q_{2S}}\subseteq H_{Q_S}$. This allows us to compare both
approximations on $J_{Q_{2S}}\times H_{Q_{2S}}$.

We first consider one approximation $\mathcal A_{k,L}$, where
$L$ is a dyadic integer. Fix $k\ge k_L$, put $N=\tau^k$ and take
$Q=Q_L$ or $Q=Q_{2L}$. In either case,
\[
 Q_L\mid Q,\qquad H_Q\subseteq H_{Q_L},\qquad
 N\ge(2LQ_{2L})^4 .
\]
In the application to $D_{k,S}$, we take $Q=Q_{2S}$ throughout.
This is the choice $Q=Q_{2L}$ for $L=S$ and $Q=Q_L$ for $L=2S$.

We equip $H_Q$ with counting measure and $J_Q$ with
normalized counting measure. More precisely, for
$f:H_Q\to\C$, $v:J_Q\to\C$ and $1\le p<\infty$, we write
\[
 \|f\|_{\ell^p(H_Q)}
 :=\left(\sum_{h\in H_Q}|f(h)|^p\right)^{1/p},
 \qquad
 \|v\|_{L^p(J_Q)}
 :=\left(\frac1{Q^m}\sum_{b\in J_Q}|v(b)|^p\right)^{1/p}.
\]
For $p=\infty$, both norms are given by the supremum
of the absolute value of the corresponding function.
In particular, since $|J_Q|=Q^m$, we have
$\|\one\|_{L^p(J_Q)}=1$ for every $1\le p\le\infty$.

\medskip
\noindent\textbf{The average on the finite quotient.} Recall from \eqref{cosets} that each point of $G_0$ can be
written uniquely as $bh$, where $b$ is the chosen representative
in $\{0,\ldots,Q-1\}^m$ of a class in $J_Q$ and $h\in H_Q$.
 We write $f(b,h):=f(bh)$.
For $b,b'\in J_Q$ use their chosen representatives and set
\[
 U(b,b'):=\{u\in\Z:0\le u<Q,\
              A_0(u)\equiv b(b')^{-1}\pmod{Q_L}\}.
\]
Recall that $|J_Q|=Q^m$. Thus every function
$v:J_Q\to\C$ may be identified with a column vector
in $\C^{Q^m}$ whose entries are indexed by $b\in J_Q$.
We define the $Q^m\times Q^m$ matrix
$P_L=(P_L(b,b'))_{b,b'\in J_Q}$ by
\begin{equation}\label{shortweight}
 P_L(b,b')
 :=\frac{|U(b,b')|}{Q}
   \left(\frac{Q_L}{Q}\right)^m.
\end{equation}
Its action on a function $v:J_Q\to\C$ is given by
\[
 (P_Lv)(b)
 :=\sum_{b'\in J_Q}P_L(b,b')v(b'),
 \qquad b\in J_Q.
\]
To see why $P_L$ is an averaging operator, recall that
\[
 u\in U(b,b')
 \quad\Longleftrightarrow\quad
 b'\equiv A_0(u)^{-1}b\pmod{Q_L},
 \qquad 0\le u<Q,\quad u\in\Z.
\]
Consequently, interchanging the two finite sums gives
\[
 \begin{aligned}
 (P_Lv)(b)
 &=\frac1Q\sum_{u=0}^{Q-1}
   \frac{1}{(Q/Q_L)^m}
   \sum_{\substack{b'\in J_Q\\
          b'\equiv A_0(u)^{-1}b\ (Q_L)}}
   v(b').
 \end{aligned}
\]
We now verify that every row and every column of
$P_L$ has sum one.
For fixed $u$ and $b$, we have
\[
 \#\{b'\in J_Q:
 b'\equiv A_0(u)^{-1}b\pmod{Q_L}\}
 =\left(\frac Q{Q_L}\right)^m.
\]
It follows from \eqref{shortweight} and the definition
of $U(b,b')$ that
\[
 \begin{aligned}
 \sum_{b'\in J_Q}P_L(b,b')
 &=\frac1Q\left(\frac{Q_L}{Q}\right)^m
   \sum_{b'\in J_Q}|U(b,b')|\\
 &=\frac1Q\left(\frac{Q_L}{Q}\right)^m
   \sum_{u=0}^{Q-1}
   \sum_{\substack{b'\in J_Q\\
          b'\equiv A_0(u)^{-1}b\ (Q_L)}}1\\
 &=\frac1Q\left(\frac{Q_L}{Q}\right)^m
   \sum_{u=0}^{Q-1}\left(\frac Q{Q_L}\right)^m
 =1.
 \end{aligned}
\]
Similarly, since
\[
 b'\equiv A_0(u)^{-1}b\pmod{Q_L}
 \quad\Longleftrightarrow\quad
 b\equiv A_0(u)b'\pmod{Q_L},
\]
for fixed $b'$ we obtain
 $\sum_{b\in J_Q}P_L(b,b')=1.$
Consequently,
\[
 P_L(b,b')\ge0,\qquad
 \sum_{b'\in J_Q}P_L(b,b')=1,\qquad
 \sum_{b\in J_Q}P_L(b,b')=1.
\]
In particular, $P_L$ preserves constant functions, since
\[
 (P_L\one)(b)
 =\sum_{b'\in J_Q}P_L(b,b')=1
 \qquad\text{for every }b\in J_Q.
\]

We next show that $P_L$ is a contraction on $L^p(J_Q)$
for every $1\le p\le\infty$.
Let $1\le p<\infty$. Since $P_L(b,b')\ge0$ and
$\sum_{b'}P_L(b,b')=1$, Jensen's inequality applied
to the convex function $z\mapsto |z|^p$ gives
\[
 \begin{aligned}
 |(P_Lv)(b)|^p
 =\left|\sum_{b'\in J_Q}P_L(b,b')v(b')\right|^p
 \le\sum_{b'\in J_Q}P_L(b,b')|v(b')|^p.
 \end{aligned}
\]
Recalling that $J_Q$ is equipped with normalized counting
measure, we sum over $b\in J_Q$ and use the column sums
to obtain
 \begin{align}\label{ty6}
 \|P_Lv\|_{L^p(J_Q)}^p
 &\le\frac1{Q^m}\sum_{b\in J_Q}
       \sum_{b'\in J_Q}P_L(b,b')|v(b')|^p\notag\\
 &=\frac1{Q^m}\sum_{b'\in J_Q}|v(b')|^p
       \sum_{b\in J_Q}P_L(b,b')=\|v\|_{L^p(J_Q)}^p.
 \end{align}
For $p=\infty$, one can also  obtain $|(P_Lv)(b)|\le \|v\|_{L^\infty(J_Q)}$.
Hence
\[
 \|P_Lv\|_{L^p(J_Q)}
 \le\|v\|_{L^p(J_Q)},
 \qquad 1\le p\le\infty,
\]
uniformly in $L$ and $Q$.

\medskip
\noindent\textbf{The average on the subgroup.}
We now construct the averaging operator on $H_Q$.
Recall from \eqref{nsfamily} and \eqref{smoothmean} that,
for $N=\tau^k$ and $k\ge k_L$,
 \begin{align}\label{t12}
 \mathcal A_{k,L}f(bh)
 =\frac1N\sum_{n\in\Z}\chi(n/N)
   \sum_{y\in H_{Q_L}}p_{N/L}^{Q_L}(y)
   f\big(A_0(n)^{-1}y^{-1}bh\big),
 \end{align}
where $b\in J_Q$ and $h\in H_Q$.
Also, recall from \eqref{nssmooth} that
\[
 p_{N/L}^Q(y)
 =
 \frac{\one_{H_Q}(y)\mathsf B_{N/L,r}^\#(y)}
      {\displaystyle\sum_{z\in H_Q}
       \mathsf B_{N/L,r}^\#(z)}.
\]
By the choice of $k_L$, the ratio $N/(LQ)$ is
sufficiently large for Lemma~\ref{lem:smoothing-mass}
to apply. In particular,
\[
 p_{N/L}^Q(y)\ge0,\qquad
 \sum_{y\in H_Q}p_{N/L}^Q(y)=1.
\]
For the second normalization, \eqref{simplemesh} with residue
zero and the choice of $C_\tau$ after \eqref{y6} give
\[
 \left|\frac QN\sum_{j\in\Z}\chi(Qj/N)-1\right|
 \le C_\chi\frac QN
 \le C_\chi Q_{2L}\tau^{-k_L}\le\frac12 .
\]
In particular, the denominator below is at least $N/(2Q)>0$.
For a function $g:H_Q\to\C$, define
\[
 (W_{k,L}g)(h)
 :=
 \frac{
 \displaystyle\sum_{j\in\Z}\chi(Qj/N)
 \sum_{y\in H_Q}p_{N/L}^Q(y)
 g\big(A_0(Qj)^{-1}y^{-1}h\big)
 }{
 \displaystyle\sum_{j\in\Z}\chi(Qj/N)
 },
 \qquad h\in H_Q.
\]

To express $W_{k,L}$ as a convolution operator,
for each fixed $j\in\Z$ make the change of variables
\[
 x=yA_0(Qj).
\]
Since $A_0(Qj)\in H_Q$, right multiplication by
$A_0(Qj)$ is a bijection of $H_Q$ onto itself.
Moreover,
\[
 y=xA_0(Qj)^{-1},\qquad
 A_0(Qj)^{-1}y^{-1}
 =(yA_0(Qj))^{-1}=x^{-1}.
\]
Consequently,
\[
 \begin{aligned}
 \sum_{y\in H_Q}p_{N/L}^Q(y)
   g\big(A_0(Qj)^{-1}y^{-1}h\big)=
 \sum_{x\in H_Q}
 p_{N/L}^Q\big(xA_0(Qj)^{-1}\big)g(x^{-1}h).
 \end{aligned}
\]
Substituting this identity into the definition
of $W_{k,L}$ and interchanging the two sums gives
\[
 \begin{aligned}
 (W_{k,L}g)(h)
 &=\sum_{x\in H_Q}
 \frac{\displaystyle\sum_{j\in\Z}\chi(Qj/N)
       p_{N/L}^Q\big(xA_0(Qj)^{-1}\big)}
      {\displaystyle\sum_{j\in\Z}\chi(Qj/N)}
 g(x^{-1}h)\\
 &=\sum_{x\in H_Q}w_{k,L}(x)g(x^{-1}h),
 \end{aligned}
\]
where
\begin{equation}\label{shortW}
 w_{k,L}(x):=
 \frac{\displaystyle\sum_{j\in\Z}\chi(Qj/N)
           p_{N/L}^{Q}\big(xA_0(Qj)^{-1}\big)}
      {\displaystyle\sum_{j\in\Z}\chi(Qj/N)},
 \qquad x\in H_Q.
\end{equation}
Hence, with the convolution convention in
\eqref{introconvolution}, we have
\[
 W_{k,L}g=g*w_{k,L}=T_{w_{k,L}}g
 \qquad\text{on }H_Q.
\]
The dependence of $P_L$, $w_{k,L}$ and $W_{k,L}$
on $Q$ will be understood.

We finally verify that $w_{k,L}$ is a probability
kernel on $H_Q$. Its nonnegativity follows from that
of $\chi$ and $p_{N/L}^Q$. Moreover, for each fixed
$j\in\Z$, the change of variables
$y=xA_0(Qj)^{-1}$ gives
\[
 \sum_{x\in H_Q}p_{N/L}^Q\big(xA_0(Qj)^{-1}\big)
 =\sum_{y\in H_Q}p_{N/L}^Q(y)=1.
\]
It follows that
\[
 \begin{aligned}
 \sum_{x\in H_Q}w_{k,L}(x)
 =1.
 \end{aligned}
\]
In particular, $W_{k,L}$ preserves constant functions.

\medskip
\noindent\textbf{Separation of the two averages.}
Recall that every element of $G_0$ has a unique
representation $bh$ with $b\in J_Q$ and $h\in H_Q$,
and that we write
\[
 f(b,h):=f(bh).
\]
Define
\[
 (P_L\otimes W_{k,L})f(b,h)
 :=
 \sum_{b'\in J_Q}P_L(b,b')
 \big(W_{k,L}f(b',\cdot)\big)(h).
\]
Here, for each fixed $b'\in J_Q$, we regard
$h'\mapsto f(b',h')$ as a function on $H_Q$.
By the convolution formula above,
\[
 \begin{aligned}
 \big(W_{k,L}f(b',\cdot)\big)(h)
 &=\sum_{x\in H_Q}w_{k,L}(x)f(b',x^{-1}h)\\
 &=\sum_{h'\in H_Q}
   w_{k,L}\big(h(h')^{-1}\big)f(b',h'),
 \end{aligned}
\]
where the second equality follows from the change
of variables
\[
 h'=x^{-1}h
 \quad\Longleftrightarrow\quad
 x=h(h')^{-1}.
\]
Consequently,
\[
 \begin{aligned}
 (P_L\otimes W_{k,L})f(b,h)=
 \sum_{b'\in J_Q}\sum_{h'\in H_Q}
 P_L(b,b')w_{k,L}\big(h(h')^{-1}\big)f(b',h').
 \end{aligned}
\]

In particular, if $f(b,h)=v(b)g(h)$ for functions
$v:J_Q\to\C$ and $g:H_Q\to\C$, then
\[
 \begin{aligned}
 (P_L\otimes W_{k,L})f(b,h)
 &=\sum_{b'\in J_Q}P_L(b,b')v(b')
   \sum_{h'\in H_Q}
   w_{k,L}\big(h(h')^{-1}\big)g(h')\\
 &=(P_Lv)(b)(W_{k,L}g)(h).
 \end{aligned}
\]

The key advantage of this separation is that the
arithmetic factor $P_L(b,b')$ is independent of the
averaging scale $k$, while the same convolution kernel
$w_{k,L}$ on $H_Q$ occurs for every pair $b,b'\in J_Q$.
We now show that $\mathcal A_{k,L}$ can be approximated
by $P_L\otimes W_{k,L}$ in operator norm, with an error
that decays as $N$ increases.

\begin{lemma}[Separation of the two averages]\label{shortfactor}
Let $L,k,N,Q$ be as above. For every $1\le p\le\infty$,
\begin{equation}\label{shortcompare}
 \|\mathcal A_{k,L}-P_L\otimes W_{k,L}\|_{p\to p}
 \lt L^C Q/N .
\end{equation}
The kernel $w_{k,L}$ is supported in $|x|_{G_0}\lt N$ and satisfies
\begin{equation}\label{shortshift}
 \sum_{x\in H_Q}|w_{k,L}(xy)-w_{k,L}(x)|
 \lt L^C |y|_{G_0}/N,\qquad y\in H_Q .
\end{equation}
Here the exponent $C$ is fixed independently of $k,L,Q$.
\end{lemma}

\begin{proof}
\noindent\emph{Step 1.}
Fix $b,b'\in J_Q$ and $h,h'\in H_Q$. As usual, we use the
chosen representatives for $b,b'$ in products on $G_0$.
Put $x=h(h')^{-1}\in H_Q$. For a fixed $n$, solving for the
translation $y$ which gives the value $f(b'h')$, we find
\[
 \begin{aligned}
 A_0(n)^{-1}y^{-1}bh=b'h'
 \Longleftrightarrow y=bx(b')^{-1}A_0(n)^{-1}.
 \end{aligned}
\]
We must also check when $y\in H_{Q_L}$. Since $Q_L\mid Q$,
we have $x\in H_Q\subseteq H_{Q_L}$. Applying
\eqref{congruenceproduct} with modulus $Q_L$ to the expression
for $y$ therefore gives
\[
 \pi_{Q_L}(y)
 =\pi_{Q_L}\big(b(b')^{-1}\big)\,\pi_{Q_L}\big(A_0(n)\big)^{-1}.
\]
Thus $y\in H_{Q_L}$ if and only if
$A_0(n)\equiv b(b')^{-1}\pmod{Q_L}$.
Writing $n=Qj+u$, we have $n\equiv u\pmod{Q_L}$ because $Q_L\mid Q$.
Thus the allowed values of $u$ are exactly those in
$U:=U(b,b')$. Writing $K_{b,b'}(x)$ for the coefficient of
$f(b'h')$, we obtain
\begin{equation}\label{shortentry}
 K_{b,b'}(x)=\frac1N\sum_{u\in U}\sum_{j\in\Z}
 \chi\left(\frac{Qj+u}{N}\right)
 p_{N/L}^{Q_L}\big(bx(b')^{-1}A_0(Qj+u)^{-1}\big).
\end{equation}
Consequently, with \eqref{t12}, one has
\[
 \mathcal A_{k,L} f(bh)
 =\sum_{b'\in J_Q}\sum_{h'\in H_Q}
 K_{b,b'}(h(h')^{-1})f(b'h').
\]

\medskip
\noindent\emph{Step 2.}
The two estimates in the lemma involve the same changes of
variables. In \eqref{shortentry} we multiply $x$ on the left
by $b$, on the right by $(b')^{-1}$, and replace $Qj$ by $Qj+u$.
In \eqref{shortshift} we only multiply $x$ on the right by $y$.
We keep these three changes as parameters in a single smooth sum.

For $q\in\{Q_L,Q\}$ write the normalizing constants as
\[
 c_q:=q^m\sum_{h\in H_q}\mathsf B_{N/L,r}^\#(h)
      =1+O(Lq/N),\qquad
 c_\chi:=\frac QN\sum_{j\in\Z}\chi(Qj/N)=1+O(Q/N).
\]
These estimates follow from \eqref{quadrature} at scale $N/L$
and \eqref{simplemesh} at scale $N$, respectively, since both
continuous densities have integral one. By the choice of $k_L$
all three constants lie in $[1/2,3/2]$.
With $F_L(z):=L^\D\mathsf B_{1,r}^\#(L\circ z)$, the definition
\eqref{nssmooth} reads
\begin{equation}\label{shortdensity}
 p_{N/L}^q(h)=\frac{q^m}{c_q}\mathsf B_{N/L,r}^\#(h)
 =\frac{q^m}{c_q N^\D}F_L(N^{-1}\circ h),\qquad h\in H_q.
\end{equation}

For $\alpha,\beta\in\G$, $t\in\R$ and $x\in H_Q$, set
\[
 \Phi_{\alpha,\beta,t}(x)
 :=\frac{Q^m}{N^\D}\frac QN\sum_{j\in\Z}
 \chi(s_j)F_L\big(\alpha z\beta A_0(s_j)^{-1}\big),
 \qquad z=N^{-1}\circ x,\quad s_j=Qj/N+t .
\]
In this sum the parameters vary in real coordinates. The
residue condition has already been imposed in Step~1.
The two group parameters occur on opposite sides of $z$.
Indeed, for $a,c\in G_0$ and $u\in\Z$, \eqref{curvedilation}
and the automorphism property give
\[
 N^{-1}\circ\big(axcA_0(Qj+u)^{-1}\big)
 =(N^{-1}\circ a)\,z\,(N^{-1}\circ c)\,A_0(Qj/N+u/N)^{-1}.
\]
For $u\in U$ the argument in \eqref{shortentry} belongs to
$H_{Q_L}$ by Step~1. Also $xyA_0(Qj)^{-1}\in H_Q$ for $y\in H_Q$.
Thus we may use \eqref{shortdensity} in both \eqref{shortentry}
and \eqref{shortW}. We obtain the exact identities
\begin{equation}\label{shortidentities}
 \begin{aligned}
 K_{b,b'}(x)
 &=\frac{1}{Qc_{Q_L}}\left(\frac{Q_L}{Q}\right)^m
     \sum_{u\in U}
     \Phi_{N^{-1}\circ b,\,(N^{-1}\circ b')^{-1},\,u/N}(x),\\
 w_{k,L}(xy)
 &=\frac{\Phi_{0,\,N^{-1}\circ y,\,0}(x)}{c_Q c_\chi}.
 \end{aligned}
\end{equation}
In the first line, $1/Q$ converts $Q/N$ into $1/N$ and
$(Q_L/Q)^m$ converts $Q^m$ into $Q_L^m$.
In the second, $(Q/N)/c_\chi=1/\sum_j\chi(Qj/N)$.
In particular, taking $y=0$ gives
$\Phi_{0,0,0}=c_Qc_\chi w_{k,L}$.

\medskip
\noindent\emph{Step 3.}
Put $C:=\max_\gamma w_\gamma$ and let
\[
 \|(\alpha,\beta,t)\|_\infty
 :=\max\{|\alpha_1|,\ldots,|\alpha_m|,
          |\beta_1|,\ldots,|\beta_m|,|t|\}.
\]
We claim that
\begin{equation}\label{shortmeanvalue}
 \|\Phi_{\alpha,\beta,t}-\Phi_{0,0,0}\|_{\ell^1(H_Q)}
 \lt L^C\|(\alpha,\beta,t)\|_\infty,
 \qquad \|(\alpha,\beta,t)\|_\infty\le1.
\end{equation}
To this end, we first estimate the $\ell^1(H_Q)$ norm
of each first-order derivative of $\Phi_{\alpha,\beta,t}$
with respect to its $2m+1$ real parameters and then apply
the mean value theorem in integral form.

Recall from Step~2 that
\[
 \Phi_{\alpha,\beta,t}(x)
 =\frac{Q^m}{N^\D}\frac QN\sum_{j\in\Z}\chi(s_j)F_L(g_j),
 \qquad F_L(z)=L^\D\mathsf B_{1,r}^\#(L\circ z),
\]
where
\[
 z=N^{-1}\circ x,\qquad s_j=Qj/N+t,\qquad
 g_j:=\alpha z\beta A_0(s_j)^{-1}.
\]
Let $\partial$ denote any one of the derivatives
$\partial_{\alpha_\gamma}$, $\partial_{\beta_\gamma}$
or $\partial_t$.

We first determine the support of each summand and its
derivatives. Since $\chi$ is supported on $[-2,2]$ and
$\mathsf B_{1,r}^\#$ is supported in a fixed compact set,
the summand $\chi(s_j)F_L(g_j)$ or its derivative can be
nonzero only if
\[
 |s_j|\le2,\qquad
 |(L\circ g_j)_\gamma|
 =L^{w_\gamma}|(g_j)_\gamma|\le C',
 \qquad 1\le\gamma\le m,
\]
for some fixed constant $C'>0$. Consequently,
\[
 |Qj|\le N(|s_j|+|t|)\le3N,\qquad
 |(g_j)_\gamma|\le C'L^{-w_\gamma}.
\]
Moreover, since
\[
 g_j=\alpha z\beta A_0(s_j)^{-1}
 \quad\Longrightarrow\quad
 z=\alpha^{-1}g_jA_0(s_j)\beta^{-1},
\]
the polynomial group law and the preceding support bounds
show that $z$ lies in a fixed compact set. In particular,
$|x|_{G_0}\lt N$, which also proves the support assertion
for $w_{k,L}$ by \eqref{shortidentities}.

We next estimate the derivative of each summand.
Since every coordinate of $g_j$ is a polynomial in
$\alpha,\beta,z$ and $s_j$, all of which range over fixed
compact sets on the support under consideration, we have
\[
 |\partial(g_j)_\gamma|\lt1,\qquad |\partial s_j|\le1.
\]
On the other hand, by the definition of $F_L$ and the
chain rule,
\[
 \begin{aligned}
 \partial_\gamma F_L(z)
 =L^\D(\partial_\gamma\mathsf B_{1,r}^\#)(L\circ z)
       \frac{\partial}{\partial z_\gamma}
       (L^{w_\gamma}z_\gamma)
 =L^{\D+w_\gamma}
       (\partial_\gamma\mathsf B_{1,r}^\#)(L\circ z).
 \end{aligned}
\]
Since $\mathsf B_{1,r}^\#\in C_c^1(\G)$ and $w_\gamma\le C$,
it follows that
\[
 \|F_L\|_\infty\lt L^\D,\qquad
 \|\partial_\gamma F_L\|_\infty
 \lt L^{\D+w_\gamma}\le L^{\D+C}.
\]
Hence the product rule and the chain rule give
\[
 \begin{aligned}
 \big|\partial[\chi(s_j)F_L(g_j)]\big|
 &\le|\chi'(s_j)\partial s_j|\,|F_L(g_j)|
   +|\chi(s_j)|\sum_{\gamma=1}^m
    |(\partial_\gamma F_L)(g_j)|\,|\partial(g_j)_\gamma|\\
 &\lt L^\D+\sum_{\gamma=1}^m L^{\D+w_\gamma}
 \lt L^{\D+C}.
 \end{aligned}
\]

We now count the lattice points $x\in H_Q$ for which
this derivative can be nonzero. Fix $j,\alpha,\beta,t$
and recall the triangular structure of the group law
from \eqref{layerprod},
\[
 (xy)_\gamma=x_\gamma+y_\gamma+
 R_\gamma\big((x_\nu,y_\nu)_{w_\nu<w_\gamma}\big).
\]
Applying this identity successively to
$g_j=\alpha z\beta A_0(s_j)^{-1}$ gives
\[
 (g_j)_\gamma=z_\gamma+d_\gamma
 =N^{-w_\gamma}x_\gamma+d_\gamma,
\]
where $d_\gamma$ depends only on the fixed parameters
and the coordinates $x_\nu$ with $w_\nu<w_\gamma$.
Thus, once these lower-weight coordinates have been fixed,
$d_\gamma$ is a fixed real number.

Recall that the support condition requires
$|(g_j)_\gamma|\le C'L^{-w_\gamma}$. Hence
\[
 \left|N^{-w_\gamma}x_\gamma+d_\gamma\right|
 \le C'L^{-w_\gamma}
 \quad\Longleftrightarrow\quad
 \left|x_\gamma+N^{w_\gamma}d_\gamma\right|
 \le C'\left(\frac NL\right)^{w_\gamma}.
\]
Consequently, $x_\gamma$ belongs to an interval of length
$2C'(N/L)^{w_\gamma}$. Since $x\in H_Q=Q\Z^m$, we also
have $x_\gamma\in Q\Z$. Thus the number of possible
values of $x_\gamma$ is at most
\[
 1+\frac{2C'}Q\left(\frac NL\right)^{w_\gamma}
 \lt\frac1Q\left(\frac NL\right)^{w_\gamma},
\]
where we used $N/L\ge Q$ and $w_\gamma\ge1$.

This bound is uniform in all previously fixed coordinates.
Therefore, counting the coordinates successively in order
of increasing weight and recalling that
$\D=\sum_{\gamma=1}^m w_\gamma$, we obtain
\[
 \begin{aligned}
 \#\big\{x\in H_Q:\partial[\chi(s_j)F_L(g_j)]\ne0\big\}
 \lt\prod_{\gamma=1}^m
       \frac1Q\left(\frac NL\right)^{w_\gamma}
 =\frac1{Q^m}\left(\frac NL\right)^{\sum_{\gamma=1}^m w_\gamma}
 =\frac{(N/L)^\D}{Q^m}.
 \end{aligned}
\]

Combining this count with the derivative estimate above
and using $|Qj|\le3N$, we conclude that
\[
 \begin{aligned}
 \sum_{x\in H_Q}|\partial\Phi_{\alpha,\beta,t}(x)|
 &\le\frac{Q^m}{N^\D}\frac QN
 \sum_{|Qj|\le3N}\sum_{x\in H_Q}
       \big|\partial[\chi(s_j)F_L(g_j)]\big|\\
 &\lt\frac{Q^m}{N^\D}\frac QN
       \frac NQ\frac{(N/L)^\D}{Q^m}L^{\D+C}\\
 &=L^{-\D}L^{\D+C}=L^C.
 \end{aligned}
\]

Finally, we apply the mean value theorem in integral form
along the line segment joining $(0,0,0)$ to $(\alpha,\beta,t)$
in $\R^{2m+1}$. 
By the chain rule,
\[
 \begin{aligned}
 \frac{d}{d\lambda}\Phi_{\lambda\alpha,\lambda\beta,\lambda t}(x)
 =\sum_{\gamma=1}^m
   \alpha_\gamma(\partial_{\alpha_\gamma}\Phi)_{
        \lambda\alpha,\lambda\beta,\lambda t}(x)
   +\sum_{\gamma=1}^m
   \beta_\gamma(\partial_{\beta_\gamma}\Phi)_{
        \lambda\alpha,\lambda\beta,\lambda t}(x)
+t(\partial_t\Phi)_{\lambda\alpha,\lambda\beta,\lambda t}(x).
 \end{aligned}
\]
Since $\|(\lambda\alpha,\lambda\beta,\lambda t)\|_\infty\le1$
for every $0\le\lambda\le1$, the preceding derivative
estimate yields
\[
 \sum_{x\in H_Q}
 \left|\frac{d}{d\lambda}
       \Phi_{\lambda\alpha,\lambda\beta,\lambda t}(x)\right|
 \lt L^C\left(\sum_{\gamma=1}^m
       (|\alpha_\gamma|+|\beta_\gamma|)+|t|\right)
 \lt L^C\|(\alpha,\beta,t)\|_\infty.
\]
Consequently,
\[
 \begin{aligned}
 \|\Phi_{\alpha,\beta,t}-\Phi_{0,0,0}\|_{\ell^1(H_Q)}
 &\le\sum_{x\in H_Q}\int_0^1
       \left|\frac{d}{d\lambda}
       \Phi_{\lambda\alpha,\lambda\beta,\lambda t}(x)\right|
       \,d\lambda\\
 &=\int_0^1\sum_{x\in H_Q}
       \left|\frac{d}{d\lambda}
       \Phi_{\lambda\alpha,\lambda\beta,\lambda t}(x)\right|
       \,d\lambda\\
 &\lt L^C\|(\alpha,\beta,t)\|_\infty.
 \end{aligned}
\]
This proves \eqref{shortmeanvalue}. 

\medskip
\noindent\emph{Step 4.}
We now derive \eqref{shortshift} and \eqref{shortcompare}
from \eqref{shortidentities} and \eqref{shortmeanvalue}.
Recall from Step~2 that
\[
 \frac12\le c_Q,c_{Q_L},c_\chi\le\frac32,
 \qquad \Phi_{0,0,0}(x)=c_Qc_\chi w_{k,L}(x).
\]
Throughout this step, $\|\cdot\|_1$ denotes the
$\ell^1(H_Q)$ norm.

We first prove \eqref{shortshift}. Let $y\in H_Q$ with
$|y|_{G_0}\le N$. By the definition of the quasi-norm
and the fact that $w_\gamma\ge1$, we have
\[
 |(N^{-1}\circ y)_\gamma|
 =\frac{|y_\gamma|}{N^{w_\gamma}}
 \le\left(\frac{|y|_{G_0}}N\right)^{w_\gamma}
 \le\frac{|y|_{G_0}}N\le1.
\]
Thus, applying \eqref{shortmeanvalue} with
$(\alpha,\beta,t)=(0,N^{-1}\circ y,0)$ and using the
second identity in \eqref{shortidentities}, we obtain
\[
 \begin{aligned}
 \sum_{x\in H_Q}|w_{k,L}(xy)-w_{k,L}(x)|
 &=\frac1{c_Qc_\chi}\sum_{x\in H_Q}
   |\Phi_{0,N^{-1}\circ y,0}(x)-\Phi_{0,0,0}(x)|\\
 &=\frac1{c_Qc_\chi}
   \|\Phi_{0,N^{-1}\circ y,0}-\Phi_{0,0,0}\|_1\\
 &\lt L^C\|N^{-1}\circ y\|_\infty
 \le L^C\frac{|y|_{G_0}}N.
 \end{aligned}
\]
If $|y|_{G_0}>N$, the same estimate follows from the
translation invariance of counting measure on $H_Q$ and
the fact that $w_{k,L}$ is a probability kernel. Indeed,
\[
 \sum_{x\in H_Q}|w_{k,L}(xy)-w_{k,L}(x)|
 \le\sum_{x\in H_Q}w_{k,L}(xy)+\sum_{x\in H_Q}w_{k,L}(x)
 =2\le2L^C\frac{|y|_{G_0}}N.
\]
This proves \eqref{shortshift}.

We next prove \eqref{shortcompare}. Our first goal is
to approximate $K_{b,b'}$ by $P_L(b,b')w_{k,L}$ uniformly
in $b,b'\in J_Q$. Fix $b,b'\in J_Q$ and recall that
$U=U(b,b')$. Put
\[
 \alpha:=N^{-1}\circ b,\qquad
 \beta:=(N^{-1}\circ b')^{-1}.
\]
Since all coordinates of the chosen representatives
$b,b'$ and every $u\in U$ belong to $[0,Q)$, and inversion
is given by negation in exponential coordinates, we have
\[
 |\alpha_\gamma|=\frac{|b_\gamma|}{N^{w_\gamma}}\le\frac QN,
 \qquad
 |\beta_\gamma|=\frac{|b'_\gamma|}{N^{w_\gamma}}\le\frac QN,
 \qquad
 \frac uN\le\frac QN.
\]
Consequently, $\|(\alpha,\beta,u/N)\|_\infty\le Q/N\le1$,
so \eqref{shortmeanvalue} gives
\[
 \|\Phi_{\alpha,\beta,u/N}-\Phi_{0,0,0}\|_1
 \lt L^C\frac QN,\qquad u\in U.
\]

We now replace each $\Phi_{\alpha,\beta,u/N}$ in the
first identity of \eqref{shortidentities} by $\Phi_{0,0,0}$.
Adding and subtracting $\Phi_{0,0,0}$ gives
\[
 \begin{aligned}
 K_{b,b'}(x)
 &=\frac1{Qc_{Q_L}}\left(\frac{Q_L}{Q}\right)^m
   \sum_{u\in U}\Phi_{0,0,0}(x)\\
 &\quad+\frac1{Qc_{Q_L}}\left(\frac{Q_L}{Q}\right)^m
   \sum_{u\in U}
   \big(\Phi_{\alpha,\beta,u/N}(x)-\Phi_{0,0,0}(x)\big).
 \end{aligned}
\]
Since $\Phi_{0,0,0}$ is independent of $u$, recalling
the definition of $P_L(b,b')$ in \eqref{shortweight},
we obtain
\[
 \begin{aligned}
 \frac1{Qc_{Q_L}}\left(\frac{Q_L}{Q}\right)^m
 \sum_{u\in U}\Phi_{0,0,0}(x)
 &=\frac{|U|}{Q}\left(\frac{Q_L}{Q}\right)^m
   \frac{\Phi_{0,0,0}(x)}{c_{Q_L}}\\
 &=P_L(b,b')\frac{\Phi_{0,0,0}(x)}{c_{Q_L}}\\
 &=P_L(b,b')\frac{c_Qc_\chi}{c_{Q_L}}w_{k,L}(x).
 \end{aligned}
\]
For the remaining term, the triangle inequality and
the preceding application of \eqref{shortmeanvalue} give
\[
 \begin{aligned}
 \left\|K_{b,b'}-P_L(b,b')
             \frac{c_Qc_\chi}{c_{Q_L}}w_{k,L}\right\|_1
&\le\frac1{Qc_{Q_L}}\left(\frac{Q_L}{Q}\right)^m
   \sum_{u\in U}\|\Phi_{\alpha,\beta,u/N}-\Phi_{0,0,0}\|_1\\
 &\lt\frac{|U|}{Qc_{Q_L}}\left(\frac{Q_L}{Q}\right)^m
       L^C\frac QN
 =\frac{P_L(b,b')}{c_{Q_L}}L^C\frac QN\\
 &\lt P_L(b,b')L^C\frac QN.
 \end{aligned}
\]

It remains to remove the normalization factor
$c_Qc_\chi/c_{Q_L}$. Recall from Step~2 that
\[
 |c_Q-1|\lt\frac{LQ}N,\qquad
 |c_{Q_L}-1|\lt\frac{LQ_L}N,\qquad
 |c_\chi-1|\lt\frac QN.
\]
Since $Q_L\le Q$ and $L\ge1$, it follows that
\[
 \begin{aligned}
 \left|\frac{c_Qc_\chi}{c_{Q_L}}-1\right|
 &=\frac{|(c_Q-1)c_\chi+(c_\chi-1)+(1-c_{Q_L})|}{c_{Q_L}}\\
 &\le\frac{|c_Q-1|c_\chi+|c_\chi-1|+|c_{Q_L}-1|}{c_{Q_L}}\\
 &\lt\frac{LQ}N+\frac QN+\frac{LQ_L}N
 \lt\frac{LQ}N.
 \end{aligned}
\]
Combining the last two estimates and recalling that
$\|w_{k,L}\|_1=1$ and $C\ge1$, we conclude that
\begin{equation}\label{shortkernelerror}
 \begin{aligned}
 &\|K_{b,b'}-P_L(b,b')w_{k,L}\|_1\\
 &\quad\le
 \left\|K_{b,b'}-P_L(b,b')
       \frac{c_Qc_\chi}{c_{Q_L}}w_{k,L}\right\|_1
 +P_L(b,b')\left|\frac{c_Qc_\chi}{c_{Q_L}}-1\right|
       \|w_{k,L}\|_1\\
 &\quad\lt P_L(b,b')\left(L^C\frac QN+\frac{LQ}N\right)
 \lt P_L(b,b')L^C\frac QN.
 \end{aligned}
\end{equation}
This also covers the case $U=\varnothing$, in which
both kernels vanish.

Finally, we pass from the kernel estimate
\eqref{shortkernelerror} to the operator norm estimate
\eqref{shortcompare}. Recall from Step~1 and the definition
of $P_L\otimes W_{k,L}$ that
\[
 \begin{aligned}
 \mathcal A_{k,L}f(bh)
 &=\sum_{b'\in J_Q}\sum_{h'\in H_Q}
   K_{b,b'}(h(h')^{-1})f(b',h'),\\
 (P_L\otimes W_{k,L})f(b,h)
 &=\sum_{b'\in J_Q}\sum_{h'\in H_Q}
   P_L(b,b')w_{k,L}(h(h')^{-1})f(b',h').
 \end{aligned}
\]
Subtracting these identities and recognizing the inner sum
as a convolution on $H_Q$, we obtain
\[
 \begin{aligned}
 &((\mathcal A_{k,L}-P_L\otimes W_{k,L})f)(b,h)\\
 &\quad=\sum_{b'\in J_Q}\sum_{h'\in H_Q}
 \big(K_{b,b'}(h(h')^{-1})
 -P_L(b,b')w_{k,L}(h(h')^{-1})\big)f(b',h')\\
 &\quad=\sum_{b'\in J_Q}
 \big[f(b',\cdot)*(K_{b,b'}-P_L(b,b')w_{k,L})\big](h).
 \end{aligned}
\]

For $1\le p\le\infty$, define the function $v$ on $J_Q$ by
\[
 v(b'):=\|f(b',\cdot)\|_{\ell^p(H_Q)}.
\]
For each fixed $b\in J_Q$, applying the triangle inequality,
Young's inequality \eqref{basicYoung} on $H_Q$ and
\eqref{shortkernelerror} successively gives
\[
 \begin{aligned}
 &\|((\mathcal A_{k,L}-P_L\otimes W_{k,L})f)
                 (b,\cdot)\|_{\ell^p(H_Q)}\\
 &\quad\le\sum_{b'\in J_Q}
 \|f(b',\cdot)*(K_{b,b'}-P_L(b,b')w_{k,L})\|_{\ell^p(H_Q)}\\
 &\quad\le\sum_{b'\in J_Q}
 \|K_{b,b'}-P_L(b,b')w_{k,L}\|_{\ell^1(H_Q)}
 \|f(b',\cdot)\|_{\ell^p(H_Q)}\\
 &\quad\lt L^C\frac QN\sum_{b'\in J_Q}P_L(b,b')v(b')
 =L^C\frac QN(P_Lv)(b).
 \end{aligned}
\]

We now take the $L^p(J_Q)$ norm in the remaining variable
$b$. Recall that $J_Q$ is equipped with normalized counting
measure and that $G_0=\bigsqcup_{b\in J_Q}bH_Q$. Thus, for
$1\le p<\infty$, every function $g$ on $G_0$ satisfies
\[
 \begin{aligned}
 \left(\frac1{Q^m}\sum_{b\in J_Q}
       \|g(b,\cdot)\|_{\ell^p(H_Q)}^p\right)^{1/p}
 &=\left(\frac1{Q^m}\sum_{b\in J_Q}
       \sum_{h\in H_Q}|g(bh)|^p\right)^{1/p}\\
 &=Q^{-m/p}\|g\|_{\ell^p(G_0)}.
 \end{aligned}
\]
The same identity holds for $p=\infty$ with sums replaced
by suprema and $Q^{-m/p}=1$.

Applying this identity to the preceding estimate and
recalling that $P_L$ is a contraction on $L^p(J_Q)$ from \eqref{ty6},
we obtain
\[
 \begin{aligned}
 Q^{-m/p}\|(\mathcal A_{k,L}-P_L\otimes W_{k,L})f\|_{\ell^p(G_0)}
 &\lt L^C\frac QN\|P_Lv\|_{L^p(J_Q)}\\
 &\le L^C\frac QN\|v\|_{L^p(J_Q)}\\
 &=L^C\frac QN Q^{-m/p}\|f\|_{\ell^p(G_0)}.
 \end{aligned}
\]
Cancelling the common factor $Q^{-m/p}$ proves
\eqref{shortcompare} and completes the proof.
\end{proof}

\medskip
\noindent\textbf{Summing the approximation errors.}
Recall from Lemma~\ref{shortfactor} that, for $k\ge k_L$,
we have the decomposition
\[
 \mathcal A_{k,L}=P_L\otimes W_{k,L}+E_{k,L},
 \qquad E_{k,L}:=\mathcal A_{k,L}-P_L\otimes W_{k,L}.
\]
We now show that the contribution of the error terms
$E_{k,L}$ to the variation estimate over all $k\ge k_L$
decays faster than any negative power of $L$.

First, recalling that $N=\tau^k$, we obtain from
\eqref{shortcompare} that
\[
 \|E_{k,L}\|_{p\to p}\lt L^C\frac QN
 =L^CQ\tau^{-k},\qquad 1\le p\le\infty.
\]
Recall also that
\[
 Q\le Q_{2L}=\lcm(1,\ldots,2L)
 \le(2L)!\le(2L)^{2L},
 \qquad k_L=C_\tau L^2.
\]
Since $\tau>1$, summing the geometric series gives,
for every $A>0$,
\begin{equation}\label{shorttail}
 \begin{aligned}
 \sum_{k\ge k_L}L^CQ\tau^{-k}
 &=L^CQ\tau^{-k_L}\sum_{j=0}^\infty\tau^{-j}
 =\frac{L^CQ\tau^{-k_L}}{1-\tau^{-1}}\\
 &\le\frac{L^C(2L)^{2L}}{1-\tau^{-1}}
       \tau^{-C_\tau L^2}
 \lt_{A,\tau}L^{-A}.
 \end{aligned}
\end{equation}

We next pass from the preceding summability estimate
to the corresponding variation estimate.
Recall that, for any scalar sequence $(b_k)_{k\in I}$
and $1\le\rho<\infty$, we have
\[
 \cV^\rho(b_k:k\in I)
 =\sup_{k\in I}|b_k|+V^\rho(b_k:k\in I).
\]
For every increasing sequence $t_0<\cdots<t_J$ in $I$,
the triangle inequality gives
\[
 \left(\sum_{i=1}^J|b_{t_i}-b_{t_{i-1}}|^\rho\right)^{1/\rho}
 \le\sum_{i=1}^J\big(|b_{t_i}|+|b_{t_{i-1}}|\big)
 \le2\sum_{k\in I}|b_k|.
\]
Taking the supremum over all such increasing sequences
and using $\sup_{k\in I}|b_k|\le\sum_{k\in I}|b_k|$,
we obtain
\[
 \cV^\rho(b_k:k\in I)
 \le3\sum_{k\in I}|b_k|.
\]

Applying this inequality pointwise with
$b_k=E_{k,L}f(x)$ and $I=\{k\in\N:k\ge k_L\}$ gives
\[
 \cV^\rho(E_{k,L}f(x):k\ge k_L)
 \le3\sum_{k\ge k_L}|E_{k,L}f(x)|.
\]
Consequently, by Minkowski's inequality,
\eqref{shortcompare} and \eqref{shorttail}, we have
\begin{equation}\label{summableerrors}
 \begin{aligned}
 \|\cV^\rho(E_{k,L}f:k\ge k_L)\|_p
 &\le3\left\|\sum_{k\ge k_L}|E_{k,L}f|\right\|_p\\
 &\le3\sum_{k\ge k_L}\|E_{k,L}f\|_p\\
 &\le3\sum_{k\ge k_L}\|E_{k,L}\|_{p\to p}\|f\|_p\\
 &\lt\left(\sum_{k\ge k_L}L^CQ\tau^{-k}\right)\|f\|_p
 \lt_{A,\tau}L^{-A}\|f\|_p
 \end{aligned}
\end{equation}
for every $1\le p\le\infty$ and $A>0$.

Thus, by the triangle inequality for the variation norm,
we conclude that
\[
 \begin{aligned}
 \|\cV^\rho(\mathcal A_{k,L}f:k\ge k_L)\|_p
 &\le\|\cV^\rho((P_L\otimes W_{k,L})f:k\ge k_L)\|_p
 +C_{A,\tau}L^{-A}\|f\|_p.
 \end{aligned}
\]
It therefore remains to control the variation of the
operators $P_L\otimes W_{k,L}$. Since $P_L$ is independent
of $k$, we first establish variation estimates for the
convolution operators $W_{k,L}$ on $H_Q$.

\subsection{Variation on the subgroup}
In this subsection, we establish a general $\ell^2$ variation
estimate for convolution operators on $H_Q$.

\medskip
\noindent\textbf{A vector-valued estimate.}
Recall from \cite[Section~2.2, (2.6)]{IMMS}
that for every nonempty finite ordered set $I$,
\[
 \cV^\rho(b_i:i\in I)\lt
 \left(\sum_{i\in I}|b_i|^\rho\right)^{1/\rho}.
\]
We will estimate the right-hand side directly. Let $(U_i)_{i\in I}$ be a finite family of bounded linear operators on $L^2$.
We use the standard $TT^*$ consequence of Schur's test
\cite[Section~2, Theorem~I]{Schur} applied to the symmetric matrix
$(\|U_iU_j^*\|_{2\to2})_{i,j\in I}$. Together with
$\|\cdot\|_{\ell^p(I)}\le\|\cdot\|_{\ell^2(I)}$ for $2\le p<\infty$,
this gives
\begin{equation}\label{nsschur}
 \left\|\left(\sum_{i\in I}|U_i f|^p\right)^{1/p}\right\|_2^2
 \le\left(\max_{i\in I}\sum_{j\in I}\|U_iU_j^*\|_{2\to2}\right)
 \|f\|_2^2 .
\end{equation}
We use $p=\rho$ below and $p=2$ for the square function of
increments in the next subsection.

\begin{lemma}[Variation for kernels on the subgroup]\label{shortvar}
Fix $2<\rho<\infty$. Let $S\ge1$, $Q\in\Z_+$ and $a\in\N$.
For each $k\ge a$, let $U_k=T_{u_k}$
be convolution on $H_Q$, with respect to counting measure.
Suppose that $\|u_k\|_1\lt1$, that $u_k$ is supported in
$|x|_{G_0}\lt\tau^k$ and that
\begin{equation}\label{shiftassumption}
 \sum_{x\in H_Q}|u_k(xy)-u_k(x)|
 \lt S^C\tau^{-k}|y|_{G_0}\qquad(y\in H_Q).
\end{equation}
Here $C\ge0$ is fixed. The implicit constants may depend on
$\tau$ and $C$ but are uniform in $k,a,S,Q$.

\medskip
\noindent
{\rm (i)} Suppose that $S^{-c}\le B\le1$ and that for all $k\ge a$,
\[
 \sum_{x\in H_Q}u_k(x)=0,\qquad \|U_k\|_{2\to2}\lt B ,
\]
where $c$ is the exponent in \eqref{nssmall}. Then
\begin{equation}\label{shortzero}
 \|\cV^\rho(U_k f:k\ge a)\|_{\ell^2(H_Q)}
 \lt_{\rho,\tau} B(1+\log S)^{1/2}\|f\|_{\ell^2(H_Q)} .
\end{equation}

\noindent
{\rm (ii)} If each $u_k$ is a probability kernel, then
\eqref{shortzero} holds with $B=1$.

The bounds in both cases are uniform in $Q$ and $a$.
\end{lemma}

\begin{proof}
Fix an integer $b\ge a$. We use the dyadic averages $E_k$
from Section~\ref{sec:dyadic} to treat both cases simultaneously.
For $a\le k\le b$, set
\[
 \varepsilon:=\sum_{y\in H_Q}u_k(y)
 =\begin{cases}
 0&\text{in (i)},\\
 1&\text{in (ii)},
 \end{cases}
 \qquad R_k:=U_k-\varepsilon E_k.
\]

In case {\rm (i)}, we have $R_k=U_k$, so the hypothesis gives
\[
 \|R_k\|_{2\to2}=\|U_k\|_{2\to2}\lt B.
\]
In case {\rm (ii)}, take $B=1$. Since $u_k$ is a probability
kernel, Young's inequality \eqref{basicYoung} gives
$\|U_k\|_{2\to2}\le\|u_k\|_1=1$.
Recalling that $E_k$ is an orthogonal projection on
$\ell^2(H_Q)$, we obtain
\[
 \|R_k\|_{2\to2}
 =\|U_k-E_k\|_{2\to2}
 \le\|U_k\|_{2\to2}+\|E_k\|_{2\to2}
 \le2=2B.
\]
Thus, in both cases,
\[
 \|R_k\|_{2\to2}\lt B,\qquad \varepsilon\le B.
\]

Since $U_k=R_k+\varepsilon E_k$, the triangle inequality
for the variation norm and \eqref{dyadicvariation} give
\[
 \begin{aligned}
 \|\cV^\rho(U_kf:a\le k\le b)\|_2
 &\le\|\cV^\rho(R_kf:a\le k\le b)\|_2
   +\varepsilon\|\cV^\rho(E_kf:a\le k\le b)\|_2\\
 &\lt_\rho\|\cV^\rho(R_kf:a\le k\le b)\|_2+B\|f\|_2.
 \end{aligned}
\]
Since $S\ge1$, it therefore suffices to prove that
\[
 \|\cV^\rho(R_kf:a\le k\le b)\|_2
 \lt_{\rho,\tau}B(1+\log S)^{1/2}\|f\|_2
\]
uniformly in $b\ge a$.

\medskip
\noindent\emph{Step 1.}
Choose $M$ as in \eqref{dyadiclocal}, large enough that
$\supp u_k\subseteq\mathcal B_{M\tau^k}$. Since $\lambda_y g(x)=g(y^{-1}x)$,
\[
 R_k g=\sum_{y\in H_Q}u_k(y)(\lambda_y g-g)+\varepsilon(I-E_k)g.
\]
Thus $\|u_k\|_1\lt1$ and \eqref{dyadiclocal} give
\[
 \|R_k g\|_2\lt_\tau\sup_{y\in\mathcal B_{M\tau^k}}\|\lambda_y g-g\|_2 .
\]
We apply this to $g=R_l^*f$ for $k\le l$. By \eqref{opadjoint},
the change of variables $w=zy$ gives
\[
 U_l^*f(y^{-1}x)=\sum_w\overline{u_l(w)}f(wy^{-1}x)
               =\sum_z\overline{u_l(zy)}f(zx).
\]
For $|y|_{G_0}\le M\tau^k$, translation invariance and
\eqref{shiftassumption}, followed by \eqref{dyadicshift}, yield
\[
 \begin{aligned}
 \|(\lambda_y-I)R_l^* f\|_2
 &\le\left(\sum_z|u_l(zy)-u_l(z)|\right)\|f\|_2
       +\varepsilon\|(\lambda_y-I)E_l f\|_2\\
 &\lt_\tau\big(S^C\tau^{k-l}+\varepsilon\tau^{\alpha(k-l)}\big)\|f\|_2.
 \end{aligned}
\]
Since $0<\alpha\le1$ and $S\ge1$, taking the supremum in $y$,
using adjointness for $l<k$ and recalling $\|R_k\|_{2\to2}\lt B$, we get
\[
 \|R_kR_l^*\|_{2\to2}\lt_\tau\min\{B^2,S^C\tau^{-\alpha|k-l|}\}.
\]

\medskip
\noindent\emph{Step 2.}
For fixed $k$, each distance $d=|k-l|$ occurs at most twice.
Applying \cite[(2.6)]{IMMS} pointwise and \eqref{nsschur} with $p=\rho$, we obtain
\[
 \begin{aligned}
 \|\cV^\rho(R_k f:a\le k\le b)\|_2^2
 &\lt\left(\max_{a\le k\le b}\sum_{l=a}^b\|R_k R_l^*\|_{2\to2}\right)\|f\|_2^2\\
 &\lt_\tau\left(\sum_{d\ge0}\min\{B^2,S^C\tau^{-\alpha d}\}\right)\|f\|_2^2
 \lt_\tau (1+\log S)B^2\|f\|_2^2 .
 \end{aligned}
\]
The last bound follows with $\lambda=\tau^\alpha$ from the integral comparison
\begin{equation}\label{gapsum}
 \begin{aligned}
 \sum_{d\ge0}\min\{B^2,S^C\lambda^{-d}\}
 &\le B^2+\int_0^\infty\min\{B^2,S^C\lambda^{-x}\}\,dx\\
 &=B^2\left(1+\frac{1+\log(S^C/B^2)}{\log\lambda}\right)
 \lt_{\lambda,C,c}(1+\log S)B^2
 \end{aligned}
\end{equation}
for every $\lambda>1$. Here we used the substitution $u=S^C\lambda^{-x}/B^2$
and the bounds $1\le S^C/B^2\le S^{C+2c}$.
Finally, $U_k=R_k+\varepsilon E_k$ and $\varepsilon\le B$, so
\eqref{dyadicvariation} and the triangle inequality give
\[
 \|\cV^\rho(U_k f:a\le k\le b)\|_2
 \lt_{\rho,\tau}\big(B\sqrt{1+\log S}+\varepsilon\big)\|f\|_2
 \lt_{\rho,\tau} B\sqrt{1+\log S}\,\|f\|_2 .
\]
Letting $b\to\infty$ proves \eqref{shortzero} by monotone convergence,
since every finite increasing list of indices lies in some $[a,b]$.
\end{proof}

\subsection{Proof of the long variation estimate}

Recall from \eqref{shorttel} that
$D_{k,S}=\mathcal A_{k,2S}-\mathcal A_{k,S}$ for dyadic $S\ge1$.
By \eqref{nsfamily} and \eqref{nssmall},
\[
 D_{k,S}=0\quad(k<k_S),\qquad
 \sup_k\|D_{k,S}\|_{2\to2}\lt S^{-c}.
\]
For $k\ge k_{2S}$ both averages admit the approximation of
Lemma~\ref{shortfactor}. For $k_S\le k<k_{2S}$ we instead
estimate increments of $D_{k,S}$ and apply the variational
Rademacher--Menshov inequality. Keeping track of the lengths
of the intervals in this inequality will give \eqref{nsband}
with a single logarithmic factor.

\medskip
\noindent\emph{Step 1.}
Let $k\ge k_{2S}$ and set $Q=Q_{2S}$. As in
Section~\ref{shortproductsec}, this choice is allowed for
both $L=S$ and $L=2S$. We use the same coordinates
$J_Q\times H_Q$ for both operators. By \eqref{cellsummation},
the product $L^2$ norm is $Q^{-m/2}$ times the $\ell^2(G_0)$ norm,
so the factor cancels in operator estimates.

Recall that $E_{k,L}=\mathcal A_{k,L}-P_L\otimes W_{k,L}$.
By \eqref{shortcompare} and \eqref{shorttail} with $A=c$,
$$\sum_{k\ge k_{2S}}\|E_{k,L}\|_{2\to2}\lt_\tau S^{-c},$$
for $L=S,2S$. Hence
\begin{equation}\label{twotests}
 \begin{aligned}
 \|P_{2S}\otimes W_{k,2S}-P_S\otimes W_{k,S}\|_{2\to2}
 =\|D_{k,S}-E_{k,2S}+E_{k,S}\|_{2\to2}\lt_\tau S^{-c}.
 \end{aligned}
\end{equation}

Now, we claim that
\begin{equation}\label{shorttest}
 \|W_{k,2S}-W_{k,S}\|_{2\to2}
 +\|P_{2S}-P_S\|_{2\to2}\lt_\tau S^{-c}.
\end{equation}
For the first bound, test \eqref{twotests} on
$\one\otimes v$, where $v\in\ell^2(H_Q)$ and $\one$ is the
constant function on $J_Q$. Indeed, $\|\one\|_{L^2(J_Q)}=1$
and $P_L\one=\one$ by the row sums, so
\[
 (P_{2S}\otimes W_{k,2S}-P_S\otimes W_{k,S})(\one\otimes v)
 =\one\otimes(W_{k,2S}-W_{k,S})v .
\]

For the second bound, we would like to apply \eqref{twotests}
to $v\otimes\one$, where $v\in L^2(J_Q)$ and $\one$ is the
constant function on $H_Q$. Indeed, since both $w_{k,2S}$ and
$w_{k,S}$ are probability kernels, we have
\[
 W_{k,2S}\one=W_{k,S}\one=\one.
\]
However, since $H_Q$ is infinite, $\one\notin\ell^2(H_Q)$.
We therefore localize the constant function to a finite set,
as in Section~\ref{sec:calderon}.

To this end, set
\[
 \mathcal K:=\{0\}\cup
 \{y^{-1}:y\in\supp w_{k,2S}\cup\supp w_{k,S}\}.
\]
By the support estimates in Lemma~\ref{shortfactor},
$\mathcal K$ is finite. Since $H_Q$ is nilpotent and hence
amenable, the F\o lner criterion gives a finite nonempty
set $E\subseteq H_Q$ such that
\[
 |\mathcal K E|\le2|E|,
 \qquad \mathcal K E:=\{yh:y\in\mathcal K,\ h\in E\},
\] as in \eqref{g}.

We claim that, for every $h\in E$,
\[
 W_{k,2S}\one_{\mathcal K E}(h)
 =W_{k,S}\one_{\mathcal K E}(h)=1.
\]
Indeed, if $L=S,2S$ and $y\in\supp w_{k,L}$, then
$y^{-1}\in\mathcal K$, so $y^{-1}h\in\mathcal K E$
whenever $h\in E$. Recalling that $w_{k,L}$ has mass one,
we obtain
\[
 W_{k,L}\one_{\mathcal K E}(h)
 =\sum_{y\in H_Q}w_{k,L}(y)\one_{\mathcal K E}(y^{-1}h)
 =\sum_{y\in H_Q}w_{k,L}(y)=1.
\]

Now let $v\in L^2(J_Q)$ and set
\[
 f(b,h):=(v\otimes\one_{\mathcal K E})(b,h)
 =v(b)\one_{\mathcal K E}(h),
 \qquad (b,h)\in J_Q\times H_Q.
\]
By the definition of the tensor product, for $h\in E$
and $L=S,2S$, we have
\[
 (P_L\otimes W_{k,L})f(b,h)
 =(P_Lv)(b)\,W_{k,L}\one_{\mathcal K E}(h)
 =(P_Lv)(b).
\]
Consequently, for every $(b,h)\in J_Q\times E$,
\[
 \big[(P_{2S}\otimes W_{k,2S}-P_S\otimes W_{k,S})f\big](b,h)
 =((P_{2S}-P_S)v)(b).
\]

Recall that $J_Q$ is equipped with normalized counting
measure and $H_Q$ with counting measure. Thus
\[
 \|f\|_2^2
 =\frac1{Q^m}\sum_{b\in J_Q}\sum_{h\in H_Q}
 |v(b)|^2\one_{\mathcal K E}(h)
 =|\mathcal K E|\,\|v\|_{L^2(J_Q)}^2.
\]
Restricting the output to $J_Q\times E$ and applying
\eqref{twotests}, we therefore obtain
\[
 \begin{aligned}
 |E|\,\|(P_{2S}-P_S)v\|_{L^2(J_Q)}^2
 &=\frac1{Q^m}\sum_{b\in J_Q}\sum_{h\in E}
       |((P_{2S}-P_S)v)(b)|^2\\
 &\le\|(P_{2S}\otimes W_{k,2S}-P_S\otimes W_{k,S})f\|_2^2\\
 &\lt_\tau S^{-2c}\|f\|_2^2\\
 &=S^{-2c}|\mathcal K E|\,\|v\|_{L^2(J_Q)}^2\\
 &\le2S^{-2c}|E|\,\|v\|_{L^2(J_Q)}^2.
 \end{aligned}
\]
Dividing by $|E|$ and taking square roots gives
\[
 \|(P_{2S}-P_S)v\|_{L^2(J_Q)}
 \lt_\tau S^{-c}\|v\|_{L^2(J_Q)}.
\]
Together with the first bound, this proves \eqref{shorttest}.

\medskip
\noindent\emph{Step 2.}
For $k\ge k_{2S}$, adding and subtracting $P_S\otimes W_{k,2S}$ gives
\[
 D_{k,S}
 =(P_{2S}-P_S)\otimes W_{k,2S}
  +P_S\otimes(W_{k,2S}-W_{k,S})+E_{k,2S}-E_{k,S}.
\]
In each product $P\otimes U_k$ the matrix $P$ is independent
of $k$. As in the proof of \cite[Lemma~6.6]{IMMS}, we apply
the finite operator first. In our product coordinates, setting
$g(b,h):=(P f(\cdot,h))(b)$ gives
\[
 (P\otimes U_k)f(b,h)=(U_k(g(b,\cdot)))(h),\qquad
 \|g\|_2^2=\sum_h\|P f(\cdot,h)\|_{L^2(J_Q)}^2
 \le\|P\|_{2\to2}^2\|f\|_2^2.
\]
Thus, whenever Lemma~\ref{shortvar} applies to $U_k$ with
$a=k_{2S}$ and parameter $B$, applying \eqref{shortzero}
for each $b$ and averaging in $b$ yields
\[
 \begin{aligned}
 &\|\cV^\rho((P\otimes U_k)f:k\ge k_{2S})\|_2^2\\
 &\quad=\frac1{Q^m}\sum_{b\in J_Q}
 \|\cV^\rho(U_k(g(b,\cdot)):k\ge k_{2S})\|_{\ell^2(H_Q)}^2\\
 &\quad\lt_{\rho,\tau} B^2(1+\log S)\|P\|_{2\to2}^2\|f\|_2^2 .
 \end{aligned}
\]
Lemma~\ref{shortfactor} gives the required support and
translation estimates for both kernels, hence also for their
difference, since $(2S)^C=2^CS^C$.

For the first product, $w_{k,2S}$ has mass one and is
nonnegative. We use Lemma~\ref{shortvar}\,{\rm (ii)} with
$B=1$ and $\|P_{2S}-P_S\|_{2\to2}\lt_\tau S^{-c}$.
For the second, $w_{k,2S}-w_{k,S}$ has mass zero and
$\ell^1$ norm at most two. By \eqref{shorttest} we may use
Lemma~\ref{shortvar}\,{\rm (i)} with $B=S^{-c}$, and
$\|P_S\|_{2\to2}\le1$. Thus $B\|P\|_{2\to2}\lt_\tau S^{-c}$
in both cases. Including the two errors by \eqref{summableerrors}
with $A=c$ gives
\[
 \|\cV^\rho(D_{k,S}f:k\ge k_{2S})\|_2
 \lt_{\rho,\tau}(1+\log S)^{1/2}S^{-c}\|f\|_2 .
\]

\medskip
\noindent\emph{Step 3.}
In the remaining range $k_S\le i<k_{2S}$, \eqref{nsfamily} gives
\[
 D_{i,S}=M_i-\mathcal A_{i,S}
        =(I-T_{p_{\tau^i/S}^{Q_S}})M_i .
\]
For $k_S\le a<b\le l<j<k_{2S}$, we claim that
\begin{equation}\label{shortcross}
 \|(D_{b,S}-D_{a,S})(D_{j,S}-D_{l,S})^*\|_{2\to2}
 \lt \min\{S^{-2c},\tau^{-\gamma(l-b)}\},
 \qquad \gamma:=\frac{\min\{1/4,c_0\}}{2r+3}.
\end{equation}
The first bound follows from $\sup_i\|D_{i,S}\|_{2\to2}\lt S^{-c}$.
For the second, let $K$ be the kernel of the earlier increment,
\[
 T_K=D_{b,S}-D_{a,S}
    =(M_b-M_a)-(\mathcal A_{b,S}-\mathcal A_{a,S}).
\]
Proposition~\ref{prop:positive-approximation} gives
$\|K\|_1\lt1$ and $|x|_{G_0}\lt\tau^b$ on its support. By
\eqref{nsmassM} and \eqref{nsperiodic}, for every $q\ge1$,
\[
 \sum_{z\in J_q}\left|\sum_{y\equiv z\ (q)}K(y)\right|
 \lt q(1+SQ_S)\tau^{-a}\lt q\tau^{-3a/4},
\]
since $SQ_S\le 2S Q_{2S}\le\tau^{k_S/4}\le\tau^{a/4}$ by
\eqref{y6}. Thus \eqref{nsres} holds with $\delta=\tau^{-3a/4}$.

On the other hand, we have
\[
 \begin{aligned}
 (D_{b,S}-D_{a,S})(D_{j,S}-D_{l,S})^*
 &=T_K(D_{j,S}-D_{l,S})^*\\
 &=T_KM_j^*(I-T_{p_{\tau^j/S}^{Q_S}})^*
   -T_KM_l^*(I-T_{p_{\tau^l/S}^{Q_S}})^*.
 \end{aligned}
\]
Since each $p_{\tau^i/S}^{Q_S}$ is a probability kernel,
Young's inequality \eqref{basicYoung} gives
\[
 \|(I-T_{p_{\tau^i/S}^{Q_S}})^*\|_{2\to2}
 =\|I-T_{p_{\tau^i/S}^{Q_S}}\|_{2\to2}
 \le 1+\|p_{\tau^i/S}^{Q_S}\|_1=2.
\]
It follows that
\[
 \begin{aligned}
 \|(D_{b,S}-D_{a,S})(D_{j,S}-D_{l,S})^*\|_{2\to2}
 &\le\sum_{i\in\{l,j\}}\|T_KM_i^*\|_{2\to2}
       \|(I-T_{p_{\tau^i/S}^{Q_S}})^*\|_{2\to2}\\
 &\lesssim\sum_{i\in\{l,j\}}\|T_KM_i^*\|_{2\to2}.
 \end{aligned}
\]
Thus it suffices to estimate $\|T_KM_i^*\|_{2\to2}$
for $i\in\{l,j\}$.

To this end, recall that we have verified
$\|K\|_1\lt1$, that $K$ is supported in
$|x|_{G_0}\lt\tau^b$, and that \eqref{nsres} holds
with $\delta=\tau^{-3a/4}$.
We may therefore apply Lemma~\ref{nsproduct} with
\[
 h=1,\qquad T_1=M_i^*=(M_{\tau^i}^\chi)^*,\qquad
 t=\tau^b,\qquad N=\tau^l,\qquad N_1=\tau^i.
\]
Indeed, since $b\le l\le i$, we have
$1\le t\le N\le N_1$, as required.
Recall also that for $h=1$, \eqref{nsprodineq}
directly gives an operator norm estimate. Hence
\[
 \begin{aligned}
 \|T_KM_i^*\|_{2\to2}
 &\lt\left(\delta+\frac{t}{N}+N^{-c_0}\right)^{1/(2r+3)}\\
 &=\left(\tau^{-3a/4}+\tau^{-(l-b)}
                +\tau^{-c_0l}\right)^{1/(2r+3)}.
 \end{aligned}
\]

We now express all three terms in terms of the separation
$l-b$ between the two increments.
Recall from \eqref{y6} that $k_S=C_\tau S^2$, so
$k_{2S}=4k_S$. Since $k_S\le a<b\le l<j<k_{2S}$,
we have
\[
 l-b\le k_{2S}-k_S=3k_S\le3a,\qquad l-b\le l.
\]
In particular,
\[
 \tau^{-3a/4}\le\tau^{-(l-b)/4},\qquad
 \tau^{-c_0l}\le\tau^{-c_0(l-b)}.
\]
Consequently,
\[
 \begin{aligned}
 \|T_KM_i^*\|_{2\to2}
 &\lt\left(\tau^{-(l-b)/4}+\tau^{-(l-b)}
                   +\tau^{-c_0(l-b)}\right)^{1/(2r+3)}\\
 &\lt\tau^{-\frac{\min\{1/4,c_0\}}{2r+3}(l-b)}
 =\tau^{-\gamma(l-b)},
 \end{aligned}
\]
where $\gamma=\min\{1/4,c_0\}/(2r+3)$ as in
\eqref{shortcross}. Substituting this estimate into the
preceding bound for the product of the two increments gives
\[
 \begin{aligned}
 \|(D_{b,S}-D_{a,S})(D_{j,S}-D_{l,S})^*\|_{2\to2}
 &\le2\sum_{i\in\{l,j\}}\|T_KM_i^*\|_{2\to2}\\
 &\lt\tau^{-\gamma(l-b)}.
 \end{aligned}
\]
Therefore, we obtain  \eqref{shortcross}.

\medskip
\noindent\emph{Step 4.}
We now apply the Rademacher--Menshov inequality
\eqref{RM} to the sequence $z_k=D_{k,S}f(x)$ for fixed
$x\in G_0$, with $u=k_S$ and $v=k_{2S}-1$.
Write
\[
 J:=\lfloor\log_2(k_{2S}-k_S-1)\rfloor,\qquad
 \mathcal I_s:=\mathcal I_s(k_S,k_{2S}-1),\qquad
 U_I:=D_{b,S}-D_{a,S}\quad\text{for }I=[a,b)\in\mathcal I_s.
\]
For each fixed $s$, we argue as in the proof of
Lemma~\ref{shortvar}. Since the intervals in $\mathcal I_s$
are disjoint and have length $2^s$, for each $I\in\mathcal I_s$
there are at most two other intervals at distance $h2^s$
from $I$ for each integer $h\ge0$.
Thus, by \eqref{shortcross}, adjointness and
$\|U_I\|_{2\to2}\lt S^{-c}$, we obtain
\[
 \begin{aligned}
 \max_{I\in\mathcal I_s}
 \sum_{I'\in\mathcal I_s}\|U_I U_{I'}^*\|_{2\to2}
 &\lt\sum_{h\ge0}\min\{S^{-2c},\tau^{-\gamma h2^s}\}\\
 &\le S^{-2c}\left(1+\frac{1+2c\log S}
                              {\gamma 2^s\log\tau}\right)
 \lt_\tau S^{-2c}(1+2^{-s}\log S),
 \end{aligned}
\]
where we applied the integral comparison in \eqref{gapsum}
with $B=S^{-c}$, $C=0$ and $\lambda=\tau^{\gamma 2^s}$.
Consequently, \eqref{nsschur} with $p=2$ gives
\begin{equation}\label{equalintervals}
 \left\|\left(\sum_{I\in\mathcal I_s}|U_I f|^2\right)^{1/2}\right\|_2
 \lt_\tau S^{-c}\big(1+2^{-s/2}\sqrt{\log S}\big)\|f\|_2 .
\end{equation}
The estimate is immediate if $\mathcal I_s$ is empty.

Returning to the Rademacher--Menshov inequality above,
we take the $\ell^2(G_0)$ norm and apply the triangle
inequality together with \eqref{equalintervals} to obtain
\[
 \begin{aligned}
 \|V^\rho(D_{k,S}f:k_S\le k<k_{2S})\|_2
 &\le\sqrt2\sum_{s=0}^J
 \left\|\left(\sum_{I\in\mathcal I_s}|U_I f|^2\right)^{1/2}
 \right\|_2\\
 &\lt_\tau S^{-c}\left(J+1+\sqrt{\log S}
                    \sum_{s=0}^J2^{-s/2}\right)\|f\|_2\\
 &\lt_\tau S^{-c}(1+\log S)\|f\|_2 .
 \end{aligned}
\]
Finally, by the definition of variation,
\[
 \sup_{k_S\le k<k_{2S}}|D_{k,S}f|
 \le |D_{k_S,S}f|+V^\rho(D_{k,S}f:k_S\le k<k_{2S}).
\]
Since $\|D_{k_S,S}\|_{2\to2}\lt S^{-c}$ by \eqref{nssmall},
it follows from \eqref{inhomogeneousvariation} that
\[
 \|\cV^\rho(D_{k,S}f:k_S\le k<k_{2S})\|_2
 \lt_\tau S^{-c}(1+\log S)\|f\|_2 .
\]

\medskip
\noindent\emph{Step 5.}
For two consecutive disjoint intervals $I_1,I_2$ of integers,
\cite[(2.2)]{MST} gives
\[
 \cV^\rho(b_k:k\in I_1\cup I_2)
 \lt\cV^\rho(b_k:k\in I_1)+\cV^\rho(b_k:k\in I_2).
\]
Indeed, the extra term in the cited seminorm inequality is at
most twice the supremum on the union, which is controlled by
the two suprema on the right. Splitting at $k_S$ and $k_{2S}$
and using $D_{k,S}=0$ for $k<k_S$, Steps~2 and~4 give
\[
 \|\cV^\rho(D_{k,S}f:k\ge0)\|_2
 \lt_{\rho,\tau} (1+\log S)S^{-c}\|f\|_2 .
\]
This proves \eqref{nsband}.

For the initial term $\mathcal A_{k,1}$ in \eqref{shorttel},
take $L=Q=1$ in Lemma~\ref{shortfactor}. Then $J_1$ is a
singleton and $P_1=(1)$, so $\mathcal A_{k,1}=W_{k,1}+E_{k,1}$
for $k\ge k_1$. By Lemma~\ref{shortvar}\,{\rm (ii)} with $S=1$
and \eqref{summableerrors}, the variation norm on this range
is bounded in $\ell^2$ by $C_{\rho,\tau}\|f\|_2$. For $k<k_1$
we have $\mathcal A_{k,1}=M_k$, and the finite initial range
contributes at most $3\sum_{k<k_1}\|M_k f\|_2\lt_\tau\|f\|_2$
by the bounded kernel masses. The same splitting inequality
therefore controls $\mathcal A_{k,1}$ on all scales.

Finally, on $0\le k\le R$ only terms with $k_S\le R$ contribute
to the sum in \eqref{shorttel}. By the triangle inequality,
\[
 \begin{aligned}
 \|\cV^\rho(M_k f:0\le k\le R)\|_2
 &\le \|\cV^\rho(\mathcal A_{k,1}f:k\ge0)\|_2
 +\sum_{\substack{S\ {\rm dyadic}\\ k_S\le R}}
       \|\cV^\rho(D_{k,S}f:k\ge0)\|_2\\
 &\lt_{\rho,\tau}
 \left(1+\sum_{\nu\ge0}(1+\nu)2^{-c\nu}\right)\|f\|_2
 \lt_{\rho,\tau}\|f\|_2 .
 \end{aligned}
\]
Here $S=2^\nu$ and $c>0$. Every finite list of indices lies in
$[0,R]$ for some $R$, so monotone convergence as $R\to\infty$
gives \eqref{varL2}.

\section{Maximal and variational estimates for general exponents}
\label{sec:maximal}

Recall from \eqref{shorttel} that
\[
 M_k=\mathcal A_{k,1}+\sum_{\nu\ge0}D_{k,2^\nu},
 \qquad D_{k,S}=\mathcal A_{k,2S}-\mathcal A_{k,S}.
\]
Section~\ref{sec:variational} gives decay in $S$ for the
$\ell^2$ variation of $D_{k,S}$. We will combine this with
the following maximal estimate for every dyadic $S\ge1$,
\begin{equation}\label{nsweakgoal}
 \left\|\sup_{k\ge0}|\mathcal A_{k,S}f|\right\|_p
 \lt_{p,\tau}(1+\log S)^{1/p}\|f\|_p,
 \qquad 1<p<\infty .
\end{equation}
The key is to interpolate each term of \eqref{shorttel}
before summing in $S$. By including one value of the average
in the vector of increments, we obtain the geometric maximal
and variational bounds together.

\subsection{One adjoint moment estimate for all scales}

We use the positivity argument of Bourgain \cite[Lemma~7.32]{Bourgain} and
Ionescu, Magyar, Mirek and Szarek
\cite[Section~9.2]{IMMS}.
We estimate the $n$th moment of a single sum of adjoint
averages. For each index $i$ we keep the terms with
$i\le j<i+u$ together and use cancellation only for $j\ge i+u$.
This avoids partitioning the indices into residue classes modulo $u$.

\medskip
\noindent\emph{Step 1.}
Fix $S$ and put $Q=Q_S$. By \eqref{nsfamily} and
Lemma~\ref{shortfactor}, we may work with the operators
\begin{equation}\label{positivefamily}
 T_i=
 \begin{cases}
 M_i,&0\le i<k_S,\\
 P_S\otimes W_{i,S},&i\ge k_S .
 \end{cases}
\end{equation}
Indeed, $\mathcal A_{i,S}-T_i$ vanishes for $i<k_S$ and
equals $E_{i,S}$ otherwise. Thus \eqref{summableerrors} gives
\[
 \left\|\sup_{i\ge0}|(\mathcal A_{i,S}-T_i)f|\right\|_p
 \le\sum_{i\ge k_S}\|E_{i,S}f\|_p\lt_\tau S^{-1}\|f\|_p.
\]
In the second range we write $x=bh$ with $(b,h)\in J_Q\times H_Q$
as in Section~\ref{shortproductsec}. Counting measure on $G_0$
is $Q^m$ times the product measure by \eqref{cellsummation},
so the adjoint is $P_S^*\otimes W_{i,S}^*$ in these coordinates.
Both factors have nonnegative matrices with row and column
sums one, by \eqref{shortweight} and \eqref{shortW}.
For $M_i$ both sums equal
$\tau^{-i}\sum_n\chi(n/\tau^i)\le5\|\chi\|_\infty$.
Consequently $T_i$ and $T_i^*$ are positive and uniformly
bounded on $\ell^1$ and $\ell^\infty$.

Fix an integer $n\ge2$ and set
\[
 p_0=\frac n{n-1},\qquad
 u=\left\lceil C_{n,\tau}\log(2S)\right\rceil ,
\]
where $C_{n,\tau}>0$ will be chosen below. For every nonempty
finite set $I\subset\N$ and $\lambda>0$ we claim that
\begin{equation}\label{classweak}
 \left|\left\{x:\max_{i\in I}|T_i f(x)|>\lambda\right\}\right|
 \lt_{n,\tau} u\,\lambda^{-p_0}\|f\|_{p_0}^{p_0}.
\end{equation}
Here and below $|E|$ denotes the number of points of $E$.

\medskip
\noindent\emph{Step 2.}
By positivity we may replace $f$ by $|f|$. First assume that
$f\ge0$ is finitely supported. Partition the level set $E$ in
\eqref{classweak} into sets $E_i$ by assigning each point to the
least index attaining the maximum. Each $T_i$ sends finitely supported
functions to finitely supported functions, so $E$ is finite. Assume $|E|>0$ and put
\[
 g_i=T_i^*\one_{E_i},\qquad g=\sum_{i\in I}g_i .
\]
The bounds in Step~1 and the disjointness of the $E_i$ give
\begin{equation}\label{momentduality}
 0\le g_i\lt1,\qquad \|g\|_1\lt |E|,\qquad
 \lambda|E|\le\sum_i\langle T_i f,\one_{E_i}\rangle
 =\langle f,g\rangle\le\|f\|_{p_0}\|g\|_n.
\end{equation}
We will show that $\|g\|_n^n\lt_{n,\tau}u^{n-1}|E|$.

Divide $I$ into the three sets
\[
 I_0=\{i\in I:i<u\},\qquad
 I_-=\{i\in I:u\le i<k_S\},\qquad
 I_+=\{i\in I:i\ge\max(u,k_S)\}.
\]
Empty sets are allowed. For $i$ in any one of these sets $J$, define
\[
 v_i=\sum_{\substack{j\in J\\j\ge i+u}}g_j .
\]
For $i\in I_0$ we have $v_i=0$. Expanding the $n$th power
and choosing a position where the smallest index occurs gives
\[
 \left(\sum_{i\in J}g_i\right)^n
 \le n\sum_{i\in J}g_i
       \left(\sum_{\substack{j\in J\\j\ge i}}g_j\right)^{n-1}.
\]
Ties can only increase the right-hand side. Since $0\le g_j\le C$, we have
\[
 \sum_{\substack{j\in J\\j\ge i}}g_j
 =\sum_{\substack{j\in J\\i\le j<i+u}}g_j+v_i\le Cu+v_i .
\]
Since $I=I_0\sqcup I_-\sqcup I_+$, convexity of
$t\mapsto t^n$ on $[0,\infty)$ gives
\[
 g^n
 =\left(\sum_{\sigma\in\{0,-,+\}}
       \sum_{i\in I_\sigma}g_i\right)^n
 \le 3^{n-1}\sum_{\sigma\in\{0,-,+\}}
       \left(\sum_{i\in I_\sigma}g_i\right)^n.
\]
Applying the preceding estimates to each of the three
sets, using $(Cu+v_i)^{n-1}\lt_n u^{n-1}+v_i^{n-1}$
and recalling that $v_i=0$ for $i\in I_0$, we obtain
\begin{equation}\label{shortmoment}
 \begin{aligned}
 \|g\|_n^n
 &\lt_n u^{n-1}\|g\|_1+
            \sum_{i\in I_-\cup I_+}\langle g_i,v_i^{n-1}\rangle\\
 &\lt_n u^{n-1}|E|+
     \sum_{i\in I_-\cup I_+}\langle\one_{E_i},T_i(v_i^{n-1})\rangle .
 \end{aligned}
\end{equation}

\medskip
\noindent\emph{Step 3.}
We first estimate the contribution from $I_-$ in
\eqref{shortmoment}. Recall that for every $i\in I_-$,
we have $u\le i<k_S$ and hence $T_i=M_i$ by
\eqref{positivefamily}. Since $0\le v_i\le g$, we have
\[
 \sum_{i\in I_-}\langle\one_{E_i},M_u(v_i^{n-1})\rangle
 \le\langle\one_E,M_u(g^{n-1})\rangle .
\]
To estimate the error, the kernel $K$ of $M_i-M_u$ satisfies
\[
 \|K\|_1\lt1,\quad |x|_{G_0}\lt\tau^i\quad(x\in\supp K),\quad
 \sum_{z\in J_q}\left|\sum_{y\equiv z\ (q)}K(y)\right|\lt q\tau^{-u}
 \quad(q\in\Z_+).
\]
Indeed, $i\ge u$, the support bound follows from
\eqref{curvedilation}, and the last estimate is \eqref{nsmassM}
with $a=u$ and $b=i$.

Recall that $g_j=M_j^*\one_{E_j}$ on $I_-$. Thus
\[
 v_i^{n-1}
 =\sum_{\substack{j_1,\ldots,j_{n-1}\in I_-\\
                  j_1,\ldots,j_{n-1}\ge i+u}}
     \prod_{\nu=1}^{n-1}M_{j_\nu}^*\one_{E_{j_\nu}} .
\]
For each tuple, including repetitions, the scales are at least
$\tau^{i+u}$ and the indicators have $\ell^\infty$ norm at most
one and $\ell^2$ norm at most $|E|^{1/2}$. Apply
Lemma~\ref{nsproduct} with $h=n-1$, $t=\tau^i$, $N=\tau^{i+u}$
and $\delta=\tau^{-u}$. Since $t/N=\tau^{-u}$,
\eqref{nsprodineq} gives
\[
 \begin{aligned}
 \left\|(M_i-M_u)
    \left(\prod_{\nu=1}^{n-1}M_{j_\nu}^*\one_{E_{j_\nu}}\right)\right\|_2
 &\lt_n |E|^{1/2}
       \big(2\tau^{-u}+\tau^{-c_0(i+u)}\big)^{(2r+3)^{-(n-1)}}\\
 &\lt_n |E|^{1/2}\tau^{-\gamma_n u},
 \qquad \gamma_n=\frac{\min\{1,c_0\}}{(2r+3)^{n-1}} .
 \end{aligned}
\]
Pairing with $\one_{E_i}$ costs at most $|E|^{1/2}$ by
Cauchy--Schwarz. There are at most $k_S^n$ choices for
$i,j_1,\ldots,j_{n-1}$ together. Hence
\[
 \sum_{i\in I_-}
 \left|\langle\one_{E_i},(M_i-M_u)(v_i^{n-1})\rangle\right|
 \lt_n |E|\, k_S^n\tau^{-\gamma_n u}\lt_{n,\tau}|E|
\]
provided $\gamma_n C_{n,\tau}\log\tau\ge2n$, since
$k_S=C_\tau S^2$ and $\tau^{-\gamma_n u}
\le(2S)^{-\gamma_n C_{n,\tau}\log\tau}$.

\medskip
\noindent\emph{Step 4.}
Write $\mathcal P=P_S\otimes\mathrm{Id}$, so that
$(\mathcal P f)(b,h)=\sum_{b'}P_S(b,b')f(b',h)$.
For $j\in I_+$, set $e_j=\mathcal P^*\one_{E_j}$.
The column sums of $P_S$ give $0\le e_j\le1$.
By \eqref{positivefamily}, $T_j^*=(\mathrm{Id}\otimes W_{j,S}^*)\mathcal P^*$. Putting
$z=yh$ gives
\[
 g_j(b,h)=\sum_{y\in H_Q}w_{j,S}(y)e_j(b,yh)
         =\sum_{z\in H_Q}w_{j,S}(zh^{-1})e_j(b,z).
\]
For $y\in\supp w_{i,S}$, Lemma~\ref{shortfactor} gives $|y|_{G_0}\lt\tau^i$.
Since $(y^{-1}h)^{-1}=h^{-1}y$, \eqref{shortshift} gives
\[
 \begin{aligned}
 |g_j(b,y^{-1}h)-g_j(b,h)|
 &\le\sum_{z\in H_Q}|w_{j,S}(zh^{-1}y)-w_{j,S}(zh^{-1})|\\
 &\lt S^C\tau^{-j}|y|_{G_0}\lt S^C\tau^{i-j}.
 \end{aligned}
\]
Summing before taking the power $n-1$ gives
\[
 |v_i(b,y^{-1}h)-v_i(b,h)|
 \lt S^C\sum_{j\ge i+u}\tau^{i-j}
 =\frac{S^C\tau^{-u}}{1-\tau^{-1}}\lt_\tau1 .
\]
Both this estimate and Step~3 hold if
$C_{n,\tau}\log\tau\ge\max\{C,2n/\gamma_n\}$.
Thus $v_i(b',y^{-1}h)\le g(b',h)+C'_\tau$ on the support
of $w_{i,S}$. Since this kernel has mass one and each row of
$P_S$ sums to one,
\[
 \begin{aligned}
 T_i(v_i^{n-1})(b,h)
 &=\sum_{b'}P_S(b,b')\sum_y w_{i,S}(y)v_i(b',y^{-1}h)^{n-1}\\
 &\lt_{n,\tau}1+\mathcal P(g^{n-1})(b,h).
 \end{aligned}
\]
This bound is independent of the number of indices in $I_+$.

\medskip
\noindent\emph{Step 5.}
Recall from \eqref{shortmoment} that
\[
 \begin{aligned}
 \|g\|_n^n
 \lt_n u^{n-1}|E|
 +\sum_{i\in I_-}
   \langle\one_{E_i},M_i(v_i^{n-1})\rangle
 +\sum_{i\in I_+}
   \langle\one_{E_i},T_i(v_i^{n-1})\rangle .
 \end{aligned}
\]
We estimate the two sums separately, with the following properties:
 $0\le v_i\le g$ and $\sum_{i\in I}\one_{E_i}=\one_E. $
For $i\in I_-$, writing $M_i=M_u+(M_i-M_u)$ and using
the error estimate obtained in Step~3, we have
\[
 \begin{aligned}
 \sum_{i\in I_-}
 \langle\one_{E_i},M_i(v_i^{n-1})\rangle
 &\le
 \sum_{i\in I_-}
 \langle\one_{E_i},M_u(g^{n-1})\rangle
 +\sum_{i\in I_-}
 \left|\langle\one_{E_i},
 (M_i-M_u)(v_i^{n-1})\rangle\right|\\
 &\lt_{n,\tau}
 \langle\one_E,M_u(g^{n-1})\rangle+|E|,
 \end{aligned}
\]
where we used the positivity of $M_u$.

For $i\in I_+$, recall from Step~4 that
\[
 T_i(v_i^{n-1})
 \lt_{n,\tau}1+\mathcal P(g^{n-1}).
\]
Consequently,
\[
 \begin{aligned}
 \sum_{i\in I_+}
 \langle\one_{E_i},T_i(v_i^{n-1})\rangle
 \lt_{n,\tau}
 \sum_{i\in I_+}
 \langle\one_{E_i},1+\mathcal P(g^{n-1})\rangle
 \le |E|+
 \langle\one_E,\mathcal P(g^{n-1})\rangle .
 \end{aligned}
\]
Combining these two estimates with \eqref{shortmoment}
and using $u\ge1$, we obtain
\[
 \|g\|_n^n
 \lt_{n,\tau}
 u^{n-1}|E|
 +\langle\one_E,(M_u+\mathcal P)(g^{n-1})\rangle .
\]

Recall that $p_0=n/(n-1)$, so that
\[
 \frac1n+\frac1{p_0}=1,
 \qquad (n-1)p_0=n.
\]
By Young's convolution inequality \eqref{basicYoung}
and the uniform bound on the mass of $G_{\tau^u}^\chi$,
\[
 \|M_u(g^{n-1})\|_{p_0}
 \le\|G_{\tau^u}^\chi\|_1\|g^{n-1}\|_{p_0}
 \lt\|g^{n-1}\|_{p_0}.
\]
Moreover, since $\mathcal P=P_S\otimes\mathrm{Id}$,
the $L^{p_0}(J_Q)$ contraction of $P_S$ established in
Section~\ref{shortproductsec}, applied for each fixed
$h\in H_Q$, gives
\[
 \|\mathcal P(g^{n-1})\|_{p_0}
 \le\|g^{n-1}\|_{p_0}.
\]
Hence H\"older's inequality yields
\[
 \begin{aligned}
 \langle\one_E,(M_u+\mathcal P)(g^{n-1})\rangle
 &\le
 \|\one_E\|_n
 \big(
 \|M_u(g^{n-1})\|_{p_0}
 +\|\mathcal P(g^{n-1})\|_{p_0}
 \big)\\
 &\lt |E|^{1/n}\|g^{n-1}\|_{p_0}
 =|E|^{1/n}\|g\|_n^{n-1}.
 \end{aligned}
\]
We have therefore proved that, for some constant $C$
depending only on $n,\tau$ and the fixed parameters,
\[
 \|g\|_n^n
 \le C u^{n-1}|E|
    +C|E|^{1/n}\|g\|_n^{n-1}.
\]
Applying Young's inequality for products with conjugate
exponents $p_0$ and $n$, we obtain
\[
 C|E|^{1/n}\|g\|_n^{n-1}
 \le \frac12\|g\|_n^{(n-1)p_0}
      +C_{n,\tau}'|E|
 =\frac12\|g\|_n^n+C_{n,\tau}'|E|.
\]
Absorbing the first term into the left-hand side and
using $u\ge1$ gives the desired moment estimate
\[
 \|g\|_n^n\lt_{n,\tau}u^{n-1}|E|.
\]

Returning to \eqref{momentduality}, we conclude that
\[
 \begin{aligned}
 \lambda|E|
 &\le\|f\|_{p_0}\|g\|_n\\
 &\lt_{n,\tau}
 \|f\|_{p_0}\,u^{(n-1)/n}|E|^{1/n}\\
 &=\|f\|_{p_0}\,u^{1/p_0}|E|^{1/n}.
 \end{aligned}
\]
Dividing by $|E|^{1/n}$ and raising both sides to
the power $p_0$, we obtain
\[
 |E|\lt_{n,\tau}
 u\,\lambda^{-p_0}\|f\|_{p_0}^{p_0},
\]
which proves \eqref{classweak}. By positivity and monotone
convergence, truncating $|f|$ to increasing finite subsets
of $G_0$ extends this estimate to every
$f\in\ell^{p_0}(G_0)$.

Finally, given $1<p<\infty$, choose $n$ sufficiently large
that $p_0<p$. By \eqref{classweak} and Step~1, the sublinear
operator $f\mapsto\max_{i\in I}|T_i f|$ has weak
$(p_0,p_0)$ norm $O_{n,\tau}(u^{1/p_0})$ and uniformly
bounded $\ell^\infty$ operator norm.
The Marcinkiewicz interpolation theorem therefore gives
\[
 \left\|\max_{i\in I}|T_i f|\right\|_p
 \lt_{p,\tau}
 (u^{1/p_0})^{p_0/p}\|f\|_p
 =u^{1/p}\|f\|_p .
\]
Letting $I$ increase to $\N$ and recalling the approximation
error from Step~1, we obtain
\[
 \begin{aligned}
 \left\|\sup_{i\ge0}|\mathcal A_{i,S}f|\right\|_p
 &\le
 \left\|\sup_{i\ge0}|T_i f|\right\|_p
 +\left\|\sup_{i\ge0}|(\mathcal A_{i,S}-T_i)f|\right\|_p\\
 &\lt_{p,\tau}
 (u^{1/p}+S^{-1})\|f\|_p\\
 &\lt_{p,\tau}
 (1+\log S)^{1/p}\|f\|_p,
 \end{aligned}
\]
where the last inequality follows from
$u=\lceil C_{n,\tau}\log(2S)\rceil$ and $S\ge1$.
This proves \eqref{nsweakgoal}.

\subsection{Interpolating the averages and their increments together}

Recall from \eqref{shorttel} that
\[
 M_k=\mathcal A_{k,1}+\sum_{S=1,2,4,\ldots}D_{k,S},
 \qquad D_{k,S}=\mathcal A_{k,2S}-\mathcal A_{k,S}.
\]
The maximal estimate \eqref{nsweakgoal} holds throughout the
desired range of $p$, but its bound grows with $S$. The variation
estimate \eqref{nsband} gives decay in $S$ on $\ell^2(G_0)$.
We interpolate these estimates for each $S$ before summing.

\medskip
\noindent\emph{Step 1.}
Fix a dyadic $S\ge1$ and put $B_k=D_{k,S}$. We also allow
$B_k=\mathcal A_{k,1}$, in which case we set $S=1$.
For $1<p_1<\infty$ and $2<\rho_0<\infty$ we have
\[
 \begin{aligned}
 \left\|\sup_{k\ge0}|B_k f|\right\|_{p_1}
 &\lt_{p_1,\tau}(1+\log S)^{1/p_1}\|f\|_{p_1},\\
 \|\cV^{\rho_0}(B_k f:k\ge0)\|_2
 &\lt_{\rho_0,\tau}(1+\log S)S^{-c}\|f\|_2,
 \end{aligned}
\]
where $c=\min\{1,c_0\}/(2r+3)>0$ as in \eqref{nssmall}.
Indeed, for $B_k=D_{k,S}$, the first bound follows by applying
\eqref{nsweakgoal} to both terms in
\[
 \sup_k|D_{k,S}f|
 \le\sup_k|\mathcal A_{k,2S}f|+\sup_k|\mathcal A_{k,S}f|,
\]
and the second is \eqref{nsband}. For $\mathcal A_{k,1}$ we use
\eqref{nsweakgoal} with $S=1$ and the variation bound at the end
of Section~\ref{sec:variational}.

Fix $1<p<\infty$ and $\max\{p,p/(p-1)\}<\rho<\infty$.
In Step~2 we will interpolate the spatial norms $\ell^{p_1}$ and
$\ell^2$ and, at the same time, the sequence norms $\ell^\infty$
and $\ell^{\rho_0}$. We therefore need $0<\theta<1$ such that
\[
 \frac1p=\frac{1-\theta}{p_1}+\frac{\theta}{2},
 \qquad \frac1\rho=\frac{\theta}{\rho_0}.
\]
Solving for $\rho_0$ and $p_1$ gives the choice
\begin{equation}\label{interpolationindices}
 \frac{2}{\rho}<\theta<\min\left\{\frac2p,2-\frac2p\right\},
 \qquad
 \rho_0=\theta\rho,\qquad
 \frac1{p_1}=\frac{1/p-\theta/2}{1-\theta}.
\end{equation}
Indeed, the lower bound on $\theta$ is equivalent to $\rho_0>2$,
and the two upper bounds are equivalent to
$0<1/p-\theta/2<1-\theta$, that is, $1<p_1<\infty$.
Our hypothesis on $\rho$ makes this interval nonempty.
We take $\theta$ to be its midpoint.

\medskip
\noindent\emph{Step 2.}
Fix an integer $J\ge1$. At each $x\in G_0$ choose integers
\[
 0\le l\le J,\qquad 0\le k_0\le\cdots\le k_J\le J.
\]
Following \cite[Section~7]{Krause}, we linearize the increments.
We include one value $B_l f(x)$ to control the supremum in
\eqref{inhomogeneousvariation} as well. Thus we set
\begin{equation}\label{linearizedvariation}
 Tf(x)=\left(B_l f(x),
       \big(B_{k_j}f(x)-B_{k_{j-1}}f(x)\big)_{j=1}^J\right).
\end{equation}
The indices may depend on $x$, but we keep them fixed as $f$
varies, so $T$ is linear. Each increment is bounded in absolute
value by $2\sup_k|B_k f(x)|$, and repeated indices contribute zero.
Hence,  by \eqref{variationdefinition},
\[
 \begin{aligned}
 \|Tf(x)\|_{\ell^\infty}
 &\le 2\sup_{k\ge0}|B_k f(x)|,\\
 \|Tf(x)\|_{\ell^{\rho_0}}
 &\le |B_l f(x)|+V^{\rho_0}(B_k f(x):0\le k\le J)
 \le \cV^{\rho_0}(B_k f(x):k\ge0).
 \end{aligned}
\]Here, for each fixed $x\in G_0$, both norms on the left-hand
side are taken over the $J+1$ coordinates of the vector
$Tf(x)$ defined in \eqref{linearizedvariation}. In particular,
\[
 \|Tf(x)\|_{\ell^{\rho_0}}
 =\left(|B_lf(x)|^{\rho_0}
 +\sum_{j=1}^J|B_{k_j}f(x)-B_{k_{j-1}}f(x)|^{\rho_0}
 \right)^{1/\rho_0}.
\]
For the mixed norm we write
\[
 \|Tf\|_{\ell^p(\ell^s)}
 :=\left(\sum_{x\in G_0}\|Tf(x)\|_{\ell^s}^p\right)^{1/p}.
\]
Taking the spatial norms and using Step~1, we obtain
\[
 \begin{aligned}
 \|Tf\|_{\ell^{p_1}(\ell^\infty)}
 &\lt_{p_1,\tau}(1+\log S)^{1/p_1}\|f\|_{p_1},\\
 \|Tf\|_{\ell^2(\ell^{\rho_0})}
 &\lt_{\rho_0,\tau}(1+\log S)S^{-c}\|f\|_2.
 \end{aligned}
\]
The mixed-norm Riesz--Thorin theorem \cite{BP}
(see also \cite[Lemma~7.1]{Krause}) bounds the interpolated
operator norm by the geometric mean of the two endpoint bounds
with weights $1-\theta$ and $\theta$. Applying it with
\eqref{interpolationindices}, we obtain
\[
 \begin{aligned}
 \|Tf\|_{\ell^p(\ell^\rho)}
 &\lt_{p,\rho,\tau}
 (1+\log S)^{(1-\theta)/p_1}
 \big((1+\log S)S^{-c}\big)^\theta\|f\|_p\\
 &\le (1+\log S)S^{-c\theta}\|f\|_p,
 \end{aligned}
\]
since $(1-\theta)/p_1+\theta\le1$.

This bound is uniform in $J$ and in the choice of indices.
We may therefore fix $f$ and, at each $x$, choose $l$ to maximize
$|B_l f(x)|$ and choose the list independently to attain the
$\rho$-variation on $0\le k\le J$. Both maxima exist since there
are only finitely many choices. If the maximizing list has fewer
than $J$ increments, we repeat its last index. For these choices,
\eqref{linearizedvariation} gives
\[
 \|Tf(x)\|_{\ell^\rho}^\rho
 =\max_{0\le k\le J}|B_k f(x)|^\rho
   +V^\rho(B_k f(x):0\le k\le J)^\rho .
\]
Using $a+b\le2^{1-1/\rho}(a^\rho+b^\rho)^{1/\rho}$ for $a,b\ge0$,
we conclude that
\[
 \cV^\rho(B_k f(x):0\le k\le J)
 \le 2^{1-1/\rho}\|Tf(x)\|_{\ell^\rho}.
\]
Every finite increasing list of indices occurs in $[0,J]$ for
all sufficiently large $J$. Thus the left-hand side increases to
the full variation norm. Taking $\ell^p(G_0)$ norms and applying
monotone convergence gives
\begin{equation}\label{bandallp}
 \|\cV^\rho(B_k f:k\ge0)\|_p
 \lt_{p,\rho,\tau}(1+\log S)S^{-c\theta}\|f\|_p .
\end{equation}

\medskip
\noindent\emph{Step 3.}
For $0\le k\le J$, the sum in \eqref{shorttel} is finite, since
$D_{k,S}=0$ whenever $k_S>J$ and $k_S=C_\tau S^2$.
Applying the triangle inequality and then \eqref{bandallp} to
the initial term and to each difference, we obtain
\[
 \begin{aligned}
 \|\cV^\rho(M_k f:0\le k\le J)\|_p
 &\le \|\cV^\rho(\mathcal A_{k,1}f:0\le k\le J)\|_p
 +\sum_{\substack{S\ {\rm dyadic}\\ k_S\le J}}
         \|\cV^\rho(D_{k,S}f:0\le k\le J)\|_p\\
 &\lt_{p,\rho,\tau}
 \left(1+\sum_{\nu\ge0}(1+\nu)2^{-c\theta\nu}\right)\|f\|_p .
 \end{aligned}
\]
Here we wrote $S=2^\nu$. The series converges since $c\theta>0$.
Letting $J\to\infty$ proves \eqref{var}. By
\eqref{inhomogeneousvariation} this also bounds the supremum
over $N\in D_\tau$.

\end{document}